\documentclass[english,12pt]{article}
\usepackage[T1]{fontenc}
\usepackage[latin9]{inputenc}
\usepackage{hyperref}
\usepackage{authblk}
\usepackage{amsmath}
\usepackage{amsthm}
\usepackage{amssymb}
\usepackage{amsfonts}
\usepackage{babel}
\usepackage{fancyhdr}
\usepackage{color}
\usepackage[toc]{appendix}
\usepackage{graphicx}
\usepackage{geometry}

\newtheorem{theorem}{Theorem}

\newtheorem{corollary}[theorem]{Corollary}

\newtheorem{definition}[theorem]{Definition}

\newtheorem{lemma}[theorem]{Lemma}

\newtheorem*{notation}{Notation}

\newtheorem{proposition}[theorem]{Proposition}
\newtheorem{remark}[theorem]{Remark}

\numberwithin{equation}{section}
\numberwithin{example}{section}
\numberwithin{theorem}{section}
\newtheorem{baseassumption}{Assumption}
\newenvironment{assumption}[1]
  {\renewcommand{\thebaseassumption}{#1}%
   \begin{baseassumption}}
  {\end{baseassumption}}

\begin{document}

\title{Joint mean-field and Donsker-Varadhan large deviations for general diffusions}
\author[2]{Paul Dupuis}
\author[1]{Mathias Rousset}
\affil[1]{IRMAR and INRIA, University of Rennes, France.}
\affil[2]{Division of Applied Mathematics, Brown University,  Rhode Island.}
%\date{January 1900}

\maketitle

\begin{abstract}
We consider the occupation measure of the particle empirical distribution of a general diffusive McKean--Vlasov particle system. We also consider a discrete-time block occupation measure of the pathwise particle empirical distribution on a fixed time window. Using a weak convergence analysis of the optimal control representation of Laplace expectations, we obtain a joint Donsker--Varadhan (large-time) and mean-field (many-particle) large deviation principle, uniform in the relative speed of both asymptotics and in the initial conditions. The lower bound requires the diffusion matrix to be H\"older regular, elliptic and independent of the empirical measure. The rate function at the pathwise ``level-2.5'' is expressed through a stationary hierarchical version of an optimal control problem with a distributional constraint, or equivalently through a relative entropy.
\end{abstract}

\medskip

\medskip

\noindent\textbf{Declaration on the use of AI:} This project started about two years ago, and all mathematical content (results and proofs) was developed by the authors without the help of AI tools. A generative AI assistant was used only on the final written version, to proofread the manuscript. This review led to very few local minor corrections, and did not change any result, any proof idea, nor the setting. The authors take full responsibility for the final version.\medskip

\tableofcontents

\section{Introduction}

We consider a mean-field particle system of McKean-Vlasov type, defined as the solution of the system of Stochastic Differential Equations (SDEs)

\begin{equation}
dX_{t}^{i,N}=b(X_{t}^{i,N},\mu_{t}^{N})dt+\sigma(X_{t}^{i,N},\mu_{t}^{N}) d
W_{t}^{i},\quad i=1,\ldots,N \, . \label{eqn:sdeN}%
\end{equation}
Here, as usual, $\{W^{i}\}_{i=1}^{\infty}$ denotes a sequence of independent standard Brownian
motions, and $\mu_{t}%
^{N}\doteq (\sum_{i=1}^{N}\delta_{X_{t}^{i,N}})/N$ denotes the empirical measure of the particles. We assume that each particle $X_{t}^{i,N}$ takes values
in $\mathbb T ^d$, the set $\lbrack0,1)^{d}$ with periodic boundary conditions,  and that $\sigma$ and $b$ are at least continuous on $\mathbb T ^d \times P(\mathbb T ^d)$. We emphasize that no special structure nor other regularity will be imposed on the coefficients $b,\sigma$ for the Large Deviations Principle (LDP) upper bound result. For the LDP lower bound result, we will require the diffusion coefficient $\sigma$ to be independent of the mean-field feedback and the matrix $\sigma \sigma^T$ to be H\"older continuous and uniformly elliptic (Assumptions~\ref{ass:elliptic}-\ref{ass:non-MF}), with no additional constraint imposed on the drift coefficients $b$.

In the foundational papers~\cite{dawsont1987large,dawson1989large}, the LDP for the pathwise empirical measure on a finite time interval $[0,T]$ in the non-degenerate noise case was obtained via a projective-limit and time-discretization argument. In~\cite{BudDupFis12}, a weak convergence approach based on variational representations of Brownian functionals extended the LDP to more general models including models with degenerate noise, and led to the expression of the rate function as an optimal stochastic control problem or equivalently a relative entropy (see also~\cite{fischer2014form}).

In the present work, the quantity whose large deviation properties will be analyzed is
\begin{equation} \label{eq:occ_meas}
M^{N,T} \doteq \frac{1}{T}\int_{0}^{T}\delta_{\mu_{t}^{N}} \, d t \in P(P(\mathbb T ^d ) ),
\end{equation}
the level-$2$ occupation measure on the time interval $[0,T]$ of the particles' empirical measure, as well as
\begin{equation} \label{eq:occ_meas_disc}
\mathcal M^{\delta,N,J} \doteq \frac{1}{J}\sum_{j=1}^{J} \delta_{\mu_{[(j-1) \delta , j \delta    ]}^{N}} \in P(P(C( [0,\delta] : \mathbb T ^d ) ) ),
\end{equation}
the discrete block occupation measure of the pathwise empirical measure of particles $\mu_{[t,t+\delta]}^{N} \doteq ( \sum_{i=1}^{N}\delta_{ \{ X_{t+u}^{i,N} \}_{u=0}^\delta } )/ N $ on a fixed shifted time window of size $\delta > 0$ (a ``$2.5$-level'' occupation measure), with $T = \delta J$. Note that we will be using the term \emph{empirical measure} to describe the average of Dirac distributions indexed by particle index,
as distinguished from \emph{occupation measure} to describe the averaging with respect to time.

When $N$ is fixed and $T$ goes to infinity, the associated LDP is the classical Donsker-Varadhan result~\cite{DonskerVaradhan76III}, and pathwise relative entropy or control representations of the rate functions have been widely studied, see~\cite{FlemingSheuSoner1987}, Chapter~$4$ of~\cite{DeuschelStroock1989}, and Chapter~$8$ of~\cite{DupuisEllis1997} for the weak-convergence/variational-representation method.

The present paper provides a joint $N \to + \infty$ (mean-field) and $T \to + \infty$ (Donsker-Varadhan) LDP for~\eqref{eq:occ_meas}-\eqref{eq:occ_meas_disc} with speed $N \times T$, valid irrespective of the relative speed between the two asymptotics, and uniform with respect to the initial conditions.

Joint $N,T \to + \infty$ Large Deviations results have been investigated recently in~\cite{bertini2015macroscopic} in the different context of Macroscopic Fluctuation Theory applied to a (re-scaled, weakly asymmetric) exclusion process on $N^d$ sites. The case of mean-field dynamics studied here is new. Interestingly, joint large deviations results for Donsker-Varadhan occupation measures produce rate functions that can be described formally using the same general lifting procedure as in \cite{bertini2015macroscopic}. Denote by $j^\delta$ the rate function associated to an LDP in a certain $N \to +\infty$ asymptotics (thermodynamical, small noise, or other) for some Markovian dynamical model with Polish state space $\mathcal X^\delta$ on the fixed time interval $[0,\delta]$. Consider next some associated ($2.5$-level) time occupation measure taking values in $P(\mathcal X^\delta)$. The formal candidate rate function for the joint $N,T \to + \infty$ LDP can be defined on $P(\mathcal X^\delta)$ by simple averaging
\[
\begin{cases} \displaystyle J^\delta(h) \doteq \int_{\mathcal X^\delta} \frac1\delta j^\delta(\beta ) h(d  \beta ), \qquad & \text{$h$ stationary}, \\ +\infty \qquad \displaystyle &\text{else}, \end{cases}
\]
in which the appropriate variant of the time stationarity constraint imposed on $h$ follows directly from the type of time averaging used to define the pathwise occupation measure. For similar results in the small noise/large time case, see~\cite{bertini:hal-04284965}. A joint Donsker-Varadhan and mean-field large deviation result has been obtained independently of this work, in the reversible case, in~\cite{budhiraja2026long} for convex interaction potentials, just before the present paper was finished. The comparison, and especially the derivation of the rate function as a Fisher information of the mean-field free energy, is left for future work.

The techniques used here are extensions of the weak-convergence and variational representation method considered in~\cite{BudDupFis12} for the finite time mean-field large deviations, which differs substantially from the Donsker-Varadhan functional expansion in~\cite{bertini2015macroscopic}. In particular, it is convenient to introduce the concept of a \emph{hierarchical controlled diffusion system}.
This is a random version of the controlled SDE
\begin{equation}\label{eq:HCD_first}
d \bar X _t = b(\bar X_t, \beta_t) dt + \sigma(\bar X_t, \beta_t)( V_tdt + d W_t)
\end{equation}
with progressively measurable control $\{ V_t \}_{t \geq 0}$, Brownian motion $W$ (both with respect to some unspecified filtration $\{ \mathcal F_t\}^\delta_{t = 0} $), and the distribution constraint $\mathrm{law}\{ \bar X_t \}_{t=0}^\delta  = \beta$. LDP rate functions in the mean-field limit are then based on the optimal control cost function
\begin{align*}
j^\delta(\beta) & \doteq \min_{\bar X , V,\{ \mathcal F_t \}^\delta_{t = 0} } \left (  \mathbb{E} \left[ \int_0^\delta \frac12 |V_t|^2 dt\right] : \, \eqref{eq:HCD_first},  \,  \mathrm{law}( \{ \bar X_t \}_{t=0}^\delta)  = \beta \right ) \\& = \mathcal R ( \beta \Vert \mathrm{law}(X^{(\beta)}) ),
\end{align*}
where in the second equality above $\mathcal R$ stands for relative entropy and $X^{(\beta)}$ is defined as the unique (by assumption) strong solution of the classical non-controlled version of the SDE~\eqref{eq:HCD_first}, without distributional constraint. $\frac1\delta j^\delta(\beta)$ can be interpreted as the large deviations cost (minus the log probability) per particle and unit time of a rare collective event close to $\beta$ (a prescribed distribution over the different particle trajectories on a time block).
%In order to describe cleanly the pathwise rate function $J^\delta$ that emerges from the mean-field asymptotics on a fixed time window $[0,\delta]$, we introduce a hierarchical extension of controlled diffusions in which the distribution of processes are allowed to be random. This enables a hierarchical description of mean-field controlled diffusion in the McKean sense. In this setting, $J^\delta$ is the minimal measure-level average of the quadratic control cost    in which the mean-field distribution possess its own level of randomness and can be non-constant in time.

In terms of required additional assumptions in the LDP, non-degeneracy of the noise and a diffusion matrix independent of the empirical measure are required in order to obtain the lower bound, but not the upper bound. In any case, no structure nor regularity (besides continuity) is assumed in the drift $b$. As a consequence, the result covers McKean dynamics that are not well-posed or exhibit exotic stationary states.

In Section~\ref{sec:res}, a precise statement of the assumptions and the main results are provided. Section~\ref{sec:Laplace} recalls the formulation of a generic LDP as Laplace principle, as well as the associated representation formula in terms of a minimization problem. Relaxed hierarchical controlled diffusive systems (rHCD) and their topological properties as distribution-valued objects are introduced in Section~\ref{sec:relax_HCD}. The proof of the Laplace upper bound is developed in Section~\ref{sec:up}.
Using weak convergence and martingale identification arguments, the convergence of a pre-limit empirical measure that appears in the representation of an exponential integral towards a rHCD system is analyzed. Properties about the associated rate function, as well as the existence of stationary optimizers are then treated in Section~\ref{sec:rate}. The lower bound analysis is presented in Section~\ref{sec:low}, using a novel construction of a nearly optimal controlled particle system constructed as a mixture of independent controlled particles.

\section{Setting and main result}\label{sec:res}

\begin{notation} For each $t \in [0,\delta]$ and $\beta \in P(C([0,\delta]: \mathbb T^d))$, we denote by $\beta_t \in P(\mathbb T^d)$ the marginal distribution at time $t$. If $h \in P(P(C([0,\delta]: \mathbb T^d)))$ with $ h=\mathrm{law}(B)$, we denote in the same way $h_t \doteq \mathrm{law}(B_t)$. Marginal distributions on any time sub-interval are denoted in an analogous way. $\mathcal R(\mu \| \nu)$ denotes relative entropy of $\mu$ with respect to $\nu$. If $\mathcal X$ is Polish space, then $P(\mathcal X)$ is always endowed with the Polish topology of convergence in distribution.
\end{notation}

\subsection{Preliminaries}
We consider the SDE for the McKean particle system~\eqref{eqn:sdeN}. Brownian motions are assumed to be $p$-dimensional for some $p\in \mathbb{N}$. In order to use control representation formulas in the Laplace principle, we first need to assume the model is defined as a strong solution.
\begin{assumption}{(Str)}\label{ass:sol_unique} Assume $b:\mathbb T^d \times P(\mathbb T ^d) \mapsto \mathbb R ^d$ and $\sigma : \mathbb T^d \times P(\mathbb T ^d) \mapsto \mathbb R ^ {d \times p} $ are continuous. For any $N \geq 1$ and any initial condition $\{x^{i,N}\}_{i=1}^{N} \in \mathbb T^{N\times d} $, there is a unique strong solution to (\ref{eqn:sdeN}) with $X_{0}^{i,N}=x^{i,N}%
,i=1,\ldots,N$.
\end{assumption}
We will also need a single particle variant in which the mean-field input is fixed.
\begin{assumption}{(Str')}\label{ass:strong_1}
Assume $b:\mathbb T^d \times P(\mathbb T ^d) \mapsto \mathbb R ^d$ and $\sigma : \mathbb T^d \times P(\mathbb T ^d) \mapsto \mathbb R ^ {d \times p} $ are continuous. For any $\{\beta_t\}_{t \in [0,\delta]} \in C([0,\delta]: P(\mathbb T ^d) )$ and any initial condition, the SDE
\begin{equation}\label{eq:fixed_MF}
d X^{(\beta)}_t = b(X^{(\beta)}_t,\beta_t) dt + \sigma(X^{(\beta)}_t,\beta_t) d W_t ,
\end{equation}
has a unique strong solution.
\end{assumption}
Note that classical results (see~\cite{veretennikov1981strong}), ensure that Assumption~\ref{ass:sol_unique} holds true for a generic continuous $b$ as soon as  $\sigma$ is Lipschitz continuous as a function of $\mathbb T ^{d + Nd}$ and uniformly elliptic (regularity and non-degeneracy). In the same way Assumption~\ref{ass:strong_1} holds true under uniform ellipticity and Lipschitz continuity of the map $ x \mapsto \sigma(x,\beta)$ uniformly in the measure-valued variable $\beta$.

In the special case where $\sigma$ \emph{and} $b$ are both Wasserstein-Lipschitz continuous, when $N$ is large, the empirical measure of particles $\mu_{t}^{N}$ is known to approximate the distribution $\mu_{t}$ of the unique solution to the  corresponding mean-field SDE, with various propagation of chaos properties (the classical reference is~\cite{Sznitman1991}). However, we emphasize that this is not necessary in our work since $b$ in particular need not be more regular than continuous.

\begin{remark}[Non-unique McKean solution]
    A constant (i.e., $x$-independent) drift with a Peano-type dependence on the law already breaks uniqueness of the $N=+\infty$ McKean equation. Consider $\mathbb R$ rather than $\mathbb T ^d$ for simplicity. Take $\sigma\equiv \mathrm{I}$ and $b(x,\mu)=\psi(m(\mu))$, $m(\mu)\doteq\int y\,\mu(dy)$, $\psi(m)=|m|^\alpha\mathrm{sgn}(m)$ for some $\alpha\in(0,1)$, started from $\mu_0=\delta_0$. Averaging the SDE yields a Peano's non-Lipschitz ODE for $m_t$. The two branches $m_t\equiv0$ and $m_t=((1-\alpha)t)^{1/(1-\alpha)}$ then produce two distinct weak solutions of the McKean-Vlasov SDE.
\end{remark}

A quantity whose large deviation properties will be analyzed in this work is the occupation measure $M^{N,T}$ defined by~\eqref{eq:occ_meas}. Even if the limiting McKean equation is well-posed, the solution can exhibit complicated large time behaviors such as limit cycles or multiple stationary solutions in $P(\mathbb T ^d)$ (a few details will be discussed at the end of this section). A suitable description of the asymptotic behavior via an empirical measure is thus better handled using the higher level occupation measure $M^{N,T}$. The measure $M^{N,T}$ is random (so long as $\sigma$ is not zero) and takes values in $P(P(\mathbb T ^d))$.

A direct proof of the LDP for \eqref{eq:occ_meas} is inconvenient, and we will obtain it instead through a contraction principle applied to the discrete block occupation measure~\eqref{eq:occ_meas_disc} involving the pathwise empirical measure of particles on a shifted time window of size $\delta > 0$ (level~$2.5$).
% \begin{equation} \label{eq:occ_meas_disc}
% \mathcal M^{\delta,N,J}(d \beta)=\frac{1}{J}\sum_{j=1}^{J} \delta_{\mu_{[(j-1) \delta , j \delta    ]}^{N}}( d\beta) .
% \end{equation}
% Here $\mu_{[t,t']}^{N}=  \frac1N X\sum_{i=1}^{N}\delta_{ \{ X_{s}^{i,N} \}_{t \leq s \leq t'} } $ denotes the pathwise empirical distribution of particles on the time interval $[t,t']$, and the random occupation measure~\eqref{eq:occ_meas_disc} takes value in $P(P( C( [0,\delta] : \mathbb T ^d ) ) )$.

To formulate the rate function in terms of a stationary stochastic control problem, we use processes that involve
randomness at two levels.
The lower level corresponds to the individual diffusive dynamics of particles, and the higher level to collective random behavior of the particles' empirical distribution.

Given $\delta>0$ we define a time interval $[0,\delta]$ (though as will be shown the rate function for \eqref{eq:occ_meas} is independent of $\delta$), and consider a filtered probability space. The random object at the higher level, denoted $B \in P(C([0,\delta]:\mathbb T ^d)) $, is a random probability measure on the space of continuous paths that represents the collective distribution of particles. The random object at the lower level, denoted $\bar{X} \in C([0,\delta]:\mathbb T ^d)$, is a random continuous process that represents the trajectory of a single, tagged, particle. Also at the lower level, $\{V_t\}_{t\geq 0}$ will denote a control process taking values in $\mathbb R ^ p$.

\begin{definition}[Hierarchical Controlled Diffusion (HCD)]\label{def:HCD}
Let $b: \mathbb T^d \times P(\mathbb T^d) \to \mathbb R ^d $ and $\sigma: \mathbb T^d \times P(\mathbb T^d)  \to \mathbb R ^{d\times p} $ be measurable bounded coefficients. On a probability space $(\Omega,\mathcal F,P)$, we say that  a quadruplet $(B,\bar X, V , W)$ or a triplet $(B,\bar X, V)$ is a \textbf{Hierarchical Controlled Diffusion} system \textbf{of mean-field type} (HCD in short), if for some filtration $\{\mathcal{F}_{t}\}_{t=0}^{\delta}$, the following conditions, denoted $(\mathrm{HCD}_{b,\sigma})$, hold.
\begin{enumerate}
\item \emph{(Measurability conditions)} $B \in P(C([0,\delta]:\mathbb T^d)) $ is a random $\mathcal{F}_{0}$-measurable distribution over continuous trajectories, $\bar{X} \in C([0,\delta]:\mathbb T^d)$ and $W\in C([0,\delta]:\mathbb R^p)$ are adapted continuous processes, and $\{V_t\}_{0 \leq t \leq \delta}$ is a time-integrable (i.e., $\int_0^\delta | V_t | d t < + \infty , \, \text{a.s.}$) progressively measurable process.

\item \emph{(Hierarchy condition)} The distribution of the process $\bar{X}$ on $C([0,\delta]:\mathbb T^d))$ conditional on the random distribution $B$ is almost surely equal to $B$:
\[
\mathrm{law}( \bar X \mid B ) = B .
\]

\item \emph{(Control problem)} $W$ is a standard Brownian motion, and $\bar X$ is almost surely a solution on $[0,\delta]$ to the following controlled diffusion equation:
\begin{equation}\label{eqn:cont_nonlin}
d\bar{X}_{t}=b(\bar{X}_{t},B_{t})dt+ \sigma(\bar{X}_{t},B_{t}) V_t dt + \sigma(\bar{X}_{t},B_{t})d W_{t}.
\end{equation}
\end{enumerate}

\end{definition}

\begin{remark}\label{rem:filtration} A HCD system for some filtration is automatically a HCD system for the natural filtration generated by the triplet $(\bar X, V, W)$ and initially augmented with $B$. Here and in the rest of the paper, the natural filtration generated by a control $V$ is defined using the measure-valued relaxed formulation: at time $t$, it is the $\sigma$-field generated by the Polish-valued random measure $ 1_{s \in [0,t]}\delta_{V_s}(dv) ds \in \delta \times P(\mathbb R ^ p \times [0,\delta])$, see Section~\ref{sec:relax_HCD}.
\end{remark}

\begin{remark}[Control interpretation]\label{rem:HCD}  %Depending whether one prescribes the distribution $B$ (or enough data of it), or a triple $(V,W, \mathcal H _0)$ ($\mathcal H _0$ being some given initial set of events) on a probability space,
	Conditionally on $B \in  P(C([0,\delta]:\mathbb T^d))$, a $(\mathrm{HCD}_{b,\sigma})$-system is a controlled diffusion with time dependent coefficients $b( \ .\ , B_t)$, $\sigma(\, . \, , B_t)$ with a full distributional constraint  $\mathrm{law}(\bar X \mid B) = B$ specified in the hierarchy condition. This obviously amounts to a control problem associated with a (random) distributional constraint. 
	
	A possible way to think about this system is the following. Assume, for instance, given a distribution-valued trajectory $(\beta_t)_{t \geq 0} \in C(\mathbb R_+ : P(\mathbb T ^d))$. The filtration and the adapted process $(V_t)_{t \geq 0}$ are then constructed as free degrees of freedom generating, when possible, a controlled diffusion $\bar X$ while enforcing the marginal distributional constraints $\mathrm{law}( \bar X_t ) = \beta_t$ for all time $t \geq 0$. In a random case, in which the initially prescribed trajectory $(B_s)_{s \geq 0}$ is random, one eventually sets $B \doteq \mathrm{law}( (\bar X_s)_{s \geq 0} \mid (B_s)_{s \geq 0}) $ to obtain a $(\mathrm{HCD}_{b,\sigma})$-system.%This point of view is related to the classical F\"ollmer control problem associated with entropy minimization .
	
	Although this point of view won't be used much here, it is also possible to interpret an HCD system  as a (randomized) McKean-Vlasov dynamics with an external drift. Indeed, assume that the pair $(V,W)$ (a progressively measurable control and Wiener process on a filtered probability space) are given, together with some additional random variables in the initial sigma-field (a sub-field $\mathcal H _0 \subset \mathcal F _0$ of events). Then, working conditionally on $\mathcal H _ 0$, $\bar X$ may be constructed as a solution to a mean-field McKean SDE equation (with the additional prescribed external random drift $V_t$). In that case, one eventually sets $B \doteq \mathrm{law}(\bar X \mid \mathcal H _ 0 ) $ in order to obtain a $(\mathrm{HCD}_{b,\sigma})$-system. % gives rise to a HCD system in the sense above. Note that we are interested in cases where~\eqref{eqn:cont_MF} may not be well-posed so that the above is only meant at an informal level.
\end{remark}

We next consider a distribution $h \in P(P( C([0,\delta]: \mathbb T^d)))$ (the distribution of a random distribution over continuous trajectories) and define an associated control cost using the concept of hierarchical controlled system above (assuming $b,\sigma$ continuous so as to attain the minimum):
\begin{equation}\label{eq:cost}
J^\delta(h) \doteq \min_{ \bar X,V,\{\mathcal{F}_{t}\}_{t=0}^{\delta}}  \left ( \mathbb E \left [  \frac{1}{2 \delta} \int_0^\delta | V_t |^2 d t \right ] \, : (B,\bar X,V) \text{\, is \,} \mathrm{HCD}_{b,\sigma}, \,  \mathrm{law}(B) = h \right ).
\end{equation}

\begin{notation} In minimization problems over controlled SDEs, the minimization can be understood as a minimization over all filtered probability spaces and quadruplets $ (B,\bar{X},V,W)$ satisfying Definition~\ref{def:HCD}.
For simplicity we denote the minimization by $\min_{\bar X,V,\{\mathcal{F}_{t}\}_{t=0}^{\delta}}$, owing to the fact that the probability space, the random distribution $B$, and an independent Brownian motion $W$ can be fixed in the minimization problem. In accordance with the relaxed formulation (see Section~\ref{sec:relax_HCD}), it can be convenient to consider the filtration $\mathcal F _t = \mathcal F_t^{(B,\bar X , V, W)}$, the natural filtration of the system itself (Remark~\ref{rem:filtration}). It is also meant that $J^\delta(h) = + \infty$ if no appropriate HCD system exists, and it will be shown in Section~\ref{sec:relax_HCD} that a minimizer indeed exists under appropriate continuity assumptions on coefficients $b,\sigma$.   %   $ \in \mathrm{HCD}_{b,\sigma} $ means that we span over filtered probability spaces and HCD quadruplets $(B,X,V,W)$ verifying the requirements of Definition~\ref{def:HCD}.
\end{notation}

As mentioned in  Remark~\ref{rem:HCD}, conditionally on $B$, a HCD system is just a classical controlled diffusion with distributional constraint so that, as we will see,
\[
J^\delta(h) = \int_{ P( C([0,\delta] : \mathbb T ^d))} \frac1\delta j^\delta( \beta ) \,  h( d \beta ),
\]
where
\[
j^\delta(\beta) \doteq \min_{ \bar X,V,\{\mathcal{F}_{t}\}_{t=0}^{\delta}}  \left ( \mathbb E \left [  \frac{1}{2} \int_0^\delta | V_t |^2 d t \right ] \, : (\beta,\bar X,V) \text{\, is \,} \mathrm{HCD}_{b,\sigma} \right )
\]

is in fact the rate function of the mean-field LDP of the pathwise empirical measure \eqref{eq:occ_meas_disc} for $J = 1$
and $N \to + \infty$, as obtained in~\cite{BudDupFis12}. %In the above $j^\delta(\beta)$ is the minimal quadratic control cost over usual controlled diffusions systems with law $\beta$.
This cost can be interpreted as an average cost per particle to control the collective particle distribution exactly at $\beta$.

In the standard relaxed formulation of controls, the control is interpreted as a random measure $ R = \delta_{V_s}(dv) ds \in \delta \times P(\mathbb R ^ p \times [0,\delta])$. Allowing $R$ to be a generic non-negative measure with Lebesgue time marginal $ds$, enables, using \textit{e.g.} martingale formulations of SDEs,  to express controlled diffusions (with continuous coefficients) as a closed subset of a suitable distribution space endowed with the usual natural Polish topology associated with convergence in distribution. This tool  can be straightforwardly extended to the considered hierarchical framework, and will allow us to define the set of relaxed HCD systems, denoted $\mathrm{rHCD}_{b,\sigma}$, as a non-void closed convex subset of a Polish distribution space (see~Section~\ref{sec:relax_HCD}).
This topological setting (see also~\cite{BudDupFis12}) will be instrumental in the proof of the Laplace upper bound and will make manifest the fact that $j^\delta$ and $J^\delta$ are lower semi-continuous cost functions. At the same time, this point of view allows us to formulate the appropriate tightness arguments in the upper bound proof, and will also show that $j^\delta$ and $J^\delta$ have compact level sets.

% Thus $J^\delta(h)$ is the infimum over HCD systems of the averaged cost $ \mathbb E [  \frac{1}{2 \delta} \int_0^\delta | V_t |^2 d t  ] $, and the conditional expectation $ \mathbb E [  \frac{1}{2 \delta} \int_0^\delta | V_t |^2 d t \mid B  ] $ can be interpreted as an average cost per particle to control the collective particle empirical distribution so as to equal $B$.

The following proposition shows that the considered optimal control cost with distribution constraint is the control representation of a suitable relative entropy.

\begin{proposition}[Control representation of entropy]\label{pro:entr}
Let Assumption~\ref{ass:strong_1} hold true and let $X^{(\beta)}$ denote the unique solution of the SDE~\eqref{eq:fixed_MF} with fixed mean-field input $\beta \in C([0,\delta]: P(\mathbb T ^d))$ and initial condition $X_0^{(\beta)} \sim \beta_0$. Then
\[
j^\delta(\beta) = \mathcal R ( \beta \Vert \mathrm{law}( X ^{(\beta)})) .
\]
% For any $h \in P(P(C([0,\delta]: \mathbb T ^d))$

% \[
% J^\delta(h) = \frac{1}{\delta} \int_{P(C([0,\delta]: \mathbb T ^d))} \mathcal R ( \beta \Vert \mathrm{law}( X ^{(\beta)})) \,  h( d \beta ).
% \]
% Then $(B,\bar X, V, W)$ is an $\mathrm{HCD}_{b,\sigma}$ system on time interval $[0,\delta]$ if and only if $\tilde{J}^\delta( \mathrm{law}(B) ) < +\infty$ and the control cost as defined in~\eqref{eq:cost} satisfies
% $J^\delta(h) = \tilde J^\delta(h)$ for all $ h \in P(P(C([0,\delta]: \mathbb T ^d))$ .
\end{proposition}
The representation of the relative entropy above in terms of the optimal control cost $j^\delta$ is interesting for its own sake, but will also turn out to be convenient in the lower bound proof. %Note that HCD systems and this representation can be generalized to a general dependence in $\beta$ in the coefficients of the SDE, see Remark~\ref{rem:var}.

%Taking for example $h= \delta_{\beta_0}$, we can interpret $J^\delta(h)$ %, the minimum average cost per particle to control the collective particle cloud to $\beta_0$,
%as the relative entropy between $\beta_0$ and the distribution generated by the free dynamics but with the McKean input replaced by $\{\beta_t\}_{t \geq 0}$.
Minimization problems constructed via contraction principles from these costs are closely related to the classical F\"ollmer or Schr\"odinger bridge problems (in a mean-field setting), in which relative entropy  between diffusion processes is minimized under possibly various types of distribution constraints (see~\cite{follmer2005entropy,leonard2013survey,backhoff2020mean}). A recent overview of this topic in a (finite time) large deviations context is~\cite{bertini2026macroscopicfluctuationtheorylagrangian}.

\subsection{Statements of the LDPs}
Let us now recall precisely what is meant by a uniform LDP.
\begin{definition}[Uniform LDP]
    A family of random variables $\{Z^x_{N,T},N \in \mathbb{N},T\geq 1,x \in \mathcal X\}$ taking values in a Polish space $\mathcal Z$ satisfies the {\bf large deviation  principle}  with speed $N \times T$ and rate function $I:\mathcal Z \rightarrow [0,\infty]$, uniformly in $x \in \mathcal X$ and the relative speed of $N,T \to +\infty$, if the following hold true: (i) the level sets $\{z:I(z)\leq K\}$ are compact for each $K \in [0,\infty)$, (ii) for all open sets $\mathcal{O}$ the {\bf lower bound}
    \[
    \liminf_{N,T \rightarrow +\infty  } \inf_{x \in \mathcal X}\frac{1}{NT} \log \mathbb{P}[Z^x_{N,T}\in \mathcal{O}] \geq - \inf_{z \in \mathcal{O}} I(z)
    \]
    is valid, and (iii) for all closed sets $\mathcal{F}$ the {\bf upper bound}
    \[
    \limsup_{N,T \rightarrow +\infty  } \sup_{x \in \mathcal X} \frac{1}{NT} \log \mathbb{P}[Z^x_{N,T}\in \mathcal{F}] \leq - \inf_{z \in \mathcal{F}} I(z)
    \]
    is valid.
\end{definition}

The analogous definition is used for the situation when the parameters $N\in \mathbb N,T\in [0,\infty)$ are replaced by $N\in \mathbb N,J\in \mathbb N$, as would be needed for $\{M^{\delta,N,J}\}$.
%In the present work, we will always work uniformly with respect to the relative speed between the time horizon $T$ and the sample size $N$; and will discuss the uniformity of the large deviation properties with respect to the initial conditions.

% \mathias{N.B.:  I disagree here about the presentation, I believe it is better to state the uniform LDP diretcly in a simple form, in our case the rate function is independent of the parameter/ Init. Cond.

% It seems to me that in the present case the implication  uniform laplace => uniform LDP is a direct consequence of Laplace => LDP by an elementary contradiction + extraction argument.

% {\tiny In this case the probabilities used in the definition are replaced by conditional probabilities.
% The LDP formulation of uniformity turns out to require additional definitions and a different formulation for the upper and lower bounds (see Definition 1.13 in \cite{buddup4}).
% Since this is equivalent in our setting to the corresponding uniform Laplace priciple \cite[Proposition 1.14]{buddup4},
% we include these uniformity statements in the two theorems presented below,
% but note that the proofs of the uniformity will be for their Laplace principle counterparts.
% }
% }

In order to prove the lower bound results we will need the diffusion coefficient to be independent of the empirical measure:
\begin{assumption}{(Ind)}\label{ass:non-MF} The diffusion matrix satisfies
\begin{equation*}\label{eq:sigma_plain}
\sigma(x,\mu) = \sigma(x), \quad   \forall (x,\mu) \in \mathbb T^d \times P(\mathbb T^d).
\end{equation*}
\end{assumption}
Uniformity with respect to the initial conditions also requires a uniform ellipticity condition.

\begin{assumption}{(Ell)}\label{ass:elliptic}The diffusion matrix $\sigma \sigma^T$ is H\"older continuous and uniformly elliptic: there exists $c>0$ such that
\[
\sigma \sigma^T \geq c \, \mathrm{I} .
\]

\end{assumption}

Finally, the stationarity constraint associated with discrete block occupation measures is the following.

\begin{definition}[Endpoint Stationarity]\label{def:endpoint_stationary} Let a random process distribution $B \in P(C([0,\delta]:\mathbb T^d))$ be
given. We say that the distribution of $B$ (or $h$) is \textbf{endpoint stationary}
%\begin{itemize}
    %\item
    if the \emph{distributions} of $B_{0}$ and $B_{\delta}$, taking value in $P(P(\mathbb T^d))$, are the same.

    %\item \textbf{Invariant by time translation} if the random marginal distribution of $B$ on any time interval $[t,t+h] \subset [0,\delta]$ has a distribution in $P( P([0,h] : \mathbb T^d)$ independent of $t \in [0,\delta - h]$.
%\end{itemize}
\end{definition}

% \begin{lemma} Let $\lambda \in P(P(S))$ be given. Denote by $\mathcal G^\delta (\lambda) \subset P(\mathcal Z ^\delta)$ the set of all distributions $g\in P(\mathcal{Z}^{\delta})$ of an ESHNCD system satisfying moreover the \new{higher level time average condition}:
% \[
% \int_{\mathcal{B}^{\delta}}\frac{1}{\delta}\int_{0}^{\delta}\delta_{\beta_{s}}%
% (d\mu)ds[g]_{1}(d\beta)=\lambda(d\mu).
% \]
% Then the minimal cost of such controlled system, defined by
% \begin{equation}
% I(\lambda) \doteq \inf_{g\in\mathcal{G}(\lambda)}\left[  \frac{1}{2\delta
% }\int_{\mathcal{R}^{\delta}_{1}}\int_{\mathbb{R}^{d}\times\lbrack0,\delta]}\Vert
% v\right | ^{2}r(dv\times ds)[g]_{3}(dr)\right]  ,
% \label{eqn:discrete_time_rate}%
% \end{equation}
% \new{is independent of $\delta > 0$ and defines a lower-continuous function on $ P(P(S))$ with compact lower level sets.
% Moreover, there always exists a classical control minimizer in~\eqref{eqn:discrete_time_rate} in the sense that $r(dv \times ds) = \delta_{\bar u_s}(dv) ds$ holds for $[g]_{3}(dr)$ almost all $r$.  }
% \end{lemma}

% {\tiny
% We note that the unconditioned version of the SDE is thus
% \[
% d\bar{X}_{t}=b(\bar{X}_{t},B_{t})dt+\left[  \int_{\mathbb{R}^{d}}\sigma
% (\bar{X}_{t})y\rho_{t}(dy)\right]  dt+\sigma(\bar{X}_{t})dW_{t},
% \]
% which implies that $\bar{X}_{0}$ has distribution $EB_{0}=EB_{\delta}$.}

% \new{
%Since the statements and proofs of the upper and lower bounds are separated, we make explicit in later sections that the upper bound holds without this restriction.

\begin{theorem}[Level~$2.5$ LDP for the discrete blocks occupation measure]
\label{thm:LDP_disc} Let $b,\sigma$ satisfy Assumptions~\ref{ass:sol_unique}-\ref{ass:strong_1}-\ref{ass:non-MF}-\ref{ass:elliptic}.
% Assume that $b:\mathbb T^d\times P(\mathbb T^d)\rightarrow\mathbb{R}^{d}$ is continuous and
% $\sigma:\mathbb T^d\rightarrow\mathbb{R}^{d\times d}$ is independent of the empirical measure (see~\eqref{eq:sigma_plain}), Lipschitz continuous, and uniformly elliptic $\sigma \sigma^T \geq c \mathrm{I}_d$.
Let $\delta > 0$ be a given time window size. Then, uniformly with respect to initial conditions and the relative speed between $N \to +\infty$ and $J \to + \infty$, the occupation measure~\eqref{eq:occ_meas_disc} of the particles' pathwise empirical measure satisfies the LDP in $P(P(C([0,\delta] : \mathbb T^d)))$ with speed $\delta N J$ and rate function $J^\delta_{\mathrm{ES}}$ defined by
\[
J^\delta_{\mathrm{ES}}( h ) \doteq
\begin{cases}
    J^\delta( h ) \quad \text{if $h$ is endpoint stationary,} \\
    + \infty \quad \text{else.}
\end{cases}
\]
Moreover, the uniform LDP upper bound is valid under Assumptions~\ref{ass:sol_unique} alone.
\end{theorem}
By a contraction principle argument, we next obtain the following.
\begin{theorem}[Level~$2$ LDP
for the occupation measure]
\label{thm:LDP_main} Let the assumptions of Theorem~\ref{thm:LDP_disc} hold. Then, uniformly in the initial conditions and in the relative speed between $N \to +\infty$ and $T \to + \infty$, the occupation measure~\eqref{eq:occ_meas} of the particles' empirical measure satisfies the LDP in $P(P(\mathbb T^d))$ with speed $N T$ and rate function defined by
\[
I(\lambda) \doteq \min_{h \in \mathcal H^\delta( \lambda )} J_{\mathrm{ES}}^\delta(h),
\]
where  $ \mathcal H^\delta( \lambda )
\subset P(P(C([0,\delta], \mathbb T^d)))$ is defined as the subset of endpoint stationary distributions $h \in P(P(C([0,\delta], \mathbb T^d))) $ satisfying the time averaging constraint
% \begin{itemize}
% \item $h$ is endpoint stationary,
% \item The time averaging of $h$ is given by $\lambda$, that is,
\[
\frac{1}{\delta} \int_{0}^{\delta} h_s d s = \lambda.
\]
In the above, the value of the minimization problem is independent of $\delta > 0$, and hence so is the rate function $I$.

Moreover, the associated uniform LDP upper bound is valid under Assumptions~\ref{ass:sol_unique} alone.
\end{theorem}
Owing to the relaxed formulation, the rate function $I$, derived from $J^\delta_{\mathrm{ES}}$, is lower-semicontinuous with compact level sets; hence, for a given (average) stationary distribution $\lambda \in P(P(\mathbb T^d))$ with $I(\lambda) < +\infty$, there always exists a minimizing endpoint stationary HCD system on a time interval $[0,\delta]$ with cost $I(\lambda)$. It is natural to ask whether there exists a specific minimizing HCD system with additional time-homogeneous stationarity property.

\begin{proposition}[Time shift invariant minimizers]\label{pro:improved_optim_gen} Only assume $b: \mathbb T^d \times P(\mathbb T^d) \to \mathbb R ^d $ and $\sigma: \mathbb T^d \times P(\mathbb T^d) \to \mathbb R ^{d \times p } $ continuous. Then $I(\lambda) \doteq \min_{h \in \mathcal H^\delta( \lambda )} J_{\mathrm{ES}}^\delta(h)$ is lower semi-continuous with compact level sets and is independent of $\delta > 0$. Consider $\lambda$ with $I(\lambda) < + \infty$. On any time interval, there exists a minimizing HCD quadruplet $(B^\lambda,\bar X ^ \lambda, V^\lambda, W)$ verifying the following conditions.
\begin{itemize}
    \item Time-shift invariance. The restriction of the distribution of $(B^\lambda,\bar X ^ \lambda, V^\lambda, W)$ to any time interval of the form $[t,t+h]$ is independent of $t$. In particular the distribution of $ B^\lambda_t $ is $\lambda$ for any $t$, and the distribution of $V_t^\lambda$ is a.e.\ independent of $t$. Let  $r^\lambda(dv \mid B^\lambda_t)$ denote the random distribution of $V_t^\lambda$ conditional on $ B^\lambda_t$, which, by time-shift invariance, does not depend on $t$ for a.e.\ $t$.

\item Optimality. This HCD system is optimal and
\[
I(\lambda) =  \frac12 \int_{\mu \in P( \mathbb T ^d) } \int_{\mathbb{R}^p}|v | ^2 r^\lambda(dv \mid \mu) \lambda(d \mu).
\]
\end{itemize}
% \begin{itemize}
%     \item The pair $(B^\lambda_t, \bar X^\lambda_t)_{0 \leq t \leq \delta}$, a random process in $C([0,\delta] : P(\mathbb T ^d) \times \mathbb T ^d )$ is time-homgenous Markovian.
%     \item The above Markov process is
%     \item The integrated control process $(\int_0^t V^\lambda_s d s )_{t \geq 0}$ is a differentiable additive functional of the above Markov process.
% \end{itemize}
% $B$ is tIn the defintion of $I$, there exists stationary time-homogenous Markovian minimizers of the form $ B \in P(\mathbb R : S ) $ such that
% \[
% \mathrm{law}(B_{[t,t+h]})
% \]
% is independent of $t$ and
% \[
% \mathrm{law}(B_{[t,\delta]} \mid B_{[0,t]}) = \mathrm{law}(B_{[t,\delta]} \mid B_{t})
% \]
% In particular $\mathrm{law}(B_t) = \lambda$ for any $t$.
\end{proposition}

\begin{remark}[Open questions on optimal feedback controls] The stationary control $V^\lambda_t$ obtained in Proposition~\ref{pro:improved_optim_gen} is an abstract process with no specific feedback or Markovian structure. In particular, it is not known whether the minimal cost $I(\lambda)$ can be achieved with more structured HCD systems, in which the optimal (or close-to-optimal) McKean measure-valued processes $t \mapsto B^\lambda_t$ is Markovian or even deterministic, and the control $V_t^\lambda$ is a F\"ollmer drift that depends measurably only on $B^\lambda_t$ and $\bar X ^\lambda _t$ and does not require additional randomness. Intuitively, it could very well happen that an additional hidden Markov process is required to give Markovian structure to the process $t \mapsto (B^\lambda_t,\bar X^\lambda_t)$, and give an instantaneous feedback structure to the control. % may exhibit stochasticity akin to the Peano phenomenon ( *** CITE ***) or even non-Markovian features. I
This question is left for further work.

%In particular, optimal (or close-to-optimal) McKean measure-valued processes $t \mapsto B^\lambda_t$ may exhibit stochasticity akin to the Peano phenomenon ( *** CITE ***) or even non-Markovian features. It is not known whether or not the minimal cost $I(\lambda)$ can be achieved with more structured HCD systems. This question is left for further work.
\end{remark}

% We are now in a situation to state our main theorem.

% \mathias{Transform the remark below as a proof later in the text}
% \begin{remark}
% Since the rate function is strictly convex in $v$ and the dynamics affine in
% $v$, we can replace $\rho_{s}(dv)ds$ by $\delta_{\bar{u}_{s}}(dv)ds$, without
% changing $\mathrm{law}(\bar{X}_{t})=\beta_{t}$ for $t\in\lbrack0,\delta]$ and
% with lower cost (if $r_{s}(dv)$ is not already a dirac).
% \end{remark}
% \mathias{Add comments and interpretation of the result here.}

% An interpretation of the definition will be given in the next section, where such
% processes will be constructed using weak convergence arguments, and the
% construction of a solution via a limit helps motivate the definition. We also
% note that a special case is that with no control (i.e., $r(dv\times
% ds)=\delta_{\{0\}}(dv)ds$).
% Using compactness, there will always be a (and in fact many) endpoint stationary
% heirarchical nonlinear diffusions, which will give the zero cost
% points for the rate function.
%\paragraph{The general form of the LDP}

% In fact we will show the same LDP for the object:
% \begin{equation} \label{eq:occ_meas}
% M_\delta^{N,J}=\frac{1}{J}\sum_{j=1}^{J}\delta_{\mu_{[(j-1)\delta,j\delta]}^{N}} \in P(P(C[0,\delta]:S)),
% \end{equation}
% where we define:
% \[
% \mu_{[(j-1)\delta,j\delta]}^{N} := \frac1N \sum_{i=1}^N \delta_{( X^{i,N}_s)_{(j-1)\delta \leq s \leq j\delta}}.
% \]
% under the same assumptions, the latter satisfies a LDP with rate function $J^\delta$ for distributions satisfying enpoint stationarity (and $+\infty$ otherwise.

\subsection{Application to McKean-Vlasov steady states} One of the interesting direct consequences of our result is the stability of the particle simulation of McKean-Vlasov steady-states, with large deviations bounds.

\begin{definition}[McKean steady-states]\label{dfn:steady} Let $\lambda \in P(P(\mathbb T^d))$ be given and consider the time interval $[0,\delta]$. A (hierarchical) \textbf{McKean steady state} with invariant distribution $\lambda$ is any non-controlled hierarchical diffusion $(B,X,W)$ of mean-field type (satisfying Definition~\ref{def:HCD} with $V \equiv 0$) which is time-shift invariant and with $\mathrm{law}(B_t) = \lambda$ for all $t$.
\end{definition}
\begin{lemma} Assume the conditions of Proposition~\ref{pro:improved_optim_gen} hold true. Then $\lambda \in P(P(\mathbb T^d))$ is the invariant distribution of a (hierarchical) McKean steady state if and only if $I(\lambda)=0$.
\end{lemma}
\begin{proof} If $I(\lambda) = 0$, then Proposition~\ref{pro:improved_optim_gen} ensures the existence of time-shift invariant HCD system with vanishing control. Conversely, by definition of $I$, any such system satisfies $I(\lambda)=0$.
\end{proof}
\begin{remark} Assume that the classical McKean-Vlasov dynamics of the form
\[
d X_t = b(X_t, \mathrm{law}(X_t))dt + \sigma(X_t,\mathrm{law}(X_t)) d W_t
\]
is well-posed in the following sense.
For any initial $\mathrm{law}(X_0)$ there is a unique deterministic element $\mathrm{law}((X_t)_{t \geq 0}) \in P(C(\mathbb R_+, \mathbb T^d))$ with the prescribed initial condition on $\mathrm{law}(X_0)$ such that $X$ is a weak sense solution of the SDE above. Then any (hierarchical) McKean steady state in the sense of Definition~\ref{dfn:steady} is necessarily a classical McKean solution in the sense that denoting $B_0 \sim \lambda $, $(B_t)_{t \geq 0}$ is of the form $B_t = \mathrm{law}(X_t \mid B_0)$. In other words, conditionally on $B_0$, $X_t$ is the unique classical McKean solution, and $\lambda$ is left invariant by the McKean flow.\end{remark}

% \begin{definition} A McKean-Vlasov dynamic of the form
% \[
% d X_t = b(X_t, \mathrm{law}(X_t)) + \sigma(X_t,\mathrm{law}(X_t)) d W_t
% \]
% is said to be well-posed (in the weak sense), if for any initial $\mathrm{law}(X_0)$ there is a unique \new{(do we mean strong in $\mathrm{law}((X_t)_{t \geq 0})$ and weak in $(X_t)_{t \geq 0}$)?} pair $(X_t)_{t \geq 0}$ and $\mathrm{law}((X_t)_{t \geq 0})$ that solve the SDE above together with the initial condition on $\mathrm{law}(X_0)$. A \textbf{McKean steady state} is an element $\lambda \in P(P(\mathbb T^d))$ \new{(in the discussion below we seem to be allowing different types of steady states. should we spell out how they are connected to this definition? to each steady state here do we just integrate in time to get the time dependent version?)}  such that denoting $B_0 \sim \lambda $, the solution $B_t = \mathrm{law}(X_t \mid B_0)$ of the McKean dynamics with random initial condition $B_0$ is distributed according to $\lambda$ for all $t \geq 0$ (i.e., $\lambda$ is left invariant by the McKean flow).
% \end{definition}

% \begin{remark} Well-posedness implies that steady solutions $B$ of McKean dynamics are $\sigma(B_0)$-measurable.
% \end{remark}

As with any non-linear dynamical system, McKean dynamics can exhibit various types of non-unique steady states: multiple stationary points (constant in time), a traveling wave (periodic in time, as for the noisy Sakaguchi-Kuramoto  model, see~\cite{vukadinovic2025traveling}), or even possibly chaos (with support on strange attractors, see~\cite{nakagawa1993collective}).

Our upper bound results yield the following.

\begin{corollary} Let Assumption~\ref{ass:sol_unique} hold true. Let $ \mathcal O
\subset  P(P(\mathbb T^d))$ denote any open set containing all McKean invariant distributions in $P(P(\mathbb T^d))$ per Definition~\ref{dfn:steady}. Then there is $c_{\mathcal O}>0$ such that, irrespective of the relative speeds of $T$ and $N$ to infinity,
\[
\limsup_{N,T \to + \infty}\sup_{\boldsymbol{x}^N \in \mathbb T ^{dN} } \frac{1}{NT} \log \mathbb P_{\boldsymbol{x}^N} [ M^{N,T} \notin \mathcal{O} ] \leq - c_{\mathcal O} < 0 .
\]
\end{corollary}

This corollary asserts that the time occupation measure $M^{N,T}$ of the collective particle dynamics converges in probability towards the set of McKean steady states, exponentially fast with speed $N \times T$ and uniformly in $N,T$.

In a similar way, as usual, the full LDP (under all the considered assumptions)
allows us to rigorously obtain, via the Gibbs conditioning principle, the variational expression of rare macroscopic events sustained on very large time intervals.

\section{Laplace principles and representation formulas} \label{sec:Laplace}

\subsection{Laplace principles}

We are concerned with the large deviation properties of $\{ M^{N,T} \}$ defined by~\eqref{eq:occ_meas} as $T$
and $N$ tend to $\infty$, as well as those of $\{ M^{\delta,N,J}\}$ defined by~\eqref{eq:occ_meas_disc} when $J$
and $N$ tend to $\infty$. To study these questions, we use the Laplace
principle formulation and representations for exponential integrals.

We will also be concerned with dependence on the initial condition. The
strongest notion of uniformity is the following. \ Let $\boldsymbol{x}%
^{N}\doteq\{x^{i,N}\}_{i=1}^{N}$ be deterministic, and let $E_{\boldsymbol{x}%
^{N}}$ denote expected value given $X_{0}^{i,N}=x^{i,N},i=1,\ldots,N$. 

For simplicity, we first expose the Laplace principle for $\{ M^{N,T} \}$. We say
that the \textbf{uniform Laplace principle upper bound} holds with rate function
$I:P(P(\mathbb T^d))\rightarrow\lbrack0,\infty]$ if $\{\lambda:I(\lambda)\leq\alpha\}$
is compact for each $\alpha<\infty$ and if for any bounded and continuous
function $K:P(P(\mathbb T^d))\rightarrow\mathbb{R}$
\begin{equation}\label{eqn:LDUB}
\limsup_{T,N\rightarrow\infty}\sup_{\boldsymbol{x}^{N}\in (\mathbb T^d)^{N}}\frac{1}%
{NT}\log E_{\boldsymbol{x}^{N}}\left[ e^{-NTK(M^{N,T})} \right] \leq
-\inf_{\lambda\in P(P(\mathbb T^d))}\{I(\lambda)+K(\lambda)\}.
\end{equation}
We say the \textbf{uniform Laplace principle lower bound} holds with rate function $I$
if for any bounded and continuous function $K:P(P(\mathbb T^d))\rightarrow\mathbb{R}$%
\begin{equation}\label{eqn:LDLB}
\liminf_{T,N\rightarrow\infty} \inf_{\boldsymbol{x}^{N}\in (\mathbb T^d)^{N}}\frac{1}%
{NT}\log E_{\boldsymbol{x}^{N}}\left[ e^{-NTK(M^{N,T})} \right] \geq
-\inf_{\lambda\in P(P(\mathbb T^d))}\{I(\lambda)+K(\lambda)\}.
\end{equation}
The uniform Laplace principle holds with rate $I$ if both the upper and lower bounds
are valid. The uniform Laplace principle is equivalent to the uniform large deviations
principle for random variables in a Polish space, and the upper (resp., lower)
Laplace principle bound  implies the upper (resp., lower) large deviation
bound (with possibly different rate functions for the two bounds).
Furthermore,
for both the upper and lower bounds,
it is sufficient to verify \eqref{eqn:LDUB} or \eqref{eqn:LDLB}, as appropriate,
for just the class of Lipschitz continuous test functions $K$ \cite[Section 1.2]{DupuisEllis1997} and  \cite[Proposition
1.14]{buddup4}.

Let $\delta>0$ be given. The case of $\{\mathcal M^{\delta,N,J} \}$ is strictly analogous, and the Laplace principle applies to the cumulant generating function defined by
\[
-\frac{1}{\delta NJ}\log E_{\boldsymbol{x}%
^{N}}\exp\left\{  -\delta NJ\mathcal{K}(\mathcal{M}^{\delta,N,J})\right\}
\]
as $N\rightarrow\infty$ and $J\rightarrow\infty$, where $\mathcal{K}:P(P(C([0,\delta]:\mathbb T^d)))\rightarrow
\mathbb{R}$ is bounded and continuous or bounded and Lipschitz continuous.

In the present work, we will first prove a uniform Laplace principle for $\{\mathcal M^{\delta,N,J} \}$. The following lemma shows that it can then be obtained for $\{ M^{N,T} \}$ using a contraction principle.

\begin{lemma} If for some $ \delta > 0$ a uniform LDP holds for $\{\mathcal M^{\delta,N,J} \}$ with rate function $J^\delta_{\mathrm{ES}}$ and speed $\delta J N$, then a uniform LDP holds  for $\{ M^{N,T} \}$ with rate function $I$ and speed $NT$, and the rate function $I$ is in fact independent of $\delta$.
\end{lemma}
\begin{proof} We use that the uniform LDP is implied for $\{\mathcal M^{\delta,N,J}\}$ with rate function $J^\delta_{\text{ES}}$ if \eqref{eqn:LDUB} and \eqref{eqn:LDLB} hold for any Lipschitz continuous test function $K$ with Lipschitz constant $\kappa<\infty$.
Define $M^{\delta,N,J}$ by requiring that for $A\subset P(\mathbb T^d)$
\[
M^{\delta,N,J}(A) = \frac1\delta \int_0^\delta \mathcal M^{\delta,N,J}\left(\left\{\beta:\, \beta_s \in A\right\}\right) ds ,
\]
which satisfies the Laplace principle for the contracted rate function $I$ by construction.

If $J_T=\left\lfloor T/\delta\right\rfloor $ and $T\geq1$, then by definition
\[
\left\Vert M^{\delta,N,J_T}-M^{N,T}\right \Vert _{\text{TV}}\leq2\delta/T,
\]
where $\left\Vert \cdot\right\Vert _{\text{TV}}$ denotes the total variation which dominates the Levy-Prohorov metric. Replacing $M^{N,T}$ by  $M^{\delta,N,J_T}$ in the cumulant generating function, we obtain an ${2 \delta \kappa}/{T}$ error which vanishes when $T \to + \infty$. Moreover, since $T-\delta < \delta J_T \leq T$ and $|K| \leq \Vert K \Vert_\infty$, replacing the speed $NT$ by $\delta N J_T$ (both in the exponent and in the normalization of the cumulant generating function) induces an additional error at most $2 \Vert K \Vert_\infty \delta / T$, which also vanishes when $T \to +\infty$, showing the Laplace principle for $M^{N,T}$ with the same rate.
Let now $\delta_{i}>0,i=1,2$.
Denoting $J_{i,T}=\left\lfloor
T/\delta_{i}\right\rfloor ,i=1,2$, we have then $\left\Vert M^{\delta_{1},N,J_{1}
}-M^{\delta_{2},N,J_{2}}\right\Vert _{\text{TV}}\leq2(\delta_{1}+\delta
_{2})/T$, and by the same argument we obtain the same limit for the cumulant generating function. By uniqueness of rate functions the rate must be
independent of $\delta$.
\end{proof}

\subsection{Representation formula}

In order to study Laplace principles associated to $\{ \mathcal{M}^{\delta,N,J}\}$ as defined by~\eqref{eq:occ_meas_disc}, we use a control representation of the corresponding (pre-limit) cumulant generating function.

% The large deviation proofs will make use of the controlled empirical measure
% \[
% \bar{\mu}_{t}^{N}(dx)=\frac{1}{N}\sum_{i=1}^{N}\delta_{\bar{X}_{t}^{i,N}}(dx)
% \]
% where
In order to state the control representation, we define a class of admissible controlled particle systems by
\begin{equation}
d\bar{X}_{t}^{i,N}=b(\bar{X}_{t}^{i,N},\bar{\mu}_{t}^{N})dt+\sigma(\bar{X}%
_{t}^{i,N},\bar{\mu}_{t}^{N})dW_{t}^{i}+\sigma(\bar{X}_{t}^{i,N},\bar{\mu}%
_{t}^{N})V_{t}^{i,N}dt, \label{eqn:sdeNcont}%
\end{equation}
where $\bar \mu^N_t \doteq (\sum_{i=1}^N \delta_{\bar X^{i,N}_t})/N$, $\bar{X}_{0}^{i,N}=x^{i,N},i=1,\ldots,N$, and the quadratic control cost is given by
\[
E\left[  \frac{1}{N}\frac{1}{T}\int_{0}^{T}\sum_{i=1}^{N}\frac{1}{2}\left |
V_{t}^{i,N}\right  | ^{2}dt\right]  .
\]
We will assume that $\{ W^{i} \}_{i=1}^N$ are independent Brownian motions with respect to some unspecified filtration $\{\mathcal{F}_{t}\}_{t=0}^{\infty}$.   %that satisfies the usual
%conditions (for example, it may be the filtration generated by $\{W^i_t,1=1,\ldots\}$ or a right-continuous enlargement of a larger filtration).
Controls are constrained to be progressively measurable with respect to
$\{\mathcal{F}_{t}\}_{t=0}^{\infty}$ %.  To be precise, let $\mathcal{A}^{N,T}$ be the set of
%$\mathcal{F}_{t}$-progressively measurable $\{V^{i,N}\}_{i=1}^{N}$
and such that
\[
P\left\{  \int_{0}^{T}\sum_{i=1}^{N}\left| V_{t}^{i,N}\right |
dt<\infty\right\}  = 1.
\]
As in the rest of this work, one can take for the filtration the full canonical filtration generated by the controlled particle system, the controls (in their relaxed formulation), and the Brownian motions themselves.
%Let also
% \[
% \mathcal{A}_{b}^{N,T}\doteq\left\{  \{V^{i,N}\}_{i=1}^{N}\in\mathcal{A}%
% ^{N,T}:\int_{0}^{T}\sum_{i=1}^{N}\Vert V_{t}^{i,N}\Vert ^{2}dt\leq
% C\text{ w.p.1 for some }C<\infty\right\}
% \]

We have the following general representation. %where for use later on we generalize the function $K$ in the statement.
Let $\boldsymbol{X}^N_t=(X^{1,N}_t,\ldots , X^{N,N}_t )$ and similarly for $\bar{\boldsymbol{X}}^N_t$.
%\footnote{PD - We would like to use the RE expression for the L2 norm of the control to remove the assumption of strong uniqueness of the solution to (\ref{eqn:sdeNcont}). If so, be sure to include here what is required for this RE result. In the book with A., we did not need anything about the solution to the controlled SDE, but did need to show a weak continuity property of the deterministic mapping on the space of controls with uniformly bounded costs.}
\begin{theorem}
\label{thm:rep} Assume there is a unique strong solution to (\ref{eqn:sdeN}) for
each deterministic initial condition $\boldsymbol{x}^{N}\in (\mathbb T^d)^{N}$ (Assumption~\ref{ass:sol_unique}).
Then for any bounded and
measurable test function
\[
K:C([0,T]:(\mathbb T^d)^N) \rightarrow\mathbb{R},
\]
it holds that
\begin{align*}
& -\frac{1}{NT}\log E_{\boldsymbol{x}^{N}}\left[  e^{-NTK(\boldsymbol{X}^N)}\right] \\
& \qquad = \min_{\boldsymbol{X}^N ,  \{V^{i,N}\}_{i=1}^{N},\{\mathcal{F}_{t}\}_{t=0}^{\infty}}E_{\boldsymbol{x}^{N}%
} \left ( \left[  \frac{1}{N}\frac{1}{T}\int_{0}^{T}\sum_{i=1}^{N}\frac{1}{2}\left |
V_{t}^{i,N}\right | ^{2}dt+K(\bar{\boldsymbol{X}}^N)\right] \, : \, \eqref{eqn:sdeNcont}  \right).
\end{align*}
% where
% \[
% \bar{M}^{N,T}(d\mu)=\frac{1}{T}\int_{0}^{T}\delta_{\bar{\mu}_{s}^{N}}%
% (d\mu)ds.
% \]
%The analogous statement holds if $\mathcal{A}^{N,T}$ is replaced by
%$\mathcal{A}^{N,T}$.
\end{theorem}
\begin{proof}
We will use a special case of Proposition~\ref{pro:entr} (proven in Appendix~\ref{sec:App_repr}).
To be specific,
we use only a special case since the coefficients do not depend on $\beta$,
and the requirement that $(\beta, \bar{X},V)$ be an HCD is then just the claim that $\bar{X}$ is a weak solution to the controlled SDE. Then we take $\beta$ to be $\bar{\boldsymbol{X}}^N$, and the Proposition shows that
%The distribution of the controlled particle system $\bar{\boldsymbol{X}}^N$ being given, to check that
the relative entropy $\mathcal R(\mathrm{law}(\bar{\boldsymbol{X}}^N)  \Vert \mathrm{law}(\boldsymbol{X}^N ))$ has a control representation precisely given by the minimum control cost (with prescribed distribution) as stated in the theorem. The result then follows using the standard relative entropy representation for exponential integrals.
%Donsker-Varadhan convex duality for relative entropy.
\end{proof}

\begin{remark} This theorem is a slight variant of the one used in previous works (\cite{BudDupFis12,buddup4}). In the present version, we only need pathwise uniqueness of the non-controlled SDE on the one hand, but on the other hand, the filtration in the minimization problem is not fixed, which is weaker. This variant turns out to be sufficient to deal with the considered weak convergence techniques.
\end{remark}
We now consider the cumulant generating function
\[
V^{\delta,N,J}(\boldsymbol{x}^{N})=-\frac{1}{\delta NJ}\log E_{\boldsymbol{x}%
^{N}}\exp\left\{  -\delta NJ\mathcal{K}(\mathcal{M}^{\delta,N,J})\right\}
\]
with test function $\mathcal{K}:P(P(C([0,\delta]:\mathbb T^d))) \to \mathbb R$ and the occupation measure of the pathwise particle empirical distribution $\mathcal{M}^{\delta,N,J} \in P(P(C([0,\delta]:\mathbb T^d)))$ defined by~\eqref{eq:occ_meas_disc}. %The control representation for $V^{\delta,N,J}(\boldsymbol{x}^{N})$ can be
%re-interpreted as corresponding to an imbedded discrete time control problem with times $\{0,\delta,\ldots,\delta J\}$.
Denoting the controlled occupation measure by
%Using that $(\bar{M}_{j}%
% ^{\delta,N,J},\boldsymbol{\bar{X}}_{\delta j}^{N})$ with
\[
\bar{\mathcal{M}}^{\delta,N,J}(d\beta)=\frac{1}{J}\sum_{k=1}^J%
\delta_{\bar{\mu}_{[(k-1)\delta,k\delta]}^{N}}(d\beta), % \qquad \bar{\mathcal{M}}^{\delta,N,J}(d\beta)=\bar{\mathcal{M}}_{J}^{\delta,N,J}(d\beta)
\]
% and
% \[
% \boldsymbol{\bar{X}}_{\delta j}^{N}=(\bar{X}_{\delta j}^{1,N},\ldots,\bar
% {X}_{\delta j}^{N,N}),
% \]
we have the following.

\begin{corollary}
\label{cor:delta_rep}
Under the assumptions of Theorem~\ref{thm:rep}, one has the hybrid discrete-continuous time
representation
\begin{align*}
& V^{\delta,N,J}(\boldsymbol{x}^{N})= \\
& \qquad \min_{\boldsymbol{X}^N ,  \{V^{i,N}\}_{i=1}^{N},\{\mathcal{F}_{t}\}_{t=0}^{\infty}}   \left(\mathbb{E}_{\boldsymbol{x}^{N}} \left[  \frac{1}{N}\frac
{1}{\delta J}\sum_{i=1}^{N}\sum_{j=1}^{J}\frac{1}{2}\int_{0}^{\delta
}\left | V_{(j-1)\delta+t}^{i,N}\right | ^{2}dt+\mathcal{K}(\bar{\mathcal{M}}^{\delta
,N,J})\right]  \, : \, \eqref{eqn:sdeNcont}    \right).
\end{align*}
% in which the restricted set of admissible controls  $\mathcal{A}_{b,\delta}^{N,J} \subset \mathcal{A}_{b}^{N,T}$ are defined as follows: on each interval $[j\delta,j\delta+\delta]$ the control $V_{t}%
% ^{i,N}$ is of the form $U_{t}^{i,N}(\bar{\mathcal{M}}_j^{\delta,N,J},\boldsymbol{\bar
% {X}}_{\delta j}^{N})$, where for each $(m,\boldsymbol{x})$, $U_{t}%
% ^{i,N}(m,\boldsymbol{x})$ is a progressively measurable function of the Brownian filtration
% $\sigma(\boldsymbol{W}_{s}^{N}-\boldsymbol{W}_{j\delta}^{N},0\leq s\leq t)$
% for $t\in\lbrack j\delta,j\delta+\delta]$, together with the boundedness and
% square integrability conditions assumed for $\mathcal{A}_{b}^{N,T}$.
\end{corollary}

\section{Relaxed hierarchical systems}\label{sec:relax_HCD}

\begin{notation} For distributions on product of standard Borel (Polish) spaces, \textit{e.g.} $g \in P( \mathcal X_1 \times \mathcal X_2 \times \cdots  )$, we denote by $$[g]_i$$ the marginal distribution for the $i$-th component, and $$[g]_{i \mid j}( d x_i \mid x_j)$$ a measurable representative of the conditional distribution of the $i$-th component given the $j$-th. The notation is straightforwardly extended to multi-indices.
\end{notation}

We next provide the extension of the definition of hierarchical controlled diffusions in the sense of Definition~\ref{def:HCD} to relaxed controls.
This extension will be instrumental in handling the topological weak convergence arguments in the proof of the Laplace upper bound in Section~\ref{sec:up} below.

We take as given $\delta>0$ defining a time interval $[0,\delta]$ (although as noted the rate function is eventually shown be independent of $\delta$). Here and throughout the paper, we consider the following spaces:
$$\mathcal{B}^{\delta}\doteq P(C([0,\delta]:\mathbb T^d))$$ which will correspond to the pathwise empirical distribution of particles (in the large sample size limit), $$\mathcal{X}^{\delta}\doteq C([0,\delta]:\mathbb T^d),$$ which will correspond to a single particle trajectory,
$$\mathcal{W}^{\delta}\doteq C([0,\delta]:\mathbb{R}^{p}),$$ which will correspond to the Brownian noise of a single particle, and
\[
\mathcal{R}^{\delta}_{1}\doteq\left\{  r\in\delta P(\mathbb{R}^{p}\times\lbrack
0,\delta]):[r]_{2}(ds)=ds,\int_{\mathbb{R}^{p}\times\lbrack0,\delta
]}\left | v\right | r(dv\times ds)<\infty\right\}  ,
\]
which denotes the space of relaxed controls applied to a single particle. The topology for
the space $\mathcal{R}_{1}^\delta$ of relaxed controls is weak
convergence of probability measures on the variables $(v,s)$ plus convergence
of first moments with respect to $v$, and we will denote by $r_t$ a regular conditional distribution satisfying
\[
r_t( d y ) dt = r( dy dt) .
\]

The Polish canonical space on which relaxed HCD systems are defined is denoted
\[
\mathcal{Z}^\delta \doteq\mathcal{B}^{\delta}\times\mathcal{X}^{\delta}\times\mathcal{R}^{\delta}_{1}%
\times\mathcal{W}^{\delta}.
\]
If $g$ is a probability over $\mathcal Z ^\delta$, it can be represented by random variables on the canonical probability space $(\mathcal{Z}^\delta,B(\mathcal{Z}^\delta),g)$ which are typically denoted by%
\begin{align*}
B_{t}(\beta,\varphi,r,w)  &  \doteq\beta_{t} \\
\bar{X}_{t}(\beta,\varphi,r,w)  &  \doteq \varphi_{t}\\
R(d v d t ;\beta,\varphi,r,w)  &  \doteq r(d v ,  d t )\\
W_{t}(\beta,\varphi,r,w)  &  \doteq w_{t}
.
\end{align*}
The filtration used on $(\mathcal{Z}^\delta,B(\mathcal{Z}^\delta))$ is the Borel filtration
$${\mathcal{F}}%
_{t}\doteq\sigma\{\beta,\{\varphi_{s},r(dv\times\lbrack0,s]),w_{s}\},0\leq
s\leq t\}\}  $$
generated by the restrictions on time intervals (natural filtration) of the controlled process, the relaxed control and the Brownian motion, augmented initially with the target distribution $\beta$. Note that if under a probability $g \in P( \mathcal{Z}^\delta )$ one has $\int_0^\delta | v | r(dv dt) < + \infty $ $g$-almost everywhere, then the control process $ \{ V_t \}_{t = 0} ^\delta  = \int_{\mathbb R ^p} v r_t(dv) \in \mathbb L^1([0,\delta] : \mathbb R ^p)$ is by construction progressively measurable.

We can now define the relaxed notion of HCD.
\begin{definition}
[relaxed Hierarchical Controlled Diffusion]%
\label{def:HCD_relaxed} Let $b: \mathbb T^d \times P(\mathbb T^d) \to \mathbb R ^d $ and $\sigma: \mathbb T^d \times P(\mathbb T^d) \to \mathbb R ^{d \times p } $ be measurable bounded coefficients. We say that $g \in P(\mathcal{Z}^\delta  )$ is the distribution of a relaxed hierarchical controlled diffusion (denoted $\mathrm{(rHCD)}_{b,\sigma}$)  if the quadruplet $(B,\bar{X},R,W) \in \mathcal Z ^\delta $ with canonical filtration and distribution $g \in P(\mathcal Z ^\delta)$ is such that the $(B,\bar{X},V,W)$ with control satisfying
\[
V_t \doteq \int_{y \in \mathbb R ^p} y R_t (d y)
\]
is an $\mathrm{(HCD)}_{b,\sigma}$ system in the sense of Definition~\ref{def:HCD}.
\end{definition}

\begin{remark}\label{rem:exists_RC_filt} As mentioned before, a hierarchical relaxed controlled system on any given filtered probability space is again a hierarchical relaxed controlled system on the canonical filtered probability space. %It is also a relaxed HCD for the right-continuous augmentation $(\mathcal G_{t^+})_{t \geq 0}$ of its canonical filtration by Blumenthal's 0-1 law for Brownian motion.\footnote{PD - We certainly need a comment like this. We put one in the paper BDF, and though the argument we gave did not directly use the zero-one law it uses the same set of ideas. Perhaps a proof based on the zero-one law is more direct, in which case it would be nice to put in as a lemma.}
\end{remark}
The following lemma yields a standard characterization of an $\mathrm{(rHCD)}_{b,\sigma}$ in terms of martingales. It is a direct application of the usual martingale characterization of Brownian motion and martingale formulation of SDEs (\textit{Nota Bene}: the construction of the countable family is routine and is usually obtained using a basis of linear and quadratic or trigonometric functions, -- smoothly cut-off outside arbitrarily large balls in $\mathbb R ^p$) .
\begin{lemma}\label{lem:mart_rep} Let $g \in P(\mathcal Z^\delta)$ be given. Assume that $[g]_4( \{ w: \,  w_0 = 0 \}) = 1$ and that $[g]_{1,2}(d \beta d \varphi ) = \beta( d \varphi ) [g]_{1}( d \beta )$ (hierarchy condition). For $\mu \in P(\mathbb T ^d)$, $x \in \mathbb T ^d$, $v \in \mathbb R^{p}$ and $z \in \mathbb R ^p$, let
\begin{align*}
& \mathcal{A}_{\mu}f(x,v,z)\doteq   \left\langle b(x,\mu)+\sigma(x,\mu)v,D_{x}f(x,z)\right\rangle \\
& \qquad +\frac{1}{2}\mathrm{tr}\left[  (\sigma\sigma^{T})(x,\mu)D_{x}^{2}f(x,z)\right]
+\frac{1}{2}\mathrm{tr}\left[  D_{z}^{2}f(x,z)\right]  + \sum_{k=1}^{d}\sum_{l=1}^{p}%
\sigma_{k,l}(x,\mu)\frac{\partial^{2}f}{\partial x_{k}\partial z_{l}}(x,z).
\end{align*}

There is a countable collection $\mathcal D \subset C^{2}_c(\mathbb T ^d \times\mathbb{R}^{p})$ of $C^2$ functions with compact support such that if for all $f \in \mathcal D$
\[
t \mapsto f(\varphi_{t},w_{t})-f(\varphi_{0},w_{0})-\int_{0}^{t}\int_{\mathbb{R}^{p}%
}\mathcal{A}_{\beta_s}f(\varphi_{s},v,w_{s})r_{s}(dv)ds
\]
is a martingale with respect to the canonical filtration $\mathcal G _t$ under the probability $g(d \beta d \varphi d r d w)$, then $g \in \mathrm{rHCD}_{b,\sigma}$.
\end{lemma}
\begin{remark} It is standard to express the martingale property in the lemma above as a vanishing expectation under a countable collection of times and test functions. This will turn out to be useful in the upper bound proof of Section~\ref{sec:up} to prove that a certain random distribution almost surely lies in $\mathrm{rHCD}_{b,\sigma}$.
\end{remark}
The lemma above shows clearly that the property of being a rHCD system is a fiberwise constraint, in the following sense:
\begin{lemma} $\mathrm{rHCD}_{b,\sigma}$ is a fiberwise property in the following sense. Let $g \in \mathrm{rHCD}_{b,\sigma} $ and consider the disintegration $g(\cdot,\beta) = [g]_{2,3,4 \mid 1}( \,\cdot \mid \beta) [g]_{1}(d\beta)$. Then $[g]_{1}(d \beta)$-almost everywhere, $ [g]_{1,2,3,4 \mid 1}(\,\cdot \mid \beta) \in \mathrm{rHCD}_{b,\sigma}$.
\end{lemma}
The following proposition lists the topological properties of the set $\mathrm{rHCD}_{b,\sigma}$ and the associated quadratic cost.

\begin{proposition}\label{pro:rHCD}  Let $b: \mathbb T^d \times P(\mathbb T^d) \to \mathbb R ^d $ and $\sigma: \mathbb T^d \times P(\mathbb T^d) \to \mathbb R ^{d \times p } $ be continuous bounded coefficients, and let $\delta > 0$ be given. For $g \in P( \mathcal Z ^\delta )$, define the quadratic cost function :
	\begin{equation}\label{eq:quad_cost} 
		\mathcal C(g) \doteq
		\begin{cases} \displaystyle
		 \frac{1}{2 \delta} \int_{\mathcal R _1} \int_0^\delta \int_{\mathbb R ^p}|y|^2 r(dy dt)[g]_3(d r ) \qquad &g \in \mathrm{rHCD}_{b,\sigma}, \\
		+ \infty\qquad &\text{else} .
		\end{cases}
	\end{equation} 
The subset $\mathrm{rHCD}_{b,\sigma} \subset P( \mathcal Z ^\delta ) $ is non-void and convex, and $\mathcal C $ is convex, lower semi-continuous and has compact level sets. In particular, the bounded cost subsets $\mathrm{rHCD}_{b,\sigma} \cap \{ \mathcal C \leq M \}$ with finite $M$ are closed.
\end{proposition}

The proof of this proposition and of other properties of rHCD systems are postponed to Appendix~\ref{sec:proof_rHCD}, for two reasons:  first, the material is similar to classical results on relaxed controls, and second very similar arguments will be detailed in Section~\ref{sec:up} on the Laplace upper-bound. In particular, the fact that the subset $\mathrm{rHCD}_{b,\sigma}$ is non-void is a consequence of the results of Section~\ref{sec:up}. %, and Section~\ref{sec:up} does not require Proposition~\ref{pro:rHCD}.

\section{Upper bound analysis}\label{sec:up}

In this section, we prove the uniform Laplace upper bound (in the sense of Section~\ref{sec:Laplace}) corresponding to the LDP upper bound of Theorem~\ref{thm:LDP_disc}. The proof does not rely on Assumption~\ref{ass:non-MF} or~\ref{ass:elliptic} on the diffusion coefficient. The theorem is the following.
\begin{theorem}
\label{thm:LP_upper} Assume that $b:\mathbb{T}^d\times P(\mathbb{T}^d)\rightarrow\mathbb{R}^{d}$ and
$\sigma:\mathbb{T}^d\times P(\mathbb{T}^d)\rightarrow\mathbb{R}^{d\times p}$ are continuous and that the mean-field particle system is well-posed in the sense of Assumption~\ref{ass:sol_unique}. Let $\delta > 0$ be a given time window size. Then, for any bounded continuous $\mathcal K : P(P(C([0,\delta]:\mathbb T ^d))) \to \mathbb R$ it holds:
\[
\limsup_{J,N\rightarrow\infty}\sup_{\boldsymbol{x}^{N}\in \mathbb{T}^{N\times d}}\frac
{1}{\delta NJ}\log \mathbb{E}_{\boldsymbol{x}^{N}}\left[  e^{-NJ\delta \mathcal{K}(\mathcal M^{\delta,N,J}%
)}\right]  \leq - \inf_{h \in P(P(C([0,\delta]:\mathbb{T}^d)))}\{J^{\delta}_{\mathrm{ES}}(h ) + \mathcal{K}(h)\},
\]
% uniformly with respect to initial conditions and the relative speed between $N \to +\infty$ and $J \to + \infty$, the time blocks occupation measure~\eqref{eq:occ_meas_disc} of the particles' pathwise empirical measure satisfies the Laplace Principle upper bound in $P(P(C([0,\delta] : \mathbb T^d)))$ with speed $\delta N J$ and
with rate function $J^\delta_{\mathrm{ES}}$ as defined as in Theorem \ref{thm:LDP_disc}.
\end{theorem}

\subsection{The hierarchical empirical measure}
To prepare for this, we first state and prove several lemmas. Given controls $\{V^{i,N}\}_{i=1}^{N}%
$ of the controlled particle system in the representation formula, we define relaxed versions
($j=1,\ldots,J$) $R_{j}^{i,N}\in\delta P(\mathbb{R}^{p}\times\lbrack0,\delta])$ according to usual correspondence
\[
R_{j}^{i,N}(A\times B)=\int_{B}1_{\{V_{(j-1)\delta+s}^{i,N}\}}(A)ds,\quad
B\in\mathcal{B}([0,\delta]),\quad A\in\mathcal{B}(\mathbb{R}^{p}).
\]
Recalling the definition for the (time shifted) pathwise particle empirical distribution $$\bar \mu_{[t,t + \delta]}^N =  \frac{1}%
{N}\sum_{k=1}^{N}\delta_{\{\bar{X}_{t+s}^{k,N}\}_{s=0}^{\delta}%
},$$ a key object will be the empirical measure
\begin{align*}
&  G^{\delta,N,J}(d\beta,d\varphi,dr,dw) \doteq \\
& \qquad \frac{1}{JN}\sum_{j=1}^{J} \sum_{i=1}^{N}  \delta_{\bar \mu^N_{[(j-1)\delta ,j\delta]}}(d\beta) \delta_{\{\bar{X}_{(j-1)\delta+s}%
^{i,N}\}_{s=0}^{\delta}}(d\varphi)\delta_{R_{j}^{i,N}}(dr)\delta_{\{W_{(j-1)\delta
+s}^{i,N}-W_{(j-1)\delta}^{i,N}\}_{s=0}^{\delta}}(d w),
\end{align*}
which takes values in the space of probability measures on the Polish space
$\mathcal{Z}^\delta \doteq\mathcal{B}^{\delta}\times\mathcal{X}^{\delta}\times\mathcal{R}^{\delta}_{1}%
\times\mathcal{W}^{\delta}$ used to define the distribution of a relaxed hierarchical controlled system in Section~\ref{sec:relax_HCD}.
%and consider $G^{\delta,N,J}$ as a random element of
%$P(\mathcal{Z}^\delta,B(\mathcal{Z}^\delta))$. Note that for each $r\in\mathcal{R}^{\delta}_{1}$ we can write $r(dv\times
%ds)=r_{s}(dv)ds$, where $s\rightarrow r_{s}(dv)\in P(\mathbb{R}^{d})$.

The measure $G^{\delta,N,J}$ is an empirical distribution in both time blocks and
particle indices. It encodes the joint empirical distribution of four components. The last three components are individual: (i) the trajectory
of a tagged particle, (ii) the associated control recorded as a relaxed control, and (iii) the trajectory of the associated driving Brownian motions.
The first component is collective: it records information at a macroscopic level by forming the pathwise empirical particle distribution.

Taking formally the mean-field limit $N \to + \infty$, we obtain the distribution of a hierarchical controlled system since conditionally on the collective behavior of particles, a single tagged particle is a controlled diffusion with drift $b$ and diffusion coefficient $\sigma$ (both driven by the mean-field input). For $N$ finite, this argument is only approximate, because the driving Brownian motion of a single tagged particle is only approximately independent from the collective dynamics.

\begin{remark}
Before giving proofs we
heuristically discuss $G^{\delta,N,J}$ from the perspective of large deviations. Recall the time block occupation measure of the controlled particles' empirical measure defined by
\begin{equation}\label{eq:bar_M}
\bar{\mathcal{M}}^{\delta,N,J}(d \beta) = \frac{1}{J}\sum_{j=1}^{J}\delta_{\bar{\mu}_{[(j-1)\delta,j\delta]}^{N}}(d\beta) = [G^{\delta,N,J}]_1 \in P(P(C([0,\delta]:\mathbb T^d))).
\end{equation}
According to the representation formula, the associated average quadratic control cost (over particles and time blocks) is precisely the large deviations rate for a prescribed target value of the non-controlled counterpart of $\bar{\mathcal{M}}^{\delta,N,J}$.

Now, fix a collective trajectorial distribution $\beta \in P(C([0,\delta]:\mathbb T^d))$, and consider a small neighborhood $N(\beta)$ of this path. The remaining variables in $G^{\delta,N,J}(N(\beta),d\varphi
,dr,dw)$ enables us to recover what is
happening with particles when conditioned by the collective event $N(\beta)$. For example, $[G^{\delta
,N,J}]_{1,2}(N(\beta),d\varphi)$ identifies the empirical measure
\[
\frac{1}{NJ}\sum_{j=1}^{J}\sum_{i=1}^{N}1_{\{N(\beta)\}}(\bar{\mu}_{[(j-1)\delta,j\delta]}^{N})\delta_{\{\bar{X}_{(j-1)\delta+s}^{i,N}%
\}_{s=0}^{\delta}}(d\varphi),
\]
which (after normalization) recovers the particle empirical distribution when restricted to time blocks
$j$ for which it remains in $N(\beta)$. In the same way, $[G^{\delta,N,J}%
]_{1,3}(N(\beta),dr)$ gives the empirical distribution on the space of
controls for such trajectories. % which we

$G^{\delta,N,J}(N(\beta),d\varphi,dr,dw)$ thus identifies both the control cost to produce
a collective outcome in $N(\beta)$, as well as the constraints encoded in the joint distribution between such controls and the target occupation measure $\bar{\mathcal{M}}^{\delta,N,J}$.

%with a specific distribution.

% of thesconditionally on the rare event in which the collective distribution  $\bar{\mathcal{M}}^{\delta,N,J}$ is concentr

% ated in $N(\beta)$ tells us that the rate function should be expressed as the empirical average  quadratic control cost
% If by using the

% have written in relaxed form%
%(i.e., on the space $\mathcal{R}^{\delta}_{1}$) so that limits are meaningful.

%The main object of interest is the higher level object $B^{N,J}(d\gamma)$
% since it directly identifies $\bar{M}^{N,T}$. However, the remaining parts of
% \

% device of the Skorokhod imbedding we had the almost sure convergence $\bar{\mathcal{M}}^{\delta,N,J} \rightarrow \bar{\mathcal{M}}^{\delta,\infty} $, then $\bar{\mathcal{M}}^{\delta,\infty}_{0}%
% (d\mu)=\bar{\mathcal{M}}_{\delta}^{\delta,\infty}(d\mu), \, \mu\in P(\mathbb T^d)$ is automatic from the definition
% of $\bar{\mathcal{M}}^{\delta,N,J}$, and this motivates Definition
% \ref{def:endpoint_stationary}.

% Under tightness $\bar{\mathcal{M}}^{\delta,\infty}$ will exist at least along a subsequence without
% reference to the other parts of $G^{\delta,N,J}$.
\end{remark}

\subsection{Tightness and the limiting upper bound}
We turn to the first step in the proof of Theorem~\ref{thm:LP_upper}. Denoting the cumulant generating function in the theorem by $V^{\delta,N,J}(\boldsymbol{x}^{N})$, the idea is to carry out the lower bound asymptotic analysis of the cost representation in Corollary~\ref{cor:delta_rep}. To do so, we will first write the
cost on the right hand side of Corollary~\ref{cor:delta_rep} in terms of
$G^{\delta,N,J}$. Using the definition of $G^{\delta,N,J}$ and \eqref{eq:bar_M}
\[
[G^{\delta,N,J}]_{1}(d\beta) = \bar{\mathcal{M}}^{\delta,N,J}(d\beta),
\]
and so we can write%
\[
V^{\delta,N,J}(\boldsymbol{x}^{N})=\inf \mathbb{E}_{\boldsymbol{x}^{N}}\left[  \frac
{1}{\delta}\frac{1}{2}\int_{\mathcal{R}^{\delta}_{1}}\int_{\mathbb{R}^{p}\times
\lbrack0,\delta]}\left | v\right | ^{2}r(dv\times ds)[G^{\delta
,N,J}]_{3}(dr)+\mathcal{K}\left(  [G^{\delta,N,J}]_{1}
\right)  \right]  .
\]

\begin{lemma}
\label{lem:tightness} Assume the conditions of Theorem
\ref{thm:LP_upper}. Assume
also that
\begin{equation}
\mathbb{E}_{\boldsymbol{x}^{N}}\left[  \frac{1}{N}\frac{1}{J}\sum_{i=1}^{N}%
\sum_{j=1}^{J}\int_{0}^{\delta}\left | V_{(j-1)\delta+t}%
^{i,N}\right | ^{2}dt\right] =\mathbb{E}_{\boldsymbol{x}^{N}}\int_{\mathcal{R}^{\delta}_{1}}\int_{\mathbb{R}^{p}\times
\lbrack0,\delta]}\left | v\right | ^{2}r(dv\times ds)[G^{\delta
,N,J}]_{3}(dr) \label{eqn:ent_cost}
\end{equation}
is bounded uniformly in $N$ and $J$. Then the collection of random probability
measures $\{G^{\delta,N,J},N\in\mathbb{N},J\in\mathbb{N}\}$ are tight as elements of $P(\mathcal Z^\delta)$.
\end{lemma}

\begin{proof}
It suffices to prove that each marginal $\{[G^{\delta,N,J}]_{m}\},m=1,2,3,4$
is tight. Let $\mathcal{X}$ be a Polish space. A measurable function
$f:\mathcal{X}\rightarrow\lbrack0,\infty]$ is called a tightness function if
$\{x\in\mathcal{X}:f(x)\leq c\}$ has compact closure for every $c\in
\lbrack0,\infty)$. We can make use of the following facts \cite[Lemma 2.9,
Theorem 2.10, Theorem 2.11]{buddup4}. A collection $\{\psi_{a},a\in A\}\subset
P(\mathcal{X})$ is tight if and only if there is a tightness function $f$ on
$\mathcal{X}$ such that $\sup_{a\in A}\int_{\mathcal{X}}f(x)\psi
_{a}(dx)<\infty$, and if $f$ is a tightness function on $\mathcal{X}$ then
$\mu\rightarrow$ $\int_{\mathcal{X}}f(x)\mu(dx)$ is a tightness function on
$P(\mathcal{X})$. In addition, random variables $\{\Psi_{a},a\in A\}$ taking
values in $P(\mathcal{X})$ are tight (as measure-valued random variables) if
and only if their means $\{\psi_{a},a\in A\}$ given by $\psi_{a}=\mathbb{E}\Psi_{a}$
are tight (as measures).

With respect to relaxed controls, we remark that $r\mapsto\int\left | v\right | ^{2}r(dv\times ds)$ is a tightness function on $\mathcal R_1^\delta$, endowed with its topology including convergence of first moments. Indeed, its level sets are relatively compact for weak convergence (the time marginal is fixed and $|v|^2$ has obviously compact level sets), and on them weak convergence implies convergence of first moments by uniform integrability of $|v|$. Tightness for $\{\mathbb{E}_{\boldsymbol{x}^{N}}[G^{\delta,N,J}]_{3}(dr)\}$ follows from the uniform bound of the assumption. It then follows that $\{[G^{\delta,N,J}%
]_{3}(dr)\}$ is also tight. Since the measure induced by a single Brownian
motion is tight, there is a tightness function $f(b)$ on $\mathcal{W}^{\delta}%
=C([0,\delta]:\mathbb{R}^{p})$ such that $\mathbb{E}f(\{W_{s}\}_{s=0}^{\delta})<\infty
$. Since
\[
\mathbb{E}_{\boldsymbol{x}^{N}}\int_{\mathcal{W}^{\delta}}f(b)[G^{\delta,N,J}]_{4}%
(dw)=\mathbb{E}f(\{W_{s}\}_{s=0}^{\delta}),
\]
we conclude that $\{\mathbb{E}_{\boldsymbol{x}^{N}}[G^{\delta,N,J}]_{4}(dw)\}$ and
$\{[G^{\delta,N,J}]_{4}(dw)\}$ are tight. We next consider the trajectories
\begin{align*}
\bar{X}_{(j-1)\delta+s}^{i,N}=&\bar{X}_{(j-1)\delta}^{i,N}+\int_{(j-1)\delta}^{(j-1)\delta
+s}b(\bar{X}_{t}^{N,i},\bar{\mu}_{t}^{N})dt \\
& \quad +\int_{(j-1)\delta}^{(j-1)\delta+s}%
\sigma(\bar{X}_{t}^{i,N},\bar{\mu}_{t}^{N})dW_{t}^{i}+\int_{(j-1)\delta}%
^{(j-1)\delta+s}\sigma(\bar{X}_{t}^{i,N},\bar{\mu}_{t}^{N})V_{t}^{i,N}dt.
\end{align*}
Because $\mathbb T^d$ (and hence $P(\mathbb T^d)$) are compact and $b$ and $\sigma$ are
continuous, the first two processes in this expression for $\{\bar{X}%
_{s}^{i,N}\}_{s=(j-1)\delta}^{j\delta}$ are tight. The third one is also
tight, owing to the uniform upper bound on (\ref{eqn:ent_cost}). Thus
$\{\bar{X}_{s}^{i,N}\}_{s=(j-1)\delta}^{j\delta}$ is tight, and as in the
last case there is a tightness function $f$ such that $\mathbb{E}_{\boldsymbol{x}^{N}%
}f(\{\bar{X}_{(j-1)\delta+s}^{i,N}\}_{s=0}^{\delta})$ has a finite bound that is
uniform in all $i,j$ and $N$. That means $\{\mathbb{E}_{\boldsymbol{x}^{N}}%
[G^{\delta,N,J}]_{2}(d\varphi)\}$ and $\{[G^{\delta,N,J}]_{2}(d\varphi)\}$ are
tight. Lastly we can use the fact that $\int_{\mathcal{X}^\delta}f(\varphi
)\beta(d\varphi)$ is a tightness function on $P(C([0,\delta]:\mathbb{T}^d))$ and
that
\begin{align*}
\mathbb{E}_{\boldsymbol{x}^{N}}\int_{\mathcal{X}^{\delta}}f(\varphi)[G^{\delta,N,J}%
]_{2}(d\varphi)  &  =\mathbb{E}_{\boldsymbol{x}^{N}}\frac{1}{NJ}\sum_{j=1}^{J}%
\sum_{i=1}^{N}f(\{\bar{X}_{(j-1)\delta+s}^{i,N}\}_{s=0}^{\delta})\\
&  =\mathbb{E}_{\boldsymbol{x}^{N}}\int_{\mathcal{B}^{\delta}}\int_{\mathcal{X}^{\delta}}f(\varphi
)\beta(d\varphi)[G^{\delta,N,J}]_{1}(d\beta)
\end{align*}
is uniformly bounded to show that $\{\mathbb{E}_{\boldsymbol{x}^{N}}[G^{\delta
,N,J}]_{1}(d\beta)\}$ and $\{[G^{\delta,N,J}]_{1}(d\beta)\}$ are tight.
\end{proof}
\medskip

%If $\beta\in\mathcal{B}^{\delta}$, we recall $\beta_{[s}\in P(S)$
%denotes the marginal distribution at time $s\in\lbrack0,\delta]$.

We can now pick any asymptotically optimal control scheme, choose a subsequence, and let
$\{N,J\}$ denote a subsubsequence such that $\{G^{\delta,N,J}\}$ has the weak
limit $G^{\delta,\infty}$. Using Fatou's lemma gives
\begin{equation}
\liminf_{N,J\rightarrow\infty}V^{\delta,N,J}(\boldsymbol{x}^{N})\geq\tilde
{\mathbb{E}}\left[  \frac{1}{2\delta}\int_{\mathcal{R}^{\delta}_{1}}\int_{\mathbb{R}^{p}%
\times\lbrack0,\delta]}\left | v\right | ^{2}r(dv\times ds)[G^{\delta
,\infty}]_{3}(dr)+\mathcal{K}\left(  %\int_{\mathcal{B}^{\delta}}\left(  \frac{1}{\delta}\int
%_{0}^{\delta}\delta_{\beta_{s}}(d\mu)ds\right)
[G^{\delta,\infty}]_{1}%
\right)  \right]  , \label{eqn:fatou3}%
\end{equation}
where $G^{\delta,\infty}$ takes values in $P(\mathcal{Z})$, and with
$G^{\delta,\infty}$ defined on some probability space $(\tilde{\Omega
},\mathcal{\tilde{F}},\tilde{P})$.

\subsection{Properties of the extracted limit}

The bound~\eqref{eqn:fatou3} can serve for the identification of a rate function
for the large deviation upper bound. However, it will require some care to get
the tightest possible bound, i.e., one for which the lower bound can also be
proved. To do this we will show that $G^{\delta,\infty}$, almost surely, corresponds to a weak sense solution of a hierarchical controlled SDE, that it is an element of $\mathrm{r}\mathrm{HCD}_{b,\sigma} \subset P(\mathcal Z ^\delta)$ as defined in Definitions~\ref{def:HCD} and~\ref{def:HCD_relaxed}.
%The following result is a topological closedness result ensuring limits are still a rHCD system.

\begin{lemma}
\label{lem:weak_soln}  Assume the conditions of Theorem
\ref{thm:rep} and that $b:\mathbb{T}^d\times P(\mathbb{T}^d)\rightarrow\mathbb{R}^{d}$ and
$\sigma:\mathbb{T}^d\times P(\mathbb{T}^d)\rightarrow\mathbb{R}^{d\times p}$ are continuous. Let $G^{\delta
,\infty}$ denote the representation on some probability space $(\tilde{\Omega
},\mathcal{\tilde{F}},\tilde{P})$ of the limit in distribution of a converging sequence from $\{G^{\delta
,N,J}\}$. Then the following properties hold.

\begin{enumerate}
%\item For any Borel $A\subset P(S)$, $\lambda_{0}(A)\doteq\lbrack
%G^{\delta,\infty}]_{1}(\{\beta:\beta_{0}\in A\})=\lambda_{\delta}%
%(A)\doteq\lbrack G^{\delta,\infty}]_{1}(\{\beta:\beta_{\delta}\in A\})$.

%\item There is a measurable stochastic kernel $q^{\infty}(d\theta|\alpha)$ on
%$P(S)$ given $P(S)$ such that $\int\lambda_{0}(d\alpha)q^{\infty}%
%(d\theta|\alpha)=\lambda_{\delta}(d\theta)$.

\item For $\tilde{P}$ almost every
$\omega$, $G^{\delta,\infty}$
is a relaxed HCD system in the sense of Definition \ref{def:HCD_relaxed}.

\item For $\tilde{P}$ almost every
$\omega$, $G^{\delta,\infty}$ is endpoint stationary in the sense of Definition \ref{def:endpoint_stationary}, so that $G^{\delta,\infty}\{B_0 \in A\}=G^{\delta,\infty}\{B_\delta \in A\}$ for any Borel $A\subset P(\mathbb{T}^d)$.
\end{enumerate}%, and
% \begin{equation}
% d\bar{X}_{t}=b(\bar{X}_{t},B_t)dt+\sigma(\bar{X}%
% _{t})dW_{t}+\sigma(\bar{X}_{t})\int_{\mathbb{R}^{d}}v\rho_{t}(dv)dt.
% \label{eqn:nonlinn_controlled}%
% \end{equation}

% the sense of Definition \ref{def:endpoint_stationary}, so that $G^{\delta,\infty}\{B_0 \in A\}=G^{\delta,\infty}\{B_\delta \in A\}$ for any Borel $A\subset P(S)$,

% \item Another ESHNCD system with $(B,\bar{X},W)$ the same can be found using $r(dv \times ds)=\delta_{\bar{u}_{t}}(dv)ds$
% where $\bar{u}_{t}\doteq\int_{\mathbb{R}^{d}}v\rho_{t}(dv)$.
% \end{enumerate}
\end{lemma}
\begin{proof}
The second property is straightforward: the endpoint stationarity property required by Definition \ref{def:endpoint_stationary} holds since the samples used
to define $G^{\delta,N,J}(\{\beta:\beta_{0}\in A\})$ differ from those used to
define $G^{\delta,N,J}(\{\beta:\beta_{\delta}\in A\})$ by at most one $j$ index.

For the proof of the first property, we adapt the argument of \cite[Lemma
4.1]{BudDupFis12}, which considers an analogous problem but with only a particle
index and no time averaging. Recall that we consider a sub-sequence and redefine the indices accordingly so
that $G^{\delta,N,J}$ converges in distribution as $N,J\rightarrow\infty$ to a
limit random measure $G^{\delta,\infty}$ on $P(\mathcal{Z}^\delta)$, with
$G^{\delta,\infty}$ defined on some probability space $(\tilde{\Omega
},\mathcal{\tilde{F}},\tilde{P})$. The claim is that $\tilde{P}$-almost surely, $G^{\delta,\infty}$ as a distribution is a relaxed hierarchical controlled diffusion, that is $G^{\delta,\infty} \in \mathrm{rHCD}_{b,\sigma} \subset P(\mathcal{Z}^\delta)$.

We first remark that by continuity, $[G^{\delta,\infty}]_{4}(\{w:w_{0}=0\})=1$ and the hierarchy condition  $[G^{\delta,\infty}]_{1,2}(d \beta d \varphi ) = \beta( d \varphi ) [G^{\delta,\infty}]_{1}( d \beta ) $ are straightforward from
the definition of $G^{\delta,N,J}$. It remains to show that $\tilde{P}$-almost surely, $G^{\delta,\infty}$
corresponds to a weak solution to \eqref{eqn:cont_nonlin}, and we will do so using a martingale characterization as stated in Lemma~\ref{lem:mart_rep}.

To do this, we consider a countable collection of times and test functions: i) a countable collection of $f \in \mathcal D \subset C^2_c( \mathbb T ^ d \times \mathbb R ^p )$ used in the martingale characterization of SDEs, ii)  a dense countable collection of times $t$ and $s$, iii)
for each of the countable number of $s$ values, a countable collection of
bounded and continuous functions $\Psi_s:\mathcal{Z}^s \rightarrow\mathbb{R}$ that generates the associated Borel $\sigma$-field, and iv) a countable collection of bounded and
continuous functions $\Phi:P(C([0,\delta]:\mathbb T^d))\rightarrow\mathbb{R}$ that also generates the associated Borel $\sigma$-field. For
each $t,s,f,\Psi$ and $\Phi$ in this collection, we need to show that, almost surely,
\begin{align}
& \mathcal E _\infty \doteq  \int_{\mathcal Z ^\delta} \Psi_s(\beta,\varphi,r,w)\Phi(\beta) \times   \nonumber \\ & \,
\left( f(\varphi_{t},w_{t})-f(\varphi_{s},w_{s})  -\int_{s}^{t}\int
_{\mathbb{R}^{p}}\mathcal{A}_{\beta_{u}}f(\varphi_{u},v,w_{u}) r
_{u}(dv)du \right) G^{\delta,\infty}(d\beta,d\varphi,dr,dw)   = 0,
\label{eqn:mg2}%
\end{align}
in which $\Psi_s(\beta,\varphi,r,w)$ denotes the evaluation of the restriction to the time interval $[0,s]$ and the parametric differential operator $\mathcal{A}_{\beta_s}$ is defined in Lemma~\ref{lem:mart_rep}.
Since the considered collection is countable, this will imply that for  $\tilde P$-almost all $\omega$, $G^{\delta,\infty}_{\omega}$ satisfies~\eqref{eqn:mg2} for all cases in the collection, and by the martingale characterization of Lemma~\ref{lem:mart_rep}, it indeed belongs to the set $\mathrm{rHCD}_{b,\sigma}$, completing the proof.

Let us first show that $G^{\delta,N,J}$ satisfies an approximate version of~\eqref{eqn:mg2}. For any particle $i$, applying It\^o's formula from the particle's viewpoint, using the definition of $\mathcal A_{\mu}$ in Lemma~\ref{lem:mart_rep} yields, and with $r$ denoting the time variable
%and $j$, for $t\in\lbrack j\delta/j\delta+\delta]$%
\begin{align*}
df(\bar{X}_{r}^{i,N},W_{r}^{i,N})& =  \left\langle b(\bar{X}_{r}^{i,N}%
,\bar{\mu}_{r}^{N})+\sigma(\bar{X}_{r}^{i,N},\bar{\mu}_{r}^{N})V_{r}^{i,N},D_{x}f(\bar{X}%
_{r}^{i,N},W_{r}^{i,N})\right\rangle dr \\
& \hspace{-2cm} + \frac{1}{2}\text{tr}\left[  (\sigma\sigma^{T})(\bar{X}_{r}^{i,N},\bar{\mu}_{r}^{N})D_{x}%
^{2}f(\bar{X}_{r}^{i,N},W_{r}^{i,N})\right]  dr+\frac{1}{2}\text{tr}\left[
D_{z}^{2}f(\bar{X}_{r}^{i,N},W_{r}^{i,N})\right]  dr\\
& \hspace{-2cm} +\sum_{k,l}\sigma_{k,l}(\bar{X}_{r}^{i,N},\bar{\mu}_{r}^{N})\frac{\partial^{2}%
f}{\partial x_{k}\partial z_{l}}(\bar{X}_{r}^{i,N},W_{r}^{i,N})dr +\left\langle D_{x}f(\bar{X}_{r}^{i,N},W_{r}^{i,N}),\sigma(\bar{X}_{r}%
^{i,N},\bar{\mu}_{r}^{N})dW_{r}^{i,N}\right\rangle , \\
& = \mathcal{A}_{\bar{\mu}_{r}^{N}}f(\bar{X}_{r}^{i,N},V_{r}^{i,N},W^i_{r}) dr + \left\langle D_{x}f(\bar{X}_{r}^{i,N},W_{r}^{i,N}),\sigma(\bar{X}_{r}%
^{i,N},\bar{\mu}_{r}^{N})dW_{r}^{i,N}\right\rangle .
\end{align*}
Next, for each time block $j = 1,\ldots, J$, we consider $(j-1)\delta$ as an initial time, pick $s \in[0,\delta]$ as well as the test functions $\Psi_s,\Phi$ as above, and denote:
\[
\begin{cases}
    \Psi_s^{i,j,N} \doteq \Psi_s(\bar{\mu}_{[(j-1)\delta, j\delta]}^{N},\bar{X}_{(j-1)\delta+ \,. \,}^{i,N}, R^{i,N}_j,W^{i,N}_{(j-1)\delta+ \, . \,}-W_{(j-1)\delta}^{i,N}), \\
    \Phi^{j,N} \doteq \Phi(\bar{\mu}_{[(j-1)\delta, j\delta]}^{N}).
\end{cases}
\]
We pick $t \in [s,\delta]$, integrate with respect to time $r$ on the time interval $\lbrack (j-1)\delta + s , (j-1)\delta+ t]$, and then sum over particles $i = 1, \ldots, N$ and time blocks $j = 1, \ldots ,J$, to define the error quantity
\begin{align}
\mathcal{E}_{J,N} \doteq &  \frac{1}{NJ}\sum_{i=1}^{N}\sum_{j=1}^{J} \Phi^{j,N} \Psi_s^{i,j,N}  \nonumber \\
& \quad \times \int_{s}%
^{t}\left\langle D_{x}f(\bar{X}_{(j-1)\delta+r}^{i,N},W_{(j-1)\delta+r}^{i,N}-W_{(j-1)\delta}^{i,N}), \sigma(\bar{X}_{(j-1)\delta+r}^{i,N}, \bar{\mu}^{N}_{(j-1)\delta+r})dW_{(j-1)\delta+r}^{i,N}\right\rangle
\label{eqn:BM}\\
=  &  \frac{1}{NJ}\sum_{i=1}^{N}\sum_{j=1}^{J} \Phi^{j,N} \Psi_s^{i,j,N} \nonumber \\
& \quad \times \Big( f(\bar{X}_{(j-1)\delta+t}%
^{i,N},W_{(j-1)\delta+t}^{i,N}-W_{(j-1)\delta}^{i,N})- f(\bar
{X}_{(j-1)\delta+s}^{i,N},W_{(j-1)\delta+s}^{i,N}-W_{(j-1)\delta}^{i,N})\nonumber\\
& \quad  - \int_{s}^{t}
\mathcal{A}_{\bar{\mu}_{(j-1)\delta+r}^{N}}f(\bar{X}_{(j-1)\delta+r}^{i,N},V_{(j-1)\delta+r}^{i,N},W^{i,N}_{(j-1)\delta+r}-W_{(j-1)\delta}^{i,N}) dr \Big) . \nonumber
% &  -\frac{1}{NJ}\sum_{i=1}^{N}\sum_{j=1}^{J}\int_{0}^{t}\left(  \left\langle
% b(\bar{X}_{j\delta+s}^{i,N},\bar{\mu}_{j\delta+s}^{N})+\sigma(\bar{X}%
% _{j\delta+s}^{i,N})v_{j\delta+s}^{i,N},D_{x}f(\bar{X}_{j\delta+s}%
% ^{i,N},W_{j\delta+s}^{i,N})\right\rangle +\frac{1}{2}\text{tr}\left[
% D_{z}^{2}f(\bar{X}_{j\delta+s}^{i,N},W_{j\delta+s}^{i,N})\right]  \right)
% ds\nonumber\\
% &  -\frac{1}{NJ}\sum_{i=1}^{N}\sum_{j=1}^{J}\int_{0}^{t}\left(  \frac{1}%
% {2}\text{tr}\left[  (\sigma\sigma^{T})(\bar{X}_{j\delta+s}^{i,N})D_{x}%
% ^{2}f(\bar{X}_{j\delta+s}^{i,N},W_{j\delta+s}^{i,N})\right]  +\sum_{k,l=1}%
% ^{d}\sigma_{k,l}(\bar{X}_{j\delta+s}^{i,N})\frac{\partial^{2}f}{\partial
% x_{k}\partial z_{l}}(\bar{X}_{j\delta+s}^{i,N},W_{j\delta+s}^{i,N})\right)
% ds.\nonumber
\end{align}
% We focus first on the term
% \[
% \frac{1}{NJ}\sum_{i=1}^{N}\sum_{j=0}^{J-1}\int_{0}^{t}\left\langle b(\bar
% {X}_{j\delta+s}^{i,N},\bar{\mu}_{j\delta+s}^{N}),D_{x}f(\bar{X}_{j\delta
% +s}^{i,N},W_{j\delta+s}^{i,N})\right\rangle ds,
% \]
% and
We next observe that
% since by definition
% \[
% \left[  \frac{1}{N}\sum_{k=1}^{N}\delta_{\{\bar{X}_{j\delta+r}^{k,N}%
% \}_{r=0}^{\delta}}\right]  _{s}=\bar{\mu}_{j\delta+s}^{N},
% \]
for any particle $i$ and time block $j$, using the linearity in the control variable:%
\begin{align*}
& \int_{0}^{t} \mathcal{A}_{\bar{\mu}_{(j-1)\delta+s}^{N}}f(\bar{X}_{(j-1)\delta+s}^{i,N},V_{(j-1)\delta+s}^{i,N},W^i_{(j-1)\delta+s}-W_{(j-1)\delta}^{i,N}) ds  = \int_{\mathcal Z ^\delta}\int_{\mathbb R ^p \times [0,\delta]}  \mathcal{A}_{\beta_s}f(\varphi_{s},v,w_{s})  \\
& \hspace{2cm} \times r(dvds)  \, \delta_{\bar{\mu}_{[(j-1)\delta,j\delta]}^{N}}(d \beta)  \delta
_{\{\bar{X}_{(j-1)\delta+s}^{i,N}\}_{s=0}^{\delta}}(d \varphi) \delta_{R^{i,N}_j}(d r) \delta_{\{W_{(j-1)\delta
+s}^{i,N}-W_{(j-1)\delta}^{i,N}\}_{s=0}^{\delta}}(dw)
% \left\langle b(\bar{X}_{j\delta
% +s}^{i,N},\bar{\mu}_{j\delta+s}^{N}),D_{x}f(\bar{X}_{j\delta+s}^{i,N}%
% ,W_{j\delta+s}^{i,N})\right\rangle ds\\
% &  =\int\int_{0}^{t}\left\langle \int b(\varphi_{s},\beta_{s}),D_{x}%
% f(\varphi_{s},w_{s})\right\rangle ds[G^{\delta,N,J}]_{1}(d\beta)\delta
% _{\{\bar{X}_{j\delta+s}^{i,N}\}_{s=0}^{\delta}}(d\varphi)\delta_{\{W_{j\delta
% +s}^{i,N}-W_{j\delta}^{i,N}\}_{s=0}^{\delta}}(dw).
\end{align*}
Then by summing on $i$ and $j$, and referring to the definition of $G^{\delta,N,J}$ we
can therefore write
% \[
% \frac{1}{NJ}\sum_{i=1}^{N}\sum_{j=1}^{J}\int_{0}^{t}\left\langle b(\bar
% {X}_{j\delta+s}^{i,N},\bar{\mu}_{j\delta+s}^{N}),D_{x}f(\bar{X}_{j\delta
% +s}^{i,N},W_{j\delta+s}^{i,N})\right\rangle ds=\int\left[  \int_{0}%
% ^{t}\left\langle b(\varphi_{s},\mu_{s}),D_{x}f(\varphi_{s},w_{s})\right\rangle
% ds\right]  G^{\delta,N,J}(d\beta,d\varphi,dr,dw),
% \]
% and therefore
\begin{align*}
\mathcal{E}_{J,N}=&\int_{\mathcal Z ^ \delta} \Phi(\beta)\Psi_s(\beta
,\varphi,r,w) \\
& \, \times \left(   f(\varphi_{t},w_{t})-f(\varphi_{s}%
,w_{s})  - \int_{s}^{t}\int_{\mathbb{R}^{p}}\mathcal{A}_{\beta_{u}}f(\varphi_{u},v,w_{u})r_{u}(dv)du \right)  G^{\delta,N,J}(d\beta
,d\varphi,dr,dw).
\end{align*}
It remains to show that $\mathcal{E}_{J,N}$ converges in distribution towards $\mathcal{E}_\infty$ but also vanishes in distribution when $N,J \to + \infty$.

The first point is a consequence of the continuity of the test functions (we recall that the time restriction map on relaxed controls $r \mapsto r_{[0,s]}$ is continuous, as is true for the other converging objects). Some care is needed for the relaxed controls: since the integrand is affine in the control variable $v$, it is continuous but not bounded on $\mathcal Z^\delta$. By the Cauchy--Schwarz inequality and \eqref{eqn:ent_cost}, $\mathbb E\int\big(\int|v|\,r(dv\times du)\big)^2\,G^{\delta,N,J}(d\beta,d\varphi,dr,dw)$ is bounded uniformly in $N,J$, so that a standard uniform integrability argument yields the claimed convergence in distribution.

For the second point, we estimate the mean square error and use Jensen's inequality on the time block averaging to get
\begin{align*}
\mathbb{E}\left[ \mathcal{E}_{J,N}^2 \right]  &\leq \frac{1}{J}\sum_{j=1}^J \mathbb{E}\Big[   (\Phi^{j,N})^2 \Big( \frac{1}{N}\sum_{i=1}^{N} \Psi^{i,j,N}_s \int_{s}^{t}\big\langle \sigma(\bar{X}_{(j-1)\delta
+r}^{i,N}, \bar{\mu}^{N}_{(j-1)\delta+r})dW_{(j-1)\delta+r}^{i,N},\\
& \hspace{4cm} D_{x}f(\bar{X}_{(j-1)\delta+r}^{i,N},W_{(j-1)\delta
+r}^{i,N}-W_{(j-1)\delta}^{i,N})\big\rangle \Big)^2\Big] \\
& \leq \left | \Phi\right | _{\infty}^{2} \frac{1}{J}\sum_{j=1}^J \mathbb{E}\Big[ \Big( \frac{1}{N}\sum_{i=1}^{N} \Psi^{i,j,N}_s \int_{s}^{t}\big\langle \sigma(\bar{X}_{(j-1)\delta
+r}^{i,N}, \bar{\mu}^{N}_{(j-1)\delta+r})dW_{(j-1)\delta+r}^{i,N},\\
& \hspace{4cm} D_{x}f(\bar{X}_{(j-1)\delta+r}^{i,N},W_{(j-1)\delta
 +r}^{i,N}-W_{(j-1)\delta}^{i,N})\big\rangle \Big)^2\Big] .
% & = E\left[  \frac{1}{NJ}\sum_{i=1}^{N}\sum_{j=1}^{J}\Phi(B^{N,J})\Psi
% (B^{N,J},\bar{X}_{j\delta+\cdot}^{i,N},r_{j\delta+\cdot}^{i,N},W_{j\delta
% +\cdot}^{i,N})\left(  \int_{s}^{t}\left\langle \sigma(\bar{X}_{j\delta
% +r}^{i,N})dW_{j\delta+r}^{i,N},D_{x}f(\bar{X}_{j\delta+r}^{i,N},W_{j\delta
% +r}^{i,N})\right\rangle \right)  \right] \\
% &  =\frac{1}{J}\sum_{j=1}^{J}\mathbb{E}\left[  \Phi(B^{N,J})\frac{1}{N}\sum_{i=1}%
% ^{N}\Psi(B^{N,J},\bar{X}_{j\delta+\cdot}^{i,N},r_{j\delta+\cdot}%
% ^{i,N},W_{j\delta+\cdot}^{i,N})\left(  \int_{s}^{t}\left\langle \sigma(\bar
% {X}_{j\delta+r}^{i,N})dW_{j\delta+r}^{i,N},D_{x}f(\bar{X}_{j\delta+r}%
% ^{i,N},W_{j\delta+r}^{i,N})\right\rangle \right)  \right] \\
% &  \leq\frac{1}{J}\sum_{j=1}^{J}E\left[  \Phi(B^{N,J})^{2}\right]  E\left[
% \frac{1}{N}\sum_{i=1}^{N}\Psi(B^{N,J},\bar{X}_{j\delta+\cdot}^{i,N}%
% ,r_{j\delta+\cdot}^{i,N},W_{j\delta+\cdot}^{i,N})\left(  \int_{s}%
% ^{t}\left\langle \sigma(\bar{X}_{j\delta+r}^{i,N})dW_{j\delta+r}^{i,N}%
% ,D_{x}f(\bar{X}_{j\delta+r}^{i,N},W_{j\delta+r}^{i,N})\right\rangle \right)
% \right]  ^{2}\\
% &  \leq\Vert \Phi\right | _{\infty}^{2}\frac{1}{J}\sum_{j=1}%
% ^{J}E\left[  \frac{1}{N}\sum_{i=1}^{N}\Psi(B^{N,J},\bar{X}_{j\delta+\cdot
% }^{i,N},r_{j\delta+\cdot}^{i,N},W_{j\delta+\cdot}^{i,N})\left(  \int_{s}%
% ^{t}\left\langle \sigma(\bar{X}_{j\delta+r}^{i,N})dW_{j\delta+r}^{i,N}%
% ,D_{x}f(\bar{X}_{j\delta+r}^{i,N},W_{j\delta+r}^{i,N})\right\rangle \right)
% \right]  ^{2}.
\end{align*}

Next we use that by construction, $j$ being fixed $\Psi^{i,j,N}_s$ does not
anticipate the stochastic integral on the time interval $[(j-1)\delta + s, (j-1)\delta + t] $.
By contrast, $\Phi^{j,N}$ depends on the whole block $\bar\mu^N_{[(j-1)\delta,j\delta]}$, hence on the future of the Brownian motions; this is why it has been bounded by $|\Phi|_\infty$ before using the It\^o isometry. We can then expand the square and remark that in the obtained expected value
all \textquotedblleft off-diagonal\textquotedblright\ terms corresponding to two different particles $i \neq i'$ have independent Brownian motions $W^i$ and $W^{i'}$ so that the usual It\^o isometry yields:
\begin{multline*} \mathbb{E}\left[ \mathcal{E}_{J,N}^2 \right] \leq
\left | \Phi\right | _{\infty}^{2}\left | \Psi\right | _{\infty
}^{2}\frac{1}{N^{2}J}\sum_{j=1}^{J} \\ \mathbb{E}\left[  \sum_{i=1}^{N}\left(  \int_{s}%
^{t}\left | \sigma^{T}(\bar{X}_{(j-1)\delta+r}^{i,N}, \bar{\mu}^{N}_{(j-1)\delta+r})D_{x}f(\bar{X}_{(j-1)\delta
+r}^{i,N},W_{(j-1)\delta+r}^{i,N}-W_{(j-1)\delta}^{i,N})\right | ^{2}dr\right)  \right]  ,
\end{multline*}
which tends to zero as a $\mathcal O(1/N)$.

The proof is thus complete.

% It then follows from (\ref{eqn:mg}) that (in random variable notation)
% \[
% d\bar{X}_{t}=b(\bar{X}_{t},B_{t})dt+\sigma(\bar{X}_{t})dW_{t}+\sigma(\bar
% {X}_{t})\int_{\mathbb{R}^{d}}v\rho_{t}(dv)dt
% \]
% where $\{W_{t}\}_{t=0}^{\delta}$ is a standard Brownian motion, and
% $\{\rho_{t}\}_{t=0}^{\delta}$ is progressively measurable.
% \footnote{PD - We should add a comment on the uniformity in $J$, and that
% $J\rightarrow\infty$ seems not needed. Also, while weak sense uniqueness did
% not seem to be needed here, if we want to claim that $q^{\infty}%
% (d\theta|\alpha)$ is a dirac it would be seem to be needed.}
\end{proof}
\begin{remark}
 In the proof above, and more generally throughout the upper bound proof, taking the limit $ J \to +\infty $ is not needed except to check stationarity of the limit. In a way, the analysis is centered on a lifted version of mean-field large deviations, with uniformity in the number of considered time blocks.
\end{remark}

We can now finish the proof of the uniform Laplace principle upper bound needed for the upper bound part of Theorem \ref{thm:LDP_disc}. The remaining arguments follow from Lemma \ref{lem:weak_soln}.

\begin{proof}[Proof of Theorem~\ref{thm:LP_upper}]
Let bounded and continuous $\mathcal{K}:P(P(C([0,\delta] : \mathbb T^d))) \to \mathbb R$ be given. We need to show \[
\limsup_{J,N\rightarrow\infty}\sup_{\boldsymbol{x}^{N}\in (\mathbb{T}^d)^{N}}\frac
{1}{\delta NJ}\log \mathbb{E}_{\boldsymbol{x}^{N}}\left[  e^{-\delta NJ\mathcal{K}(\mathcal{M}^{\delta,N,J}%
)}\right]  \leq-\inf_{\beta\in P(P(C([0,\delta]:\mathbb{T}^d)))}\{J^{\delta}_{\text{ES}}(\beta)+\mathcal{K}(\beta)\}.
\]
We start from the bound~\eqref{eqn:fatou3} already proven above so that it only remains to prove that
% Suppose by contradiction that the above statement is false. Then there exists a subsequence (omitted in notation) for which the limit $N,J \to + \infty$ violates the above inequality. Nonetheless, the pre-limit representation formula in   Corollary~\ref{cor:delta_rep}, together with the tightness that follows using Lemma~\ref{lem:tightness} ensures that we can further extract a converging sub-sub-sequence for which $\{G^{\delta,N,J}\}$ converges in distribution to some limit $G^{\delta,\infty}$. By Lemma Lemma \ref{lem:weak_soln},
% then
\begin{align}
&\tilde{\mathbb{E}}\left[  \frac{1}{2\delta}\int_{\mathcal{R}^{\delta}_{1}}\int_{\mathbb{R}^{p}%
\times\lbrack0,\delta]}\left | v\right | ^{2}r(dv\times ds)[G^{\delta
,\infty}]_{3}(dr)+\mathcal{K}\left(
[G^{\delta,\infty}]_{1}%
\right)  \right] \nonumber \\ \label{eqn:LB_along_sub} & \qquad \geq \inf_{\beta\in P(P(C([0,\delta]:\mathbb{T}^d)))}\{J^{\delta}_{\text{ES}}(\beta)+\mathcal{K}(\beta)\}.
\end{align}
The first conclusion of Lemma \ref{lem:weak_soln} shows that with probability one under $\tilde{P}$ $G^{\delta,\infty}$ is a $\mathrm{rHCD}_{b,\sigma}$ distribution so that the control cost in the display above is bounded below by $J^\delta ([G^{\delta,\infty}]_{1})$, with $J^\delta$ defined by \eqref{eq:cost}, and the second conclusion strengthens that to endpoint stationary distributions so that $J^\delta ([G^{\delta,\infty}]_{1}) = J^\delta_{\text{ES}} ([G^{\delta,\infty}]_{1})$.
%Thus the lower bound \eqref{eqn:LB_along_sub} is valid.\footnote{PD - should have more details? specifically, more on the argument by contradiction?}
\end{proof}

% \medskip
% The next result is due to the contraction principle.

% \begin{theorem}
% \label{thm:discrete_ub}Let $\delta\in(0,1]$. Let $b,\sigma$ satisfy Assumption~\ref{ass:elliptic} and assume $b:\mathbb{T}^d\times P(\mathbb{T}^d)\rightarrow\mathbb{R}^{d}$ and
% $\sigma:\mathbb{T}^d\rightarrow\mathbb{R}^{d\times d}$ are continuous. Then the following
% uniform Laplace upper bound holds.
% Define $I^{\delta}$ by
% \begin{equation}
% I^{\delta}(\lambda)=\inf_{g\in\mathcal{G}(\lambda)}\left[  \frac{1}{2\delta
% }\int_{\mathcal{R}^{\delta}_{1}}\int_{\mathbb{R}^{d}\times\lbrack0,\delta]}\Vert
% v\right | ^{2}r(dv\times ds)[g]_{3}(dr)\right]  ,
% \label{eqn:discrete_time_rate}%
% \end{equation}
% where $\mathcal{G}(\lambda)$ is the set of all $g\in P(\mathcal{Z}^{\delta})$ that correspond to an ESHNCD system, and
% \[
% \int_{\mathcal{B}^{\delta}}\frac{1}{\delta}\int_{0}^{\delta}\delta_{\beta_{s}}%
% (d\mu)ds[g]_{1}(d\beta)=\lambda(d\mu).
% \]
% Then for any bounded and continuous
% $K:P(P(\mathbb{T}^d))\rightarrow\mathbb{R}$
% \[
% \limsup_{J,N\rightarrow\infty}\sup_{\boldsymbol{x}^{N}\in (\mathbb{T}^d)^{N}}\frac
% {1}{\delta NJ}\log E_{\boldsymbol{x}^{N}}\left[  e^{-NJK(M^{\delta,N,J}%
% )}\right]  \leq-\inf_{\lambda\in P(P(\mathbb{T}^d))}\{I^{\delta}(\lambda)+K(\lambda)\}.
% \]

% \end{theorem}

\section{Properties of the rate functions}\label{sec:rate}
This section studies the various costs and rate functions introduced in the upper bound analysis. We will only assume that $b: \mathbb T^d \times P(\mathbb T^d) \to \mathbb R ^d $ and $\sigma: \mathbb T^d \times P(\mathbb T^d) \to \mathbb R ^{d \times p } $ are continuous bounded coefficients.
\subsection{General properties}
We can now consider a distribution $h \in P(P( C([0,\delta]: \mathbb T^d)))$ (the distribution of a random distribution over continuous trajectories) and define the relaxed control cost by
\begin{equation}\label{eq:cost_relaxed}
J^\delta(h) \doteq \min_{\substack{ g \in \mathrm{rHCD}_{b,\sigma} \subset P(\mathcal Z ^ \delta ) \\ [g]_1 = h}}  \frac{1}{2 \delta} \int_{\mathcal R _1} \int_0^\delta \int_{\mathbb R ^p}|y|^2 r(dy dt)[g]_3(d r ) .
\end{equation}

\begin{lemma}
The relaxed cost~\eqref{eq:cost_relaxed} is convex, lower semicontinuous and has compact level sets on $P(P( C([0,\delta]: \mathbb T^d)))$. It is equal to the cost as defined by~\eqref{eq:cost}, and there exists a minimizer $g_\ast$ with a Dirac relaxed control (i.e., $r(dvdt) =\delta_{v_t}(dv)dt$ $g_\ast$-almost everywhere).
\end{lemma}
\begin{proof} By definition, $J^\delta(h) = \min_g (\mathcal C (g ) : \, [g]_1 = h)$. Convexity and topological properties are a direct consequence of Proposition~\ref{pro:rHCD} and the fact that the constraint $[g]_1=h$ is linear and continuous. Let $g \in \mathrm{rHCD}_{b,\sigma} $ be given. The modified distribution $\tilde g$ in which each relaxed control $r$ is mapped onto $\delta_{\int y r_t(dy) }(dy) dt$ is again an admissible element of $\mathrm{rHCD}_{b,\sigma} $ with the same controlled diffusion equation. By Jensen's inequality, the quadratic cost  of $\tilde g$
\[
\frac{1}{2 \delta} \int_{\mathcal R _1} \int_0^\delta \int_{\mathbb R ^p}|y|^2 r(dy dt)[\tilde g]_3(d r ) = \frac{1}{2 \delta} \mathbb E_{\tilde g} \int_0^\delta |V_t|^2 d t ,
\]
where $V_t = \int y r_t(dy)$,
is no greater than the cost of $g$ and is the cost of a HCD system in the sense of~\eqref{eq:cost}.
\end{proof}

\begin{remark}[Existence of weak sense non-controlled McKean diffusions] As a result of the upper bound analysis, there will always be a
(relaxed hierarchical) McKean diffusion $g$ associated with zero cost, and hence no control ($J^\delta([g]_1) = 0$, i.e., $R(dv\times
ds)=\delta_{\{0\}}(dv)ds$ w.p.1.). Such $g$ correspond to (possibly non unique) weak sense solutions of the McKean SDE associated with $(b,\sigma)$.
\end{remark}

Although $j^\delta(\beta)$ was defined below \eqref{eq:cost}, with an abuse of notation we redefine it in the present relaxed control setting to be $\delta J^\delta(\delta_\beta)$. We then have the following reverse representation.
\begin{lemma}\label{lem:exch}
\[
J^\delta(h) = \frac1\delta\int j^\delta(\beta) h( d \beta) .
\]
\end{lemma}
\begin{proof} By linearity of $\mathcal C$ defined in \eqref{eq:quad_cost},
\[
J^\delta(h) \doteq \min_{g:[g]_1=h} \mathcal C(g) = \min_{g:[g]_1=h} \int \mathcal C ([g]_{1,2,3,4 \mid 1}( \, . \, \mid \beta ) ) h(d \beta) .
\]
If one can exchange minimization and averaging in the  right-hand term above, we obtain the claimed result. This exchange can be done rigorously in two steps. First, since
$[g]_{1,2,3,4 \mid 1}( \, . \, \mid \beta )$ is $h(d\beta)$-almost everywhere a rHCD system, the exchange yields the lower bound:
\[
J^\delta(h) \geq \frac1\delta\int j^\delta(\beta) h(d \beta) .
\]
 
Second, for the reverse inequality, we use a measurable selection $\beta\mapsto g_\beta$ of minimizers in the definition of $J^\delta(\delta_\beta)$, which exists by~\cite[Corollary~1]{brown1973measurable}: the set $\{(\beta,g):\, g\in\mathrm{rHCD}_{b,\sigma},\ [g]_1=\delta_\beta,\ \mathcal C(g)<\infty\}$ is Borel, its sections are $\sigma$-compact, and $\mathcal C$ is lower semicontinuous on them (Proposition~\ref{pro:rHCD}). Alternatively, universally measurable $\varepsilon$-minimizers~\cite[Proposition~7.50]{bertsekas1978stochastic} suffice, since one only integrates with respect to $h$. The mixture $g\doteq\int g_\beta\,h(d\beta)$ belongs to $\mathrm{rHCD}_{b,\sigma}$, because the conditions of Lemma~\ref{lem:mart_rep} are linear in $g$ and $B$ is $\mathcal F_0$-measurable. It satisfies $[g]_1=h$, and its cost is $\frac1\delta\int j^\delta\,dh$ by linearity of $\mathcal C$.

\end{proof}

\begin{lemma} The rate functions $J^\delta_{\mathrm{ES}}: P(P(C([0,\delta]:\mathbb T^d))) \to [0,+\infty]$ and $I:P(P(\mathbb T^d)) \to [0,+\infty]$ of Theorems~\ref{thm:LDP_disc} and~\ref{thm:LDP_main} are lower semicontinuous, convex, and with compact level sets.
\end{lemma}
\begin{proof} By definition $J^\delta_{\mathrm{ES}}$ and $I$ are contractions of $J^\delta$ based on continuous affine maps, respectively $([g]_1)_0=([g]_1)_\delta$ and $\frac1\delta \int_0^\delta ([g]_1)_s  ds = \lambda $ for the given $\lambda$.
\end{proof}

\subsection{Existence of stationary minimizers}\label{sec:stat}

In this section, we consider the notation of Theorem~\ref{thm:LDP_main}. Given any $\delta > 0$, we define $\mathcal G^\delta(\lambda) \subset P(\mathcal{Z}^{\delta})$ the subset of $\mathrm{rHCD}_{b,\sigma}$ systems $g$ such that $[g]_1 \in \mathcal H ^\delta(\lambda) $, which by definition means that $[g]_1$ is endpoint stationary and satisfies the time average constraint:
\begin{equation}
\frac{1}{\delta} \int_{0}^{\delta} %\delta_{\beta_{s}}%
%(d\mu)ds
( [g]_{1} )_{s} ds =\lambda. \label{eqn:catave}%
\end{equation}
%We consider the (relaxed) cost $J^\delta_{\mathrm{ES}}(h)$ of a HCD system restricted to systems with endpoint stationarity ( $J^\delta_{\mathrm{ES}} < + \infty$).
 From the previous section, we know there exists a minimizing relaxed HCD distribution $g_\lambda \in G^\delta(\lambda)$ which by definition has cost $J^\delta([g_\lambda]_{1}) = J^\delta_{\mathrm{ES}}([g_\lambda]_{1})$.

We now prove that the cost is independent of $\delta > 0$, and that there is a time-shift invariant relaxed rHCD system $g^\ast$ that is also an optimizer. In particular, for all $s\in\lbrack0,\delta]$ and $A\subset P(\mathbb T ^d)$,
\[
([g^\ast]_{1})_s(A) = [g^\ast]_{1}(\{\beta:\beta_{s}\in A\})=\lambda(A) .
\]
This will prove Proposition~\ref{pro:improved_optim_gen}.
% \mathias{NOta Bene:\footnote{PD - right now the argument
% uses that the LDP holds to get independence of $I^{\delta}$ from $\delta$.}\footnote{Note that in
% this argumment different values of $\delta$ correspond to different choices
% for the space $\mathcal{Z}$. Must fix notation. Will use superscripts as well
% as for $\mathcal{G}(\lambda)$.}  Fix the proposition below  depending whether we prove directlty that $I$ is independent of $\delta$}
\begin{proof}[Proof of Proposition~\ref{pro:improved_optim_gen}]

To simplify notation let $\delta=1$ and let $\lambda$ with $I^1(\lambda)<\infty$
be given.

For any $n\in\mathbb{N}$ let $g^{n}\in  \mathcal G^{2^{-n}}(\lambda)$ denote an optimizer, which thus satisfies
\begin{equation}
2^{n-1}\int_{\mathcal{R}_1^{2^{-n}}}\int_{\mathbb{R}^{p}\times\lbrack0,2^{-n}%
]}\left | v\right | ^{2}r(dv\times ds)[g^{n}]_3(dr)=I^1(\lambda).
\label{eqn:catcost}%
\end{equation}
Here and below, $I^{a}(\lambda)$ denotes the minimal cost over $\mathcal G^{a}(\lambda)$. The fact that $I^{2^{-n}}(\lambda)=I^1(\lambda)$ for all $n$, used in \eqref{eqn:catcost}, is proven below.

We first describe how measures from $\mathcal{G}^{a}(\lambda)$ can be
concatenated to produce measures in $\mathcal{G}^{2a}(\lambda)$ (this will also be used in the lower bound proof). To simplify
the notation we let $a=1/2$, consider an optimizing measure $g^{1}\in$
$\mathcal{G}^{1/2}(\lambda)$, and show how it defines an optimizing measure
$g^{0}\in$ $\mathcal{G}^{1}(\lambda)$. This means that we are given $g^{1}(d\beta
,d\varphi,dr,dw)$, with variables of integration taking values in the space
$\mathcal{Z}^{1/2}$ defined over the time interval $[0,1/2]$ , and
will produce $g^{0}(d\bar{\beta},d\bar{\varphi},d\bar{r},d\bar{b})$, with
variables or integration taking values in the space
$\mathcal{Z}^{1}$ defined over the time interval $[0,1]$.

We start with the construction of $[g^0]_1\in P(P(C([0,1]:\mathbb T ^ d)))$ as a concatenation by conditional products of two copies of $[g^1]_1 \in P(P(C([0,1/2]:\mathbb T ^ d))$.
This concatenation requires endpoint stationarity and consists in constructing $B_{[0,1/2]}$ and $B_{[1/2,1]}$ independently conditionally on $B_{1/2}$. 
To do the construction rigorously, we decompose
$[g^{1}]_1(d\beta_0 d\beta)=\pi(d\beta_0)\Gamma(d\beta|\beta_0)$ (in which we omit notation for the trivial one-to-one map $\beta \mapsto (\beta_0,\beta)$ for simplicity), and remark that by endpoint stationarity, the (marginal) distribution of $\beta_{1/2}$ and $\beta_0$ under $[g^1]_1(d \beta)$ are both equal to $\pi$. Because of this last point, we can set unambiguously for each measurable $A\subset P( C([0,1] : \mathbb T ^ d))$
\[
\lbrack g^{0}]_{1}(A) = \int1_{A}(F(\beta^{1},\beta^{2})  )\Gamma(d\beta^{2}|\beta_{1/2}^{1}) [g^1]_1(d\beta^{1}),
\]
where $F(\beta^{1},\beta^{2}) \in P( C([0,1] : \mathbb T ^ d))$ is the lower level conditional product concatenation of $\beta^{1},\beta^2 \in P( C([0,1/2] : \mathbb T ^ d))$ defined as follows. Remarking that $\beta^1_{1/2} = \beta^2_{0}$ almost surely under the distribution $\Gamma(d\beta^{2}|\beta_{1/2}^{1}) [g^1]_1(d\beta^{1})$, $F(\beta^1,\beta^2)$ is similarly defined by decomposing $ \beta^2( d \varphi_{0} d \varphi ) = \beta^2(d \varphi \mid \varphi_{0}) \beta^{2}_0(d \varphi_{0}) $ (we omit again notation for the trivial one-to-one map $\varphi \mapsto (\varphi_0,\varphi)$), and by setting for each measurable $\tilde A \subset C([0,1]:\mathbb T ^ d)$
\[
F(\beta^{1},\beta^{2}) ( \tilde A   )= \int 1_{\tilde A}(f(\varphi^1,\varphi^{2})   )  \beta^2( d \varphi^2 \mid \varphi^1_{1/2} ) \beta^1( d \varphi^1  )
\]
with concatenation of paths
\[
f_t(\varphi^1,\varphi^{2}) =\left\{
\begin{array}
[c]{cc}%
\varphi_{t}^{1} & 0\leq t\leq 1/2\\
\varphi_{t-1/2}^{2} & 1/2\leq t\leq 1
\end{array}
\right.  .
\]

Now, on some probability space $(\Omega,\mathcal{F},P)$ let $B$ have the
distribution $[g^{0}]_{1}$, and let $\bar X_0$ be drawn from $B_0$. Consider the restriction $B_{[0,1/2]}$ on the time interval $[0,1/2]$, and given $(B_{[0,1/2]},\bar X^1_0)$, let $(\bar X^1,R^1,W^1)$ be drawn according to $[g^{1}]_{2,3,4|1,2_0}(d \varphi, dr, d b |B_{[0,1/2]},\bar X_0 )$ (with an abuse of notation meaning that we sample $(\bar X^1,R^1,W^1)$ conditionally on $(B^1,\bar X_0^1)$ with distribution $g^1$). By definition, for the canonical natural filtration on the time interval $[0,1/2]$, $W^1$ is Brownian motion and the triplet $(\bar X^1,R^1,W^1)$ satisfies the required relaxed controlled SDE, that is we obtain the required $\mathrm{HCD}_{b,\sigma}$ system on $[0,1/2]$  %in the sense that $W^{1}$ is an independent Brownian motion, $R^{1}$ a progressively measurable
%control , and $\bar X$ is adapted and solution of the relaxed controlled SDE.
% with an abuse of notation let $r^{1}(dv\times ds)(b)$ be drawn from
% $[g^{1}]_{3|1,2_{0}}(dr|\{\bar{\beta}_{t},0\leq t\leq1/2\},\bar{X}_{0})$
% (i.e., the conditional distribution on the $\mathcal{R}_{1}^{1/2}$ given
% $B_{t}$ for $0\leq t\leq1/2$ and $\bar{X}_{0}$), where $b\in\mathcal{W}^{1/2}%
% $
% and we can construct $\bar{X}_{t}$ for $0\leq t\leq1/2$ by solving
% the SDE.

% $ \{\bar{\beta}_{t},0\leq t\leq1/2\},\bar{X}_{0})$ Given $B=\bar{\beta}$, let $\mu=\bar{\beta}_{0}$.
% Let $W^{1}$ be an independent Brownian motion, let $\bar{X}_{0}$ be drawn from
% $\mu$, and with an abuse of notation let $r^{1}(dv\times ds)(b)$ be drawn from
% $[g^{1}]_{3|1,2_{0}}(dr|\{\bar{\beta}_{t},0\leq t\leq1/2\},\bar{X}_{0})$
% (i.e., the conditional distribution on the $\mathcal{R}_{1}^{1/2}$ given
% $B_{t}$ for $0\leq t\leq1/2$ and $\bar{X}_{0}$), where $b\in\mathcal{W}^{1/2}%
% $. Then $r^{1}(dv\times ds)(W^{1})$ will define a progressively measurable
% control, and we can construct $\bar{X}_{t}$ for $0\leq t\leq1/2$ by solving
% the SDE. Note that by construction $\bar{X}_{1/2}$ has (conditional)
% distribution $\bar{\beta}_{1/2}$.
We then consider $(B_{[1/2,1]},\bar X_{1/2}^1)$ where $B_{[1/2,1]}$ is the restriction of $B$ to the
second half of the interval $[1/2,1]$, and then set $B^2=B_{[1/2,1]}$ as well as $\bar X_{0}^2 = \bar X_{1/2}^1$. We then perform the exact same construction to obtain the quadruplet $(B^2,\bar X^2,R^2,W^2)$ which provides again an $\mathrm{HCD}_{b,\sigma}$ system for its natural filtration. %conditional on $(B^2,\bar X_{0}^2)$ under the joint law $g^1$. % the restricted to the do the analogous construction on with $W^{2}$ again an independent
%Brownian motion and relaxed control $R^{2}(dv\times ds)$.
We can now construct by concatenation a triplet $(\bar X,R,W)$ on the time interval $[0,1]$. $W$ is the
concatenation of $W^{1}$ and $W^{2}_{\cdot - 1/2}-W^1_{1/2}$; $\bar X$ is the direct concatenation of $\bar X^1$ and $\bar X^2$; and $R(dv \times ds)$ is the sum of $R^{1}(dv\times
ds)$ and $R^{2}(dv\times ds)$ where the time variable of $R^2$ is shifted by $1/2$. Because this is time-ordered construction, the resulting
$(B,\bar{X},R,W)$ is again a $\mathrm{HCD}_{b,\sigma}$. Note that with this construction $B_{0}$, $B_{1/2}$, and $B_{1}$ all have the same distribution, so that the concatenated system inherits endpoint stationarity automatically. It also satisfies 
\[
\mathbb{E}\int_{0}^{1}\delta_{B_{t}}(d\mu)dt=\lambda(d\mu)
\]
since the latter property is a time average. The obtained distribution $g^0$ of $(B,\bar{X},R,W)$ system hence takes values in $\mathcal{G}^{1}%
(\lambda)$,
and moreover by construction the cost per unit time is left invariant
\[
\mathbb{E}\int_{\mathbb{R}^{p}\times\lbrack0,1]} \frac12 \left | v\right | ^{2}R^0(dv\times
ds)=\mathbb{E}\int_{\mathbb{R}^{p}\times\lbrack0,1/2]}\left | v\right | ^{2}R^1(dv\times
ds)=I^{1/2}(\lambda).
\]

\textit{Independence with respect to dyadic $\delta$.} The construction above, written for a generic $a>0$, shows that $I^{2a}(\lambda)\le I^{a}(\lambda)$. Conversely, let $g$ be an optimizer in $\mathcal G^{2a}(\lambda)$, and consider its restrictions to $[0,a]$ and to $[a,2a]$, the latter shifted back to $[0,a]$ (with re-centered Brownian motion and initial $\sigma$-field $\mathcal F_a$). Both are rHCD systems on $[0,a]$, and by convexity of $\mathrm{rHCD}_{b,\sigma}$ so is their mixture with weights $\frac12,\frac12$. The first component of this mixture has marginal distributions $\frac12(h_0+h_a)$ at time $0$ and $\frac12(h_a+h_{2a})$ at time $a$, where $h=[g]_1$. These coincide since $h_0=h_{2a}$, so the mixture is endpoint stationary. Its time average is $\frac1{2a}\int_0^{2a}h_s\,ds=\lambda$, and by linearity its cost equals that of $g$. Hence $I^{a}(\lambda)\le I^{2a}(\lambda)$, so that $I^{2^{-n}}(\lambda)=I^1(\lambda)$ for all $n\in\mathbb N$.

Now let $n \in \mathbb N $ be generic, and let $g^{n}\in \mathcal G^{2^{-n}}(\lambda)$ be a cost minimizer satisfying (\ref{eqn:catcost}). By iterating the construction above, there is a $2^{n}$ times concatenated version of $g^{n}$ labeled $\bar{g}^{n} \in \mathcal G^{1}(\lambda)$ that is also a minimizer in the definition of
$I^1(\lambda)$. Since the cost has compact level sets, the sequence $\{\bar g ^n\}_{n=0}^\infty$ is relatively compact and any adherence point denoted by $\bar g$ is  again a relaxed HCD system in $\mathcal G^{1}(\lambda)$. By lower semi-continuity of the cost, it is again a minimizer in the definition of $I^1$.

We now claim that $\bar g$ has stronger stationarity property than just end point stationarity: it satisfies the time-shift invariance property for any dyadic translations, that is a translation of the form $h=k/2^{n}$ for all $k,n$ integers with $0\leq h \leq 1$. This is a direct consequence of the concatenation construction above in which any construction on the sub interval $[k_1/2^n,k_2/2^n]$ are exactly the same and given by the $(k_2-k_1)$ times concatenation of $g^{n}$. As we have seen already, taking the restriction on a sub time interval is continuous, and thus the limit $\bar g$ inherits the time-shift invariance.

It remains to show that time-shift invariance holds for any translation. Since the dyadic reals are dense in $[0,1]$, it is sufficient to check the continuity property of the time restriction shift $h \mapsto g_{[s_0+h,t_0+h]} \in P(\mathcal Z^{t_0-s_0})$ for a general $s_0,t_0$.
This follows directly from the continuity of the time restriction shift on the coordinates: $h \mapsto \beta_{[s_0+h,t_0+h]} \in P(C[s_0,t_0]:\mathbb T ^ d))$, $h \mapsto \varphi_{. + h } \in C([s_0,t_0]:\mathbb T ^ d)$ (Brownian motion being similar), and $ h \mapsto 1_{[s_0,t_0]}r(dv\times d(s -h) ) \in \mathcal R ^1$. The continuity of the first two maps is a direct consequence of the continuity of paths in $C([0,1]:\mathbb T ^ d)$ and the associated topology of uniform convergence. The third follows from the continuity of $h \mapsto \int_{s_0+h}^{t_0+h} f(s,v) r( dv \times ds)$ for any $f$ continuous and bounded.
This holds because the marginal in time of $r$ is Lebesgue measure, and hence atomless.

\textit{Independence with respect to a general $\delta$.} The construction above can be carried out on any time interval $[0,L]$. For $\delta'\le L$, the restriction to $[0,\delta']$ of the obtained time-shift invariant optimizer is stationary, hence endpoint stationary, with $\mathrm{law}(B_t)=\lambda$ for all $t$, and has the same cost per unit time. It thus belongs to $\mathcal G^{\delta'}(\lambda)$, and $I^{\delta'}(\lambda)\le I^{L}(\lambda)$. Taking $L=2^m\delta\ge\delta'$ gives $I^{\delta'}(\lambda)\le I^{\delta}(\lambda)$, and exchanging the roles of $\delta$ and $\delta'$ yields $I^{\delta'}(\lambda)=I^{\delta}(\lambda)$.

% \mathias{We no longer the argument below}
% {\tiny
% Indeed, by
% the Skorokhod representation we can find a probability space and random
% variables $B^{n}$ and $B$, each with distribution $[\bar{g}^{n}]_{1}$ and
% $[\bar{g}]_{1}$, respectively, such that $B^{n}\rightarrow B$ w.p.1. Let
% $\lambda^{n}(A)=P\{B_{0}^{n}\in A\}$, so that automatically $\lambda
% ^{n}(A)=P\{B_{j2^{-n}}^{n}\in A\}$ also holds for $1\leq j\leq2^{n}$.

% Since the collection $\{B^{n},n\in N,B\}$ is tight, given any $\varepsilon>0$
% there is a compact subset $K_{1}$ of $P(C([0,1]:S))$ such that $P\{B^{n}\notin
% K_{1}\}\leq\varepsilon$, and hence a compact subset $K_{2}$ of $C([0,1]:S)$
% such that for all $B^{n}\in K_{1}$ we have $B^{n}(K_{2}^{c})\leq\varepsilon$.
% Let $m_{\delta}(\varphi)$ denote a modulus of continuity that applies to all
% $\varphi\in K_{2}$. If we choose $\delta>0$ such that $m_{\delta}(\varphi
% )\leq\varepsilon$, then for all $n\geq-\log\delta/\log2$ we have that
% $B^{n}\in K_{1}$ and $|t-s|\leq\delta$ implies $d(B_{t}^{n},B_{s}^{n}%
% )\leq\varepsilon$ in the Levy-Prohorov metric on $P(S)$. From this we find
% that $d(\lambda_{t}^{n},\lambda_{s}^{n})\leq\varepsilon$ in the Levy-Prohorov
% metric on $P(P(S))$, where
% \[
% \lambda_{s}^{n}(A)=[\bar{g}^{n}]_{1}(\{\beta:\beta_{s}\in A\}).
% \]
% Since (\ref{eqn:catcost}) and (\ref{eqn:catave}) hold, we conclude that
% $\lambda_{s}^{n}\rightarrow\lambda$ uniformly in $s$ as $n\rightarrow\infty$,
% $\lambda(A)=[\bar{g}]_{1}(\{\beta:\beta_{s}\in A\})$ for all $s\in\lbrack
% 0,1]$, and that $\bar{g}$ optimizes in the definition of $I^{1}(\lambda)$.
% }
\end{proof}

\begin{remark}
The optimizer $\bar{g}$ is obtained as a limit in distribution of $\bar g ^n$ constructed as a Markov chain on dyadic times of order $n$. As is well-known the limit in distribution of a Markov chain may not be Markov without some form of uniform Feller assumption on the probability transition,
which may not be true in the considered space. As a consequence the limit $\bar g$ may not have appropriate Markovian features, and the underlying HCD controlled system may not have a  feedback structure. It is an open problem to know whether or not there exists rate function minimizers having this additional property.
\end{remark}
% \subsection{Alternative expression of the rate function. Additional
% Properties.}

% %\textbf{Restriction} If $\mathcal Z _ {[0,\delta]} $ denotes the canonical space on time interval $[0,\delta]$ and $[a,b] \subset [0,\delta]$, the restriction on $[a,b]$ generates by push-forward a continuous map from $P(\mathcal Z _ {[0,\delta])$ to $P(\mathcal Z _{[a,b]}$ that we will call the restriction map.
% Let us denote by $P_{\mathrm{stat},\lambda}(P(C(\mathbb{R }: S ))$ the space
% of distributions over distributions of continuous processes with time index in
% $\mathbb{R}$ that are invariant by time shift (stationarity) with invariant
% marginal in time $\lambda\in P(P(S))$ If $\{ \beta_{t} \}_{t \in\mathbb{R}}$
% is a continuous path in $P(S)$, denote by $X^{\{ \beta_{.} \}}$ the strong
% solution of the SDE
% \[
% d X_{t} = b(\beta_{t},X_{t}) d t + \sigma(X_{t}) d W_{t} .
% \]

% \begin{lemma}
% The rate function can be expressed as:
% \[
% I(\lambda)=\inf_{g\in P_{\mathrm{stat},\lambda}(P(C(\mathbb{R}:S))}\frac
% {1}{\delta}\int R(\beta_{\lbrack0,\delta]}||\mathrm{law}(X_{t}^{\{\beta_{.}%
% \}},\,t\in\lbrack0,T]))g(d\beta),
% \]
% the right hand side being independent of $\delta>0$.
% \end{lemma}

\section{Lower bound analysis}\label{sec:low}

The goal of this section is to prove the uniform Laplace lower bound.

\begin{theorem}\label{thm:LB}Let Assumptions~\ref{ass:strong_1}-\ref{ass:sol_unique}-\ref{ass:non-MF}-\ref{ass:elliptic} hold true. For any
bounded and continuous $\mathcal{K}:P(P(C([0,\delta]:\mathbb{T}^d))) \rightarrow \mathbb{R}$,
\[
\liminf_{J,N\rightarrow\infty}\inf_{\boldsymbol{x}^{N}\in \mathbb{T}^{N\times d}}\frac
{1}{\delta NJ}\log \mathbb{E}_{\boldsymbol{x}^{N}}\left[  e^{-NJ\delta \mathcal{K}(\mathcal M^{\delta,N,J}%
)}\right]  \geq-\inf_{h \in P(P(C([0,\delta]:\mathbb{T}^d)))}\{J^{\delta}_{\mathrm{ES}}(h ) + \mathcal{K}(h)\},
\]
with rate function $J^\delta_{\mathrm{ES}}$ as defined as in Theorem \ref{thm:LDP_disc}.
\end{theorem}

Throughout the section, we fix $\delta > 0$ and $\mathcal{K}: P(P(C([0,\delta]:\mathbb T ^d))) \to \mathbb R$, a continuous bounded Lipschitz function. We recall that when the rate function has compact level sets, proving a Laplace bound for Lipschitz test functions $\mathcal{K}$ suffices to obtain the Laplace bound for all continuous $\mathcal{K}$, by a generic uniform approximation argument on compacts (see Section~\ref{sec:Laplace}).

We consider a minimizer $$h ^\star \in \mathop{\mathrm{argmin}}_{h \in P(P(C([0,\delta]:\mathbb{T}^d))) }%
\{J_{\mathrm{ES}}^{\delta}(h)+\mathcal{K}(h)\} . $$
The proof relies on the representation formula of Corollary~\ref{cor:delta_rep}, which allows us to lower bound the Laplace integral with the control cost of controlled particle systems. The proof uses  a specific, well-chosen construction: a mixture of i.i.d. particles with common distribution given by relaxed hierarchical control systems. These systems are specifically derived from the ergodic components of $h^\star$. They are by construction endpoint stationary and give rise to ergodic stationary measure-valued Markov chains in $P(C([0,\delta]:\mathbb T ^ d))$. Ergodicity and a conditional law of large numbers then enable one to pass to the limit.

 We first extract ergodic components associated with the endpoint stationarity of $h^\star$. Next, we identify finite cost endpoint stationary rHCD systems associated with these ergodic components, as well as special finite cost non-stationary rHCDs used to ``bridge'' from any initial condition to any finite cost stationary behavior (the uniform ellipticity Assumption~\ref{ass:elliptic} is critical here). The construction of the particle system in the form of an associated mixture of independent particles follows. Finally, we obtain the desired lower bound by passing to the limit in the main representation.

\subsection{Extraction of ergodic components}
If $B_{[0,\delta]} \sim h^\star$, we can define a regular conditional kernel $\Gamma(\beta_0, d \beta)$ compatible with $\mathrm{law}(B_{[0,\delta]} \mid B_0)$. Since $h^\star$ is endpoint stationary, the recursion $B'_{[0,\delta]} \sim \Gamma(B_{\delta}, d \beta)$ uniquely defines a stationary Markov chain on $P(C([0,\delta]:\mathbb{T}^d))$.

By the usual ergodic decomposition theorem for Markov chains (see~\cite{hernandez2003markov}), $h^\star$ can be decomposed into a convex combination of ergodic (extremal) components $h^\star_\theta \in P(P(C([0,\delta]:\mathbb{T}^d)))$ such that
\[
h^\star = \int_0^1 h^\star_\theta d \theta .
\]
By the entropic representation of Proposition~\ref{pro:entr}, we know that
\[
J^\delta(h^\star) = \frac{1}{\delta} \int_{P(C([0,\delta]: \mathbb T ^d))} \mathcal R ( \beta \Vert \mathrm{law}( X ^{(\beta)})) \,  \int_0^1 h^\star_\theta(d \beta ) d \theta < + \infty,
\]
so that according to the same proposition, $h^\star_\theta$ corresponds to a $\mathrm{HCD}_{b,\sigma}$ system for almost all $\theta$.

\subsection{Endpoint constraints}

In this section, we  show that uniformly in the initial distribution we can reach a prescribed distribution with finite cost. We denote by $\ell$ Lebesgue measure on the torus $\mathbb{T}^d$.
\begin{lemma}\label{lem:glue} Let a finite cost, endpoint stationary, $h \in  P(P(C([0,\delta]:\mathbb{T}^d)))$ be given ($J^\delta_{\mathrm{ES}}(h) < +\infty $), and assume the conditions of Theorem \ref{thm:LB}. Then for any prescribed distribution $\tilde h_{0} \in P(P(\mathbb T ^d ))$, there exists an $\mathrm{HCD}_{b,\sigma}$ system $(B,\bar X , V , W)$ with $(B_0,\bar X_0)$ and $(B_\delta,\bar X_\delta)$ independent, $\mathrm{law}(B_{0}) = \tilde h_{0}$, $\mathrm{law}(B_{\delta}) = h_\delta = h_{0}$, and with cost
\[
\mathbb{E} \frac{1}{2 \delta} \int_0^\delta | V_t |^2 dt \leq 2J^\delta_{\mathrm{ES}}(h) + C(\delta,\sigma,b ) < + \infty .
\]
In the above, the constant $C(\delta,\sigma,b) < + \infty$ depend only on the two-sided uniform bounds associated with the density at time $\delta$ of solutions of SDEs with coefficients $(b,\sigma)$.
\end{lemma}

\begin{proof}

\underline{Step~$1$}. We first show that $\mathbb{E} \mathcal{R}(B_{\delta}\Vert\ell)$ can be controlled
using $J^{\delta}(h)$.
% Recall that $B$ has the distribution
% $[g^{\ast}]_{1}$, where $g^{\ast}$ is optimal in the
% definition of the rate function. Using the variational formula for functionals of
% Brownian motion,\footnote{PD - need proof of L3.14}
Using the entropic representation of Proposition~\ref{pro:entr}, the rate function can be re-written
\[
J^\delta_{\mathrm{ES}} (h)=\frac{1}{\delta}  \int \mathcal{R}(\beta \Vert\mathrm{law}(X_{t}^{(\beta)}%
,t\in\lbrack0,\delta])) h(d \beta) \geq\frac{1}{\delta}\int \mathcal{R}( \beta_{0,\delta}%
\Vert \mathrm{law}(X_0^{(\beta)},X_{\delta}^{(\beta)})) h(d \beta),
\]
where in the above $X^{(\beta)}$ is the solution of the SDE \eqref{eq:fixed_MF} with fixed mean-field drift
$b(X_{t}^{(\beta)},\beta_{t})dt$ (recall that we are assuming the form $\sigma (x)$ for the diffusion coefficient here) and initial distribution $\beta_{{0}}$. Then
\begin{align*}
\int \mathcal{R}( \beta_{0,\delta}%
\Vert \mathrm{law}(X_0^{(\beta)},X_{\delta}^{(\beta)})) h(d \beta) & = \int \, \int  \mathcal{R}( \beta_{\delta|0} (x)
\Vert \mathrm{law}(X_{\delta}^{(\beta)} \mid X_0^{(\beta)} = x)) \beta_0(d x) h(d \beta) \\
& = \int \mathcal{R}(\beta_{\delta|0}(dx'|x) \Vert\ell(dx'))\beta_0(dx)h(d\beta)\\
& \qquad -\int \log  p_{\delta}^{(\beta)}(x,x^{\prime}) \, \beta_{0,\delta}(d x d x') h(d \beta)\\
& \geq  \mathbb{E} \mathcal{R}(B_{\delta}\Vert\ell)-\int \log  p_{\delta}^{(\beta)}(x,x^{\prime}) \, \beta_{0,\delta}(d x d x') h(d \beta)
\end{align*}
where $p_{\delta}^{(\beta)}(x,x^{\prime})$ is the semi-group density of $X^{(\beta)}$ with respect to $\ell(d x')$. Under Assumption~\ref{ass:elliptic}, the two-sided Gaussian bounds for the transition densities of non-degenerate SDEs with H\"older continuous diffusion matrix and bounded measurable time-dependent drift~\cite{menozzi2021density}, transferred to $\mathbb T^d$ by periodization, ensure that $\log p_{\delta}^{(\beta)}(x,x^{\prime})$
is uniformly bounded from above by $C_{2}(\delta,\sigma,\Vert b\Vert_{\infty})$, so that in the end
\[
\mathbb{E}\mathcal{R}(B_{\delta}\Vert\ell)\leq\delta J^\delta_{\mathrm{ES}} (h)+C_{2}(\delta,\sigma, b).
\]

\underline{Step~$2$.} Given any endpoints distributions $\beta_{0},\beta_{\delta} \in P(\mathbb T ^d)$ with $\mathcal R (\beta_\delta \Vert \ell ) < + \infty$, we now measurably construct a trajectorial  extension as $\beta \in P(C([0,\delta]:\mathbb{T}^d))$ of the product distribution $\beta_0 \otimes \beta_\delta$; this is done using the bridge (in the spirit of Brownian bridges) of a simple SDE (Nota Bene: the specific bounded drift of the latter will only modify the final constants).

We denote by $Y^{(\beta_0)}$ the distribution of the pathwise unique solution of
$dY^{(\beta_0)}_{t}=b(Y^{(\beta_0)}_t,\beta_0)dt + \sigma(Y^{(\beta_0)}_{t})dW_{t}$ with initial distribution $\beta_0(dx)$. We next use the unique smooth conditional kernel $\mathrm{law}(Y^{(\beta_0)} \mid Y^{(\beta_0)}_{0} = y ,Y^{(\beta_0)}_{\delta} = y')$ to define the ``bridge'' distribution, and define the process distribution $\mathrm{law}(\bar X) \doteq \mathrm{law}(Y^{(\beta_0)} \mid Y^{(\beta_0)}_{0} = y ,Y^{(\beta_0)}_{\delta} = y') \beta_0(d y) \beta_{\delta}( d y')$. The
relative entropy then simplifies by the chain rule to%
\begin{align*}
\mathcal{R}(\mathrm{law}( \bar{X} ) \Vert \mathrm{law}(Y^{(\beta_0)}) )  &
= \mathcal{R}(\beta_0 \otimes \beta_{\delta} \Vert\mathrm{law}(Y^{(\beta_0)}_{0},Y^{(\beta_0)}_{\delta}))\\
&= \int_{\mathbb{T}^d} \mathcal{R}(\beta_{\delta}\Vert\mathrm{law}(Y^{(\beta_0)}_{\delta}|Y^{(\beta_0)}_0 = y)) \beta_0(d y ) \\
&  =\mathcal{R}(\beta_{\delta}\Vert\ell)-\int_{\mathbb T ^d \times \mathbb T ^d} \left[  \log p_{\delta}(y,y^\prime)\right] \beta_0(d y) \beta_{\delta}(d y^\prime)
\end{align*}
where $p_{t}$ is the semi-group density of $Y^{(\beta_0)}$. By the Gaussian lower bound of~\cite{menozzi2021density}
\[
\sup_{y,y^{\prime}\in \mathbb T ^d }-\log p_{\delta}(y,y^{\prime})\leq C_{1}(\delta
,\sigma,\Vert b \Vert_\infty)<\infty .
\]
\underline{Step~$3$.} We consider $B_0 \sim \tilde h_0$, draw independently $B_\delta \sim h_0$ , and construct $\bar X$ conditionally on $(B_0,B_\delta)$ using Step~$2$, with $(\bar X_0, \bar X_\delta) \sim B_0 \otimes B_\delta$ and the bridge of a pathwise unique SDE;
we set eventually $ B = \mathrm{law}( \bar X \mid  B_0 \otimes B_\delta )$, and denote $\tilde h = \mathrm{law}(B)$. Using the estimates of Steps~$1-2$, we get that
\begin{align}\label{eqn:2bound}
\int \mathcal R ( \beta \Vert \mathrm{law}(Y^{(\beta_0)})) \tilde h (d \beta) \leq C_1 + C_2 + \delta J^\delta_{\mathrm{ES}}(h).
\end{align}
From the control representation of relative entropy of Proposition~\ref{pro:repr_SDE} and Remark~\ref{rem:param_repr} below, we know that we can represent $\tilde h$ as the distribution of the first component of a $\mathrm{HCD}$ system with associated controlled SDE
\[
d \bar X_t = b(\bar X_t, B_0) dt + \sigma(\bar X_t) U_t dt + \sigma(\bar X_t) d W_t
\]
and control cost given by the relative entropy term in \eqref{eqn:2bound}.
Setting $V_t \doteq U_t + \sigma^{+}(\bar X_t) (b(\bar X_t, B_0)  -   b(\bar X_t, B_t) )$, it yields that $(B,\bar X, V, W)$ is an $\mathrm{HCD}_{b,\sigma}$ system with cost
\[
\mathbb{E} \frac{1}{2} \int_0^\delta | V_t |^2 d t \leq  C_0 + 2( C_1 + C_2+ \delta J^\delta_{\mathrm{ES}}(h) ),
\]
where $C_0= C_0(\delta,b,\sigma)<\infty$, and where $\sigma^{+}\doteq\sigma^T(\sigma\sigma^T)^{-1}$ denotes the right inverse of $\sigma$, which is bounded under Assumption~\ref{ass:elliptic}.

\end{proof}

\subsection{Construction of the particle system}

Let $\epsilon > 0$ be given. Using the decomposition into ergodic components and the law of large numbers, one can find distributions $\{ h_{p} \}_{p=1}^P$, with each $h_p$ stationary ergodic for a Markov transition $\Gamma_{h_p}$, and whose convex combination $h^{\star,P} \doteq \sum_{p=1}^{P} h_p/P$ satisfies
\begin{equation}\label{eqn:lastbound}
    |J^\delta_{\mathrm{ES}}(h^{\star,P}) + \mathcal{K}(h^{\star,P}) - J^\delta_{\mathrm{ES}}(h^{\star}) -\mathcal{K}(h^{\star})|\leq  \epsilon .
\end{equation}
For instance, one may draw $h_1,\dots,h_P$ independently from the ergodic decomposition of $h^\star$ (each sample is then stationary ergodic). Since $J^\delta_{\mathrm{ES}}$ is affine and $J^\delta_{\mathrm{ES}}(h^\star)<+\infty$, the strong law of large numbers yields $J^\delta_{\mathrm{ES}}(h^{\star,P}) \to J^\delta_{\mathrm{ES}}(h^\star)$ almost surely, while Varadarajan's theorem~\cite{varadarajan1958convergence} (almost sure weak convergence of empirical measures, here of $\frac1P\sum_{p}\delta_{h_p}$, followed by continuity of the barycenter map) yields $h^{\star,P} \to h^\star$ weakly, hence $\mathcal K(h^{\star,P}) \to \mathcal K(h^\star)$ almost surely. So~\eqref{eqn:lastbound} holds for some realization and $P$ large enough.

\paragraph{A pathwise, measure-valued, Markov chain.}

We first construct $J$ iterations of a Markov chain $B^{(j)}$ indexed  by $j=1 ,\ldots, J$ with state space $\mathcal{B}%
^{\delta}$. With a slight abuse of notation, we anticipate on the construction in the next paragraph and consider $B^{(j)}$ as the restriction
$$
B^{(j)} = B_{[\delta (j-1) , \delta j]}
$$
of a forthcoming $B \in [0,\delta J]$ on the time interval $[\delta (j-1) , \delta j]$
% :
% \[
% B^{(j)} = B^{(j)}_{[\delta (j-1) , \delta j]} \in \mathcal{B},
% ^{\delta}
% \]
so that it will be easier to visualize its future role. Hence this chain will have the property that $B^{(j+1)}_0 = B^{(j)}_\delta$ for all $j\geq 1$. %on the full time interval $[0,\delta J]$.

Assuming $J \geq 2 P$, we next define
\[
J_p \doteq \lfloor J \times p/P \rfloor, \quad p= 1 ,\ldots , P,
\]
which satisfies $|J_{p} - J_{p-1} - J/P |\leq 1$. The chain $\{B^{(j)}\}_{j \geq 1}$ will be constructed so that its restrictions to the indices $$ J_{p-1}+2 \leq j \leq J_{p} $$ are stationary and independent with distribution $h_p$ for each $p=1 ,\ldots ,P$. Elements of the chain for indices
$$
j \in \{ 1, \, J_{1}+1, \ldots , J_{P-1}+1 \}
$$
will be non-stationary and constructed to ``bridge'' between the above stationary ergodic sequences with different invariant distributions $h_p$.
The bridge $B^{(1)}=B_x^{(1)}$,
which corresponds to $[0,\delta]$,
is somewhat different from the later bridges,
in that it bridges a Dirac distribution at a generic initial location $x \in \mathbb{T}^d$ to a random distribution on $P(\mathbb{T}^d)$ that is consistent with the endpoint distribution of $h_1$.
While later bridges are used just once,
this bridge will be used $N$ times in the construction of the particle system to deal with the distinct initial conditions $\{ x_i \}_{i=1}^N$ of the SDEs.

The construction evolves forward in time as follows.
\begin{enumerate}
    \item We first sample  $B^{(1)}_\delta \sim [h_1]_{s=0}$, where we recall $[h_1]_{s=0}$ is the $s=0$ marginal of $h_1$. Let now an arbitrary $x \in \mathbb{T}^d$ be given.
We next use Lemma~\ref{lem:glue} to sample $B^{(1)}$ as a bridge with initial condition $B^{(1)}_0(dy)=\delta_{x}(dy)$ w.p.1 and terminal condition $B^{(1)}_\delta$ . %and $B^{(1)}_\delta  \sim [h_1]_{s=0}$, where we recall $[h_1]_{s=0}$ is the $s=0$ marginal of $h_1$. %The restriction of $B$ to $[0,\delta]$ is then $B^{(1)}$.
    \item We set $B^{(2)}_0 = B^{(1)}_{\delta} $ and sample $B^{(j)}$ recursively for $2 \leq j \leq J_{1}$, according to the conditional distribution
    \[
P\{B^{(j)} \in d \beta | B^{(j-1)}_\delta=\mu \}=\Gamma_{h_1}(d\beta|\mu).
\]
    \item For $p=2,\ldots,P$ the procedure is analogous. We first sample independently of the past $B^{(J_{p-1}+1)}_\delta = B^{(J_{p-1}+2)}_0 \sim [h_{p}]_{0}$, and then the bridge $B^{(J_{p-1}+1)}$ on the time interval $[J_{p-1}\delta ,(J_{p-1}+1)\delta]$ using Lemma~\ref{lem:glue} by connecting the two independent random measures $B^{(J_{p-1})}_\delta\sim [h_{p-1}]_{\delta} $ and $B^{(J_{p-1}+1)}_\delta = B^{(J_{p-1}+2)}_0 \sim [h_{p}]_0$. The recursive sampling over the intervals $[(j-1)\delta,j\delta]$ for $J_{p-1}+2 \leq j \leq J_{p}$ then uses
    \[
P\{B^{(j)} \in d \beta | B^{(j-1)}_\delta=\mu \}=\Gamma_{h_p}(d\beta|\mu).
\]
\end{enumerate}
At the end we have defined $B^{(j)}$ for all $j = 1, \ldots ,J$. The costs associated with the bridge sections will be bounded above by $2J_{\mathrm{ES}}^{\delta}(h_p)+C(\delta,\sigma,b)$ for $p=1,\ldots,P$, and the corresponding distribution of $B^{(J_{p-1}+1)}$ over the bridge intervals corresponding to $p>1$ will be denoted $h^{\mathrm{bridge}}_p$.
Note that in the forthcoming construction of the particle systems, particles will be built as a mixture from the same $B^{(j)}$ for $j \geq 2$ (that is on the time interval  $[\delta,J_P\delta]$), and the only part that will depend on the particle index is $B^{(1)}_{x_i}$ on the time interval $[0,\delta)$. $B^{(1)}_{x_i}$ will have the same endpoint $B_\delta$ for all $i$, but the bridge linking a particular initial condition to $B_\delta$ will depend on the initial condition.

\paragraph{Construction of the associated rHCD system.}

Iteratively for $j = 1 ,\ldots ,J$, we now construct compatible $\mathrm{rHCD}_{b,\sigma}$ systems $(B^{(j)},\bar X^{(j)},R^{(j)},W^{(j)}) \in \mathcal{Z}^{\delta}$,
with all the elements of the $j$th system defined on the time interval $[\delta(j-1),\delta j]$, and all random quantities on the same probability space.  %We first define it on the time interval $[0,\delta]$ by working on the initial copy of $\left(  \mathcal{X}^{\delta}%
%\times\mathcal{R}^{\delta}_{1}\times\mathcal{W}^{\delta}\right)$ (corresponding to $k=0$).

First, since the entropic cost of the distribution of $B^{(j)}$ is finite, the entropic representation theorem of Proposition~\ref{pro:entr} states that there exists an associated $\mathrm{rHCD}_{b,\sigma}$ distribution $g^{(j)} \in P(\mathcal Z ^ \delta)$ with $[g^{(j)}]_1 = \mathrm{law}(B^{(j)})$. We recall that $g^{(j)}$ is independent of $j$ for $J_{p-1}+2 \leq j \leq J_p$ with $[g^{(j)}]_1 = h_p$, and with $[g^{(J_{p-1}+1)}]_1 = h^{\mathrm{bridge}}_p$.

If $j=1$, we set $\bar X_0^{(1)} = x$, and for $j>1$ we set $\bar
{X}_{(j-1)\delta}^{(j)} = \bar
{X}_{(j-1)\delta}^{(j-1)}$. We
abuse notation somewhat and sample the remaining parts of the rHCD system given the pair $(B^{(j)},\bar
{X}_{(j-1)\delta}^{(j)}) \in\mathcal{B}^{\delta} \times \mathbb T ^d$ according to
\[
[g^{(j)}]_{2,3,4|1}(d\varphi,dr,db| \bar
{X}_{(j-1)\delta}^{(j)},B^{(j)}),
\]
which is well-defined almost everywhere
as a regular conditional probability since in our construction $B^{(j-1)}_{(j-1)\delta} = B^{(j)}_{(j-1)\delta}$ so that $\mathrm{law}(\bar
{X}_{(j-1)\delta}^{(j)} \mid B^{(j)}_{(j-1)\delta}) = \mathrm{law}(\bar
{X}_{(j-1)\delta}^{(j-1)} \mid B^{(j-1)}_{(j-1)\delta}) = B^{(j)}_{(j-1)\delta}$, and the pair $(B^{(j)}_{(j-1)\delta}, \bar
{X}_{(j-1)\delta}^{(j)})$ is indeed distributed according to the appropriate marginals of $g^{(j)}$. In particular $(B^{(j)},\bar X^{(j)},R^{(j)},W^{(j)})$ has distribution $g^{(j)}$.

The obtained  $\mathrm{rHCD}_{b,\sigma}$ systems $(B^{(j)},\bar X^{(j)},R^{(j)},W^{(j)}) \in \mathcal{Z}^{\delta}$ for $j = 1 ,\ldots ,J$ can now be easily concatenated on the full time interval $[0,\delta J]$ into a single system in $ \mathcal{Z}^{\delta J}$. Indeed, by construction, the processes $\{\bar{X}_{t}^{(j)}\}_{t=(j-1)\delta}^{j\delta}$ can be
concatenated to produce a continuous process $\{\bar{X}^x_{t}\}_{t=0}^{\delta J}$. In the same way, the relaxed controls are concatenated by addition to produce a relaxed control $R^x \in \mathcal R_1^{J \delta}$, and similarly for the Brownian motion $W$ by setting $W_{s + \delta (j-1)} - W _{\delta (j-1)} = W^{(j)}_{s}$.
(An analogous concatenation is spelled out in detail in the proof of Proposition~\ref{pro:improved_optim_gen}.)
We then set
\[
B^x \doteq \mathrm{law}(\bar X_t^x ,0\leq t \leq J\delta\mid B^{(j)}, \, 1\leq j \leq J),
\]
and consider as before the canonical natural filtration generated by $(\bar{X}^x,R^x,W)$ augmented the initial sigma-field with $\sigma(B)$. In the above, the superscript $x$ stresses the dependence on the initial condition $x \in \mathbb T ^d$. The process $\bar{X}^x$ is by construction a solution on $[0,\delta J]$ to the SDE
\begin{equation}\label{eqn:consys2}
    d\bar{X}_{t}^x=b(\bar{X}^x_{t},B^x_{t})dt+\sigma(\bar{X}^x_{t})dW_{t}%
+\sigma(\bar{X}^x_{t}) U_{t} dt
\end{equation}
with initial condition $x$
where, for the considered filtration,  $\{W_{t}\}_{t=0}^{\delta J}$
is a Brownian motion and $U_{t} = \int v R(dv \mid t) $ is a
progressively measurable control with finite cost. %We thus obtain a $\mathrm{rHCD}_{b,\sigma}$ system on the time interval $[0,\delta J]$ denoted
Let
\[
g^{x} = \mathrm{law}(B^x,\bar X^x, R^x, W).
\]
% and its cost satisfies
% \[
% E \int_0^{\delta J} \frac12 \vert U_t \vert ^2 d t \leq \sum_{p=1}^{P} 2 \delta \frac{J}{P} J^\delta_{\mathrm{ES}}(h_p)  + C .
% \]

\paragraph{Construction of the mixture particle system.}
For each $J \geq 2 P$, the particle system is defined as a sequence of rHCD systems on the sample space
% \[
% \Omega \doteq\mathcal{B}^{\delta J}\times   \left(  \mathcal{X}^{\delta J}%
% \times\mathcal{R}^{\delta J}_{1}\times\mathcal{W}^{\delta J} \right)  ^{\mathbb N _+}
% \]
% OR PERHAPS
\[
\Omega \doteq \left( \mathcal{B}^{\delta J}\times \mathcal{X}^{\delta J}%
\times\mathcal{R}^{\delta J}_{1}\times\mathcal{W}^{\delta J} \right)  ^{\mathbb N _+} .
\]
The latter is generated by the $\mathrm{rHCD}$ system constructed in the previous paragraph on $[0,\delta J]$ with different initial conditions for each particle. When restricted to the time interval $[\delta, \delta J]$ the particles have the same first component $B$ and are independent conditionally on it, so that their trajectories, controls and Brownian motions form a mixture of i.i.d.\ objects.

More precisely, let $\{x_i\}_{i \geq 1}$ be an arbitrary sequence in $\mathbb T ^d$. For each $i$ we remark that in the construction above the restriction $B_{[\delta,J\delta]} = B_{[\delta,J\delta]}^{x_i}$ has distribution independent of $x_i$, and we define the conditional law:
\[
g^{x}(d \beta d\varphi dr dw \mid B_{[\delta,J\delta]}   ) \doteq \mathrm{law}(B^x,\bar X^x, R^x, W \mid  B_{[\delta,J\delta]}  ) .
\]
% and for each initial condition $x_i$, we extend $B_{[\delta,J\delta]}$ to $B^{x_i}_{[0,J\delta]}$ depending on the initial condition $x_i$ using conditionally independent bridges $\{B^{(1),x_i}\}_{i \geq 1}$ on the time interval $[0,\delta]$ analogous to the construction of $B^{(1)}$ as done in the paragraph above for the initial condition $x$. We denote by $g^{x_i}$ the distribution of the associated rHCD system.
The full distribution of the particle system conditionally on $B_{[\delta, \delta J]}$ is finally defined as the conditional product
measure %(conditional i.i.d.)%
\[%
%TCIMACRO{\tprod _{i=1}^{N}}%
%BeginExpansion
\prod_{i=1}^{+\infty} \,
%EndExpansion
[g^{x_i}]_{2,3,4|1}(d\varphi^{i},dr^{i},db^{i}|B_{[\delta,J\delta]}
).
\]
With the appropriate notation and definitions of random variables we  have $(\bar{X}^{i},R^i,W^i)(\omega) = (\varphi^{i},r^i,b^i)$, and we obtain on the same probability space a sequence of rHCD systems, i.e., controlled process solutions to
\[
d\bar{X}_{t}^{i}=b(\bar{X}_{t}^{i},B_{t}^{i})dt+\sigma(\bar{X}_{t}^{i})dW_{t}%
^{i}+\sigma(\bar{X}_{t}^{i})U_{t}^{i}dt
\]
on $[0,J\delta]$, where each $\bar{X}_{t}^{i}$ has distribution
$B^i$  conditional on $B^i$  and $U_{t}^{i}\doteq\int_{\mathbb{R}^{p}%
}vR_{t}^{i}(dv)$. In the above, $B^i_{[\delta,J\delta]} = B^{i'}_{[\delta,J\delta]}$ for all particles $i,i'$, and conditionally on it, the particles are independent.

\subsection{Properties of the particle system}

The above particle system has the following fundamental properties. The first one is a direct consequence of the construction and the estimate of Lemma~\ref{lem:glue}.
\begin{lemma}[Cost]\label{lem:bridge} The total control cost $ \sum_{i=1}^N  \int_0^{J\delta} \frac{1}{2} \mathbb{E}(| U^i_t | ^2 ) d t $ of the above particle system can be decomposed as follows. For each particle $i \geq 1$ and each $p = 1 ,\ldots, P$, the stationary part of the cost satisfies
\[
\frac{1}{(J_p-J_{p-1}-1)\delta} \int_{(J_{p-1}+1)\delta}^{J_p \delta} \frac{1}{2} \mathbb{E}(| U^i_t \vert ^2 ) d t = J^{\delta}_{\mathrm{ES}}(h_p),
\]
and the bridge part
\[
\frac{1}{\delta} \int_{(J_{p-1})\delta}^{(J_{p-1}+1)\delta} \frac{1}{2} \mathbb{E}(\vert U^i_t \vert ^2 ) dt \leq 2J^{\delta}_{\mathrm{ES}}(h_p) + C(\delta,\sigma,b).
\]
\end{lemma}

The joint large time - large sample size asymptotic behavior follows from a joint conditional Glivenko-Cantelli lemma and the ergodic theorem. As usual, probability spaces in the lemma below are endowed with the Polish topology of convergence in distribution.
\begin{lemma}[Consistency]\label{lem:consist}  Uniformly in the initial conditions $\boldsymbol{x}_N =(x_1, \ldots,x_N)$, the occupation measure of the pathwise empirical distribution $\bar{\mathcal{M}}^{\delta,N,J} $ converges in probability when $(N,J) \to + \infty$ to the convex combination
$(\sum_{p=1}^P h_p) /P\in P(P(C([0,\delta] : \mathbb T ^ d    ))$.
\end{lemma}
\begin{proof} The occupation measure $\bar{\mathcal{M}}^{\delta,N,J} $ can be decomposed into the sum of its stationary terms and its $P$ bridge terms of the form
$$ \frac1J \delta_{\frac1N\sum_{i=1}^N \delta_{\bar X^i _{[\delta J_{p-1}, \delta (J_{p-1}+1)]}}} .$$ The latter have total mass $P/J$ and are thus uniformly negligible in the limit $J \to + \infty$. Each of the stationary terms is given by the occupation probability measure
\begin{equation} \label{eq:stat_part}
    \frac{1}{J_{p+1}-J_p -1} \sum_{j = J_{p}+2 }^{J_{p+1}} \delta_{\frac 1 N \sum_{i=1}^N \delta_{\bar X^i _{[(j-1)\delta,j\delta]}}}
\end{equation}
multiplied by factor $ \frac{J_{p+1}-J_p -1}{J}$, and so each has total mass equivalent to $1/P$ as $J \to + \infty$.
By continuity of addition, in order to conclude it suffices to show that \eqref{eq:stat_part}
converges in probability to $h_p$.
This fact is a consequence of the conditional independence of the particles, the conditional empirical LLN $ B^{(j)} = \lim_{N} \frac1N \sum_{i=1}^N \delta_{\bar X^i _{[(j-1)\delta,j\delta]}} $, and ergodicity. We provide an elementary proof that only uses empirical LLN below.
\end{proof}

\begin{lemma}
Let $E$ be a Polish space, and let $P(E)$ and $P(P(E))$ be endowed with the Polish topology of convergence in distribution. Let $\pi(d\theta)\in P(P(E))$ be the invariant
distribution for an ergodic transition kernel $\Gamma(\theta,d\theta')$. For each $M \geq 1$
%let $\pi^{M}(d\theta^{M})$, $\theta^{M}\in P(E^{M})$
%be given by $\pi(d\theta_1)\prod_{k=1}^{M-1}\Gamma(\theta_k,d\theta_{k+1})$.
let $\Theta^{M} \in P(E^M)$ be any random distribution such that the sequence of its marginals $ ( [\Theta^{M}]_{1}, \ldots , [\Theta^{M}]_{M}) \in P(E)^{M}$ is
a stationary Markov chain distributed according to $\pi(d\theta_1)\prod_{k=1}^{M-1}\Gamma(\theta_k,d\theta_{k+1})$. For each $N \geq 1$ let
\[
\left\{ (Y_{n}^{1,M},\ldots,Y_{n}^{M,M}) \right \}_{n=1}^N
\]
denote $N$ conditionally i.i.d.\ samples with random distribution $\Theta^{M}(d y_1, \ldots , d y_M)$. Then
\[
\frac{1}{M}\sum_{k=1}^{M}\delta_{\frac{1}{N}\sum_{n=1}^{N}\delta_{Y_{n}^{k,M}%
}}(d\theta)\rightarrow\pi(d\theta)
\]
in probability as $N,M\rightarrow +\infty$ (irrespective of the relative speed of growth).
\end{lemma}

\begin{proof} Let $d$ denote the Dudley  metric on $P(E)$ (or equivalently a bounded $W_1$ Wasserstein metric) with $d \leq 1$. Let $F:P(E)\rightarrow\mathbb{R}$ be a bounded and Lipschitz continuous function. This class is convergence determining for convergence in distribution in $P(P(E))$, so that it
suffices to show, in probability,
\begin{equation}
\frac{1}{M}\sum_{k=1}^{M} F \left ( \frac{1}{N}\sum_{n=1}^{N}%
\delta_{Y_{n}^{k,M}} \right )\rightarrow\int_{P(E)} F(\theta)\pi(d\theta
).\label{eqn:TL1}%
\end{equation}
By ergodicity we have
\begin{equation}
\frac{1}{M}\sum_{k=1}^{M}F([\Theta^{M}]_k)\rightarrow\int F(\theta)\pi
(d\theta).\label{eqn:TL2}%
\end{equation}
% almost surely when $M \to +\infty$.
% Let $\Phi_{k}^{M,N}=\frac{1}{N}\sum_{n=1}^{N}\delta_{Y_{n}^{k,M}}(dy)$.
We next claim that
\begin{equation}
\frac{1}{M}\sum_{k=1}^{M}\left[  F\left(  \frac{1}{N}\sum_{n=1}^{N}\delta_{Y_{n}^{k,M}} \right)  -F(\Theta
_{k}^{M})\right]  \rightarrow0\label{eqn:TL3}%
\end{equation}
in probability, as $N,M\rightarrow\infty$. Using the Lipschitz continuity of $F$ we get
\[
\mathbb{E}\left|  F\left( \frac{1}{N}\sum_{n=1}^{N}\delta_{Y_{n}^{k,M}} \right)  -F([\Theta^{M}]_{k})\right| %
\leq \mathbb{E} \,  d\left( \frac{1}{N}\sum_{n=1}^{N}\delta_{Y_{n}^{k,M}}, [\Theta^{M}]_k \right).
\]
Note that by construction, for each $k$, the sequence $\{Y_{n}^{k,M}\}_{n\geq 1}$ is conditionally i.i.d. with random distribution $[\Theta^{M}]_k$, so that the bound is in particular independent of $k$ by stationarity.
% element of $\boldsymbol{Y}_{n}^{M}$ it is sampled according to $\Theta_{k}%
% ^{M}$.
Denote by
\[
r_N(\theta) \doteq \mathbb{E} d\left( \frac{1}{N}\sum_{n=1}^{N}\delta_{Y_{n}^{\theta}} , \theta \right) \leq 1
\]
the expected empirical error for any i.i.d.\ sample $\{Y^\theta_n\}_{n \geq 0}$ with law $\theta$.
Then although no universal rate in $N$ exists, the Glivenko-Cantelli-Varadarajan theorem for empirical distributions ensures that $r_N(\theta) \to 0$ when $N \to + \infty$ for all $\theta \in P(E)$.
Then
\begin{align*}
\mathbb{E}\left|  \frac{1}{M}\sum_{k=1}^{M}  F\left( \frac{1}{N}\sum_{n=1}^{N}\delta_{Y_{n}^{k,M}}  \right)
-F([\Theta^{M}]_k)  \right| &  \leq\frac{1}{M}\sum_{k=1}^{M}\mathbb{E}\left|
  F\left( \frac{1}{N}\sum_{n=1}^{N}\delta_{Y_{n}^{k,M}} \right)  -F([\Theta^{M}]_k)\right|  \\
&  \leq \int_{P(E)} r_N(\theta) \pi(d \theta),
\end{align*}
and \eqref{eqn:TL3} follows by dominated convergence. When combined with \eqref{eqn:TL2} this shows \eqref{eqn:TL1},
and completes the proof.
\end{proof}

\subsection{Proof of the Laplace lower bound}

The total cost to be minimized in the representation formula for the Laplace integral is of the form
\begin{equation}\label{eq:cost_LB}
\mathbb{E}_{\boldsymbol{x}^N}\left[  \frac{1}{N}\frac{1}{\delta J}\sum_{i=1}^{N}\sum
_{j=1}^{J}\frac{1}{2}\int_{0}^{\delta}\left | V_{(j-1)\delta+t}%
^{i,N}\right | ^{2}dt+K(\bar{\mathcal M}^{\delta,N,J})\right],
\end{equation}
in which the controls are applied to the system \eqref{eqn:sdeNcont}, with $\sigma(x,\mu)=\sigma(x)$.
In this final part of the lower bound analysis, we take as a (suboptimal) choice in the variational problem the specific mixture particle system constructed above. After bounding the cost from above appropriately, we can take the limit $(N,J) \to + \infty$ to complete the proof.

First, the uniform consistency of $\bar{\mathcal M}^{\delta,N,J}$ stated in Lemma~\ref{lem:consist} directly yields
$$  \lim_{N,J \to + \infty} \sup_{\boldsymbol{x}^N} \mathbb{E}_{\boldsymbol{x}^N}\left[ \mathcal{K}(\bar{\mathcal M}^{\delta,N,J})  \right] = \mathcal{K}\left(\frac1P \sum_p h_p\right). $$

We next consider the control cost.
Note that the controls denoted $U^i_t$ in the mixture particle system are defined relative to a mean-field input to the drift (see \eqref{eqn:consys2}) which slightly differs from that which appears in \eqref{eqn:sdeNcont}. To take this into account, we denote
\[
E_{t}^{i,N} = V_{t}^{i,N} - U_t^{i},
\]
and remark that by the definition of the two control processes it holds that
$E_{t}^{i,N}=\sigma^{+}(\bar
{X}_{t}^{i})[b(\bar{X}_{t}^{i},B^{x_i}_{t})-b(\bar{X}_{t}^{i},\bar{\mu}_{t}%
^{N})]$.
% With regard to
% \[
% E_{\alpha^{N}}\left[  \frac{1}{N}\frac{1}{\delta J}\sum_{i=1}^{N}\sum
% _{j=0}^{J-1}\frac{1}{2}\int_{0}^{\delta}\Vert \bar{v}_{j\delta+t}%
% ^{i,N}\right | ^{2}dt\right]  =E_{\alpha^{N}}\left[  \frac{1}{N}\frac
% {1}{\delta J}\sum_{i=1}^{N}\sum_{j=0}^{J-1}\frac{1}{2}\int_{0}^{\delta
% }\Vert \bar{u}_{j\delta+t}^{i}+e_{j\delta+t}^{i,N}\right |
% ^{2}dt\right]  ,
% \]
For any fixed $\kappa>0$ we have
\begin{align*}
\left | U_{(j-1)\delta+t}^{i}+E_{(j-1)\delta+t}^{i,N}\right | ^{2}  &
=\left | U_{(j-1)\delta+t}^{i}\right | ^{2}+\ 2\left\langle
U_{(j-1)\delta+t}^{i},E_{(j-1)\delta+t}^{i,N}\right\rangle +\left | E_{(j-1)\delta+t}^{i,N}\right | ^{2}\\
&  \leq(1+2\kappa^{2})\left | U_{(j-1)\delta+t}^{i}\right |
^{2}+(1+2\kappa^{-2})\left | E_{(j-1)\delta+t}^{i,N}\right | ^{2}.
\end{align*}
Using the LLN for empirical measures $E_{(j-1)\delta+t}^{i,N}$ is uniformly bounded in all variables, tends to
zero in distribution, and thus can be neglected in the limits.

Using Lemma~\ref{lem:bridge}, each of the $P$ ``bridge'' terms of the control cost have a cost (corresponding to the time intervals $[J_{p-1}\delta,(J_{p-1}+1)\delta]$) that is bounded by $\delta (2J^\delta_{\mathrm{ES}}(h_p) +  C(\delta,\sigma,b))$. In particular, the initial bridge cost is uniform in the initial conditions. We can thus take the supremum over initial conditions in~\eqref{eq:cost_LB}, and the total contribution of those bridges term in~\eqref{eq:cost_LB} is thus upper bounded by
\[
\frac{1}{J} \sum_{p=1}^P \big(2J^\delta_{\mathrm{ES}}(h_p) +  C(\delta,\sigma,b)\big) \to_{N,J \to + \infty} 0 .
\]
Using Lemma~\ref{lem:bridge} again, each of the $P$ complementary stationary terms in the control cost   in~\eqref{eq:cost_LB} have a cost given by $(J_p-J_{p-1}-1) J^{\delta}(h_p) \sim  \frac J P J^{\delta}(h_p) $,
we find
\[
\limsup_{J,N\rightarrow\infty} \sup_{\boldsymbol{x}^{N}}\mathbb{E}_{\boldsymbol{x}^{N}}\left[  \frac{1}{N}\frac{1}{\delta
J}\sum_{i=1}^{N}\sum_{j=1}^{J}\frac{1}{2}\int_{0}^{\delta}\left |
{V}_{(j-1)\delta+t}^{i,N}\right | ^{2}dt\right]  \leq(1+2\kappa^{2})\frac1P \sum_{p=1}^P J^{\delta}_{\mathrm{ES}}(h_p).
\]
Hence using \eqref{eqn:lastbound}
\begin{align*}
&\liminf_{J,N\rightarrow\infty}\frac{1}{\delta NJ}\log \inf_{\boldsymbol{x}^{N}}\mathbb{E}_{\boldsymbol{x}^{N}}\left[
e^{-\delta NJ\mathcal{K}(M^{\delta,N,J})}\right]   \\& \qquad  \geq-\limsup_{J,N\rightarrow\infty
}\sup_{\boldsymbol{x}^{N}}\mathbb{E}_{\boldsymbol{x}^{N}}\left[  \frac{1}{N}\frac{1}{\delta J}\sum_{i=1}^{N}\sum
_{j=1}^{J}\frac{1}{2}\int_{0}^{\delta}\left | V_{(j-1)\delta+t}%
^{i,N}\right | ^{2}dt+\mathcal{K}(\bar{M}^{\delta,N,J})\right] \\&
\qquad  \geq-\{(1+2\kappa^{2}) ( J^{\delta}(h^{\ast}) + \epsilon)  + \mathcal{K}(h^{\ast})\}.
\end{align*}
Letting $\epsilon,\kappa\downarrow0$ yields the claim of the theorem.

\section{Appendix}

\subsection{Relaxed hierarchical systems}\label{sec:proof_rHCD}

% We start with a brief explanation about the martingale formulation of relaxed hierarchical diffusions.

% \begin{proof}[Sketch of proof of Lemma~\ref{lem:mart_rep}] Once the hierarchy condition is assumed and the full canonical filtration of the canonical space $\mathcal Z ^\delta$ is considered, for $g \in P(\mathcal Z ^\delta)$ to be a rHCD system, it only remains to show that $W$ is a Brownian motion and the controlled SDE~\ref{eqn:cont_nonlin} is satisfied. These facts are a direct consequence of the martingale formulations of SDEs in which the countable set of test functions $\matchal D$ typically contains

% \end{proof}

Some care is needed when handling the causality structure of limits of relaxed controls because the restriction map:
\[
r \to \mathbf{1}_{s \in [0,t]} \times r(dy ds )
\]
is not continuous for general finite measures, and some strictly future information may be brought back to the present in a limiting procedure. Fortunately, this cannot happen when the second marginal of $r$ is constrained to be a fixed atomless distribution as in $\mathcal R _1 ^\delta $.
\begin{lemma} For each fixed $t \in [0,\delta]$ the restriction map
\[
r_{[0,t]} (dyds)\doteq \mathbf{1}_{s \in [0,t]} \times r(dy ds ) + \mathbf{1}_{s \in [t,\delta]} \delta_{0}(dy) d s
\]
is continuous on $\mathcal R _1 ^\delta $.  
\end{lemma}
%\begin{proof}
%Recall that the topology of $\mathcal{R}_{1}^\delta$ is weak
%convergence of probability measures in the variables $(v,s)$ plus convergence
%of first moments with respect to $v$. Let $\epsilon > 0$ and $t$ be given, and construct an approximation $\chi_t^\epsilon: [0,\delta] \to [0,1]$ of $\mathbf{1}_{s \in [0,t]}$ such that the absolute difference  \[ s \mapsto | \chi_t^\epsilon(s) - \mathbf{1}_{s \in [0,t]} | \]
%is bounded, continuous, and converges pointwise to $0$ except for $s=t$ when $\epsilon \to 0$.
%
%Let $r^\epsilon_{[0,t]}$ denote the modified restriction map obtained by replacing the indicator function by the smoothed version $\chi_t^\epsilon$.
%Suppose $f(y,t)$ is continuous and bounded by $c|y|$, and that $r^n$ is a converging sequence in $\mathcal R _1 ^\delta $ with limit $r^\infty$. Then $\int f d r^{n,\epsilon}_{[0,t]}$
%converges to $\int f d r^{\infty,\epsilon}_{[0,t]}$ by definition of the topology of $\mathcal R _1 ^\delta$, and the difference  $ | \int f ( d r^{n}_{[0,t]} - d r^{n,\epsilon}_{[0,t]}  ) | $ is bounded above by $ c \int |y| | \chi_t^\epsilon(s) - \mathbf{1}_{s \in [0,t]} | r^n ( dy ds) $. Then $\int f d r^{n}_{[0,t]} \rightarrow \int f  d r^{\infty}_{[0,t]}$ by taking first $n \to + \infty$ and then $\epsilon \to 0$ and using dominated convergence.
%\end{proof}
\begin{proof}  For simplicity of notation let $\delta = 1$.
Recall that the topology of $\mathcal{R}_{1}^{\delta}$ is weak convergence of measures in the variables $(v,s)$ plus convergence of first
moments with respect to $v$. Let $r^{n}$ be a converging sequence in
$\mathcal{R}_{1}^{\delta}$ with limit $r^{\infty}$. Using the Skorokhod
representation we can find a probability space supporting random variables
$(Y_{n},S_{n})$ (resp. $(Y_{\infty},S_{\infty})$) with distribution $r^{n}$
(resp. $r^{\infty}$) such that $(Y_{n},S_{n})\rightarrow(Y_{\infty},S_{\infty
})$ a.s. Also, $(Y_{n}\boldsymbol{1}_{S_{n}\leq t},S_{n})$ (resp. $(Y_{\infty
}\boldsymbol{1}_{S_{\infty}\leq t},S_{\infty})$) has distribution
$r_{[0,t]}^{n}$ (resp. $r_{[0,t]}^{\infty}$). Since $\mathbb{P}\{S_{\infty
}=t\}=0$, if $f(y,t)$ is bounded and continuous then by dominated convergence
\[
\int fdr_{[0,t]}^{n}=\mathbb{E}f(Y_{n}\boldsymbol{1}_{S_{n}\leq t}%
,S_{n})\rightarrow\mathbb{E}f(Y_{\infty}\boldsymbol{1}_{S_{\infty}\leq
t},S_{\infty})=\int fdr_{[0,t]}^{\infty}.
\]
Also, since $\mathbb{E}\left | Y_{n}\right | \rightarrow\mathbb{E}%
\left | Y_{\infty}\right | $ implies $\{Y_{n}\}$ is uniformly integrable
the same limit holds with $f(y,s)= \left | y\right |$, which gives convergence of first moments.
\end{proof}

We now consider the sub-set $\mathrm{rHCD}_{b,\sigma}$ of distributions in the Polish space $P( \mathcal Z ^\delta ) $ (endowed with convergence in distribution) corresponding to hierarchical relaxed controlled systems in the sense of Definitions~\ref{def:HCD} and \ref{def:HCD_relaxed}. The fact that $\mathrm{rHCD}_{b,\sigma}$ is non-void (in fact with endpoint stationary elements)is a consequence of the upper bound analysis of Section~\ref{sec:up}.

The key property motivating the relaxed formulation is the following topological remark.

\begin{lemma}\label{lem:HCD_closed} For each $M<\infty$, the set $\mathrm{rHCD}_{b,\sigma}\cap\{\mathcal C\le M\} \subset P( \mathcal Z ^\delta ) $ is closed.
\end{lemma}

\begin{proof} Let us consider a converging sequence $g^n \to g \in P( \mathcal Z ^\delta ) $ such that $g^n$ corresponds to a rHCD with $\mathcal C(g^n)\le M$. From Remark~\ref{rem:exists_RC_filt}, each $g^n$ corresponds to a rHCD on the sample probability space $(\mathcal Z ^\delta,(\mathcal F_t)_{t \geq 0},g^n)$ defined ins Section~\ref{sec:relax_HCD}. We denote by $(B,\bar X, R, W)$ the quadruplet representing $g$ on the canonical space.

First, by construction of the filtration, the measurability requirements (Condition~1 of Definition~\ref{def:HCD}) of a rHCD system are automatically verified.

Next, let $\mathbb E ^n$ denote integration with respect to $g^n$ on $\mathcal Z ^\delta$. The hierarchy condition (Condition~2 of Definition~\ref{def:HCD})  implies that for arbitrary continuous and bounded test functions
\[
\mathbb E ^n [f_1(\bar X)f_2(B)]= \mathbb E ^n \left[\int f_1(\varphi) B( d \varphi) f_2(B)\right].
\]
Since $B\rightarrow \int f_1(\varphi) B( d \varphi) f_2(B)$ is continuous under the topology of $P(\mathcal Z ^ \delta)$, the analogous equation holds for $g$, and so Condition~2 of Definition~\ref{def:HCD} holds.

In the same way, the fact that the quadruplet satisfies the controlled stochastic differential condition of Condition~3 in Definition~\ref{def:HCD}, $W$ being a Wiener process, can be equivalently expressed by a martingale problem, and solving this martingale problem is classically preserved under the weak convergence $g^n \to g$.

More precisely, with the notation of the proof of Lemma~\ref{lem:weak_soln}, each $g^n$ satisfies $\int F\,dg^n=0$ with
\[
F(\beta,\varphi,r,w)\doteq\Psi_s(\beta,\varphi,r,w)\Phi(\beta)\Big(f(\varphi_t,w_t)-f(\varphi_s,w_s)-\int_s^t\int_{\mathbb R^p}\mathcal A_{\beta_u}f(\varphi_u,v,w_u)\,r_u(dv)\,du\Big),
\]
for all $t,s,f,\Psi_s,\Phi$ in the countable collection described there. The function $F$ is continuous on $\mathcal Z^\delta$, owing to the topology of $\mathcal R_1^\delta$, and $|F|\le C\big(1+\int|v|\,r(dv\times du)\big)$. Since by the Cauchy--Schwarz inequality $\int\big(\int|v|\,r(dv\times du)\big)^2\,dg^n\le 2\delta^2\,\mathcal C(g^n)\le 2\delta^2 M$, $F$ is uniformly integrable under $\{g^n\}$, so that $\int F\,dg=\lim_n\int F\,dg^n=0$, and $g\in\mathrm{rHCD}_{b,\sigma}$ by Lemma~\ref{lem:mart_rep}. Finally, $\mathcal C(g)\le M$ by lower semicontinuity of $\mathcal C$.
\end{proof}

The following property amounts to the standard convexity of the space of distributions of weak solutions of SDEs (mixtures of solutions are again solutions).

\begin{lemma} $\mathrm{rHCD}_{b,\sigma} \subset P( \mathcal Z ^\delta ) $ is convex.
\end{lemma}
\begin{proof} Let $g_1,g_2$ be two distributions in $\mathrm{rHCD}_{b,\sigma} \subset P( \mathcal Z ^\delta ) $. We construct two associated independent random quadruplets on the product $Z ^\delta \times Z ^ \delta$ endowed with the product natural filtration and remark that on this product filtered probability space both still satisfy the definition of a relaxed HCD system. We next draw an independent Bernoulli random variable with probability $\theta$, add it to the initial sigma field, and choose the quadruplet accordingly. The resulting quadruplet still satisfies the controlled SDE of Condition~$3$, as well as the hierarchy condition (Condition~$2$) of Definition~\ref{def:HCD}. Moreover, its distribution is by construction the mixture $\theta g_1 + (1-\theta) g_2$.
\end{proof}

\medskip
Properties of the studied rate functions will follow from the following consequence of the above lemmas.
\begin{lemma}\label{lem:compact_rC} On the convex subset $\mathrm{rHCD}_{b,\sigma} \subset P( \mathcal Z ^\delta ) $, the quadratic cost~\eqref{eq:quad_cost}
is lower semicontinuous and has compact level sets.
\end{lemma}
\begin{proof}
The lower semicontinuity is a direct consequence of Fatou's lemma. The relative compactness of level sets is a consequence of a more general result on tightness which considers an analogous problem with $g$ random.
This more general result appears in the proof of Lemma~\ref{lem:tightness}.
\end{proof}

\medskip

\subsection{Representation formulas}\label{sec:App_repr}
 We first state the classical control representations for entropy and Laplace integrals in the case of Brownian motion, that can be found in~\cite{lehec2013representation,Leonard2012Girsanov,boue1998variational,buddup4}. For a precise statement, see for example Proposition $1$, and Theorems $2$ and $9$ of \cite{lehec2013representation}.

 As before, when we speak of a control and its natural filtration, we consider the latter in its relaxed formulation, as an element of $\mathcal R_1^T$ endowed with the topology of convergence in distribution together with convergence of first moments (in other words the $W_1$ Wasserstein metric topology). Thus the relaxed control is a Borel distribution $ \delta_{V_t}( d v)  dt \in P( \mathbb R ^p \times [0,T])$ with finite first moment $\int_0^T| V_t| dt < + \infty$. %, or equivalently as an element of $V \in L^1([0,T]:\mathbb R ^d)$.
 In particular the natural filtration is accordingly defined by $\mathcal F^{V}_t \doteq \sigma(1_{s \in [0,t]}\delta_{V_s}( d v)  d s )$, under which $V$ is progressively measurable, by definition. %in this sense.   %In order to be homogenous with the framework of the present paper, we state it on the the torus (it is equivalent to the $\mathbb R^d$ case).

 \begin{theorem}[Control representations]\label{thm:repr_br} Let $\beta \in P(C([0,T]:\mathbb R ^d))$ be the probability distribution of a $d$-dimensional continuous process taking value $0$ at $t=0$.
 The relative entropy of $\beta$ with respect to the distribution of a standard $d$-dimensional Brownian motion is finite if and only if $\beta$ is the law of a controlled Brownian motion with finite cost, and the value of the relative entropy is the minimum of half of  the admissible quadratic control costs. More precisely, on a probability space, consider the collection of pairs $(\bar X,V)\in C([0,T]:\mathbb R ^d) \times \mathcal R^T_1$ and filtrations $\{\mathcal F_t\}_{t \geq 0}$ such that $(\bar X,V)$ is a progressively measurable solution to the SDE
\begin{equation}\label{eq:control_BM}
\begin{cases}
    d \bar X_t = V_t dt + d W_t, \\
    \bar X_0 = 0,
\end{cases}
\end{equation}
with $W$ \!an $\{\mathcal F_t\}_{t \geq 0}$-Brownian motion.
 % and $V$ is a $(\mathcal F_t)_{t \geq 0}$-progressively measurable process with $\int_0^T| V_t| dt < + \infty$ almost surely.
Then
\[
\mathcal R \left ( \beta \Vert \mathrm{law}(W)\right ) = \min_{\bar X, V,\{\mathcal F_t\}_{t \geq 0}} \left(  \mathbb E \left [ \int_0^T \frac12 \left \vert  V_t \right \vert^2 d t \right ] \, : \, \mathrm{law}(\bar X) = \beta, \, \eqref{eq:control_BM}    \right ) .
\]

Dually, if $K: C([0,T]:\mathbb R ^d) \to \mathbb R$ is any measurable bounded function, then we have the Bou\'e-Dupuis formula
\[
- \log \mathbb E [ e^{ - K ( W)} ] = \min_{\bar X,V,\{\mathcal F_t\}_{t \geq 0}} \left (  \mathbb E \left [ \int_0^T \frac12 \left \vert  V_t \right \vert^2 d t  + K(\bar X)  \right ]\, : \eqref{eq:control_BM} \right) .
\]
\end{theorem}
\begin{remark}The two minimization problems of the theorem above are ``weak'' minimization problems:  the collection on which the minimization problem applies amounts  to span over generic filtered probability spaces and adapted processes. Equivalent distributional formulations are routinely formulated using martingale formulations and relaxed controls, as done in this work \textit{e.g.} Section~\ref{sec:relax_HCD}.
\end{remark}

\begin{remark} The theorem above is usually strengthened by mentioning that the considered filtration can be restricted, see \cite{lehec2013representation} for a detailed discussion.

In control representations for entropy, the minimum is in fact attained for a unique (using \textit{e.g.} uniqueness of Doob-Meyer decompositions) control adapted to the filtration generated by $\bar X$, so that the latter contains the Brownian filtration $ \sigma(\bar X_s, \, 0 \leq s \leq t) \supset \sigma(W_s, \, 0 \leq s \leq t)$. This is a version of the classical F\"ollmer control problem (see~\cite{follmer2005entropy}). This remark still holds true for the Bou\'e-Dupuis control representation of Laplace integrals, by Donsker-Varadhan convex duality for relative entropy.

In the Laplace case,  one can restrict further to bounded controls adapted to the Brownian filtration (which is the content of the original Bou\'e-Dupuis work), in which case the representation holds only as an infimum.

\end{remark}

In this work we will be interested in the generalization of Theorem \ref{thm:repr_br} to unique strong solutions of SDEs. The formula for the Laplace integral is discussed in~\cite{buddup4} with specific assumptions, but the case of entropy is not explicitly treated. We will limit our statement to weak minimization problems (no restriction on the filtration) in accordance with the goals of the present work.

\begin{remark}\label{rem:param_repr} For notational simplicity, the following result is stated for time-homogeneous coefficients that does not depend on external parameters. It holds verbatim for bounded measurable time-dependent coefficients $b(t,x,\Theta)$ and $\sigma(t,x,\Theta)$ that may also depend on a random parameter in a standard Borel space. This extension can be obtained for instance by including time and the random parameter in the state space: pathwise uniqueness is preserved, and no non-degeneracy is used in the proof. Proposition~\ref{pro:entr} is then the special case of a deterministic $B\equiv\beta$, for which an $\mathrm{HCD}_{b,\sigma}$ system is a controlled SDE with time-dependent coefficients $b(\cdot,\beta_t)$, $\sigma(\cdot,\beta_t)$ and distribution constraint $\mathrm{law}(\bar X)=\beta$. Theorem~\ref{thm:rep} is also the special case of the $N$-particle system on $\mathbb T^{Nd}$.
\end{remark}

\begin{proposition}[Control representations for SDEs]\label{pro:repr_SDE} Assume $X \in C([0,T]:\mathbb T ^d)$ is the pathwise unique solution of the SDE
\begin{equation}\label{eq:SDE_inproof}
d X_t = b(X_t) dt + \sigma(X_t) d W_t
\end{equation}
with $b,\sigma$ bounded measurable coefficients.
Let $\beta \in P(C([0,T]:\mathbb T ^d))$ be the probability distribution of a  continuous process with the initial condition $\beta_0 = \mathrm{law}(X_0)$.

The relative entropy of $\beta$ with respect to the distribution of $X$ is finite if and only if $\beta$ is the law of a controlled version of the SDE with finite cost, and the value of the relative entropy is the minimum of half of the admissible quadratic control costs. More precisely, on a probability space, consider the collection of pairs  $(\bar X,V)$ $C([0,T]:\mathbb R ^d) \times \mathcal R^T_1$ and filtrations $\{\mathcal F_t\}_{t \geq 0}$ such that $(\bar X,V)$ is a progressively measurable solution to the SDE
\begin{equation}\label{eq:control_BM_SDE}
\begin{cases}
d \bar X_t = b(\bar X_t) dt + \sigma(\bar X_t)(V_t dt + d W_t),\\
    \bar X_0 = X_0,
\end{cases}
\end{equation}
and with $W$ an $\{\mathcal F_t\}_{t \geq 0}$-Brownian motion. Then
\[
\mathcal R \left ( \beta \Vert \mathrm{law}(X)\right ) = \min_{\bar X, V,\{\mathcal F_t\}_{t \geq 0}} \left(  \mathbb E \left [ \int_0^T \frac12 \left \vert  V_t \right \vert^2 d t \right ] \, : \, \mathrm{law}(\bar X) = \beta, \, \eqref{eq:control_BM_SDE}    \right ) .
\]
%Moreover, the result still holds true when restricting the minimization to controls adapted to the filtration generated by $(\bar X,W)$, in which case $\mathcal F_t = \sigma(\bar X_s, \, 0 \leq s \leq t) \supset \sigma(W_s, \, 0 \leq s \leq t)$.

Dually, if $K: C([0,T]:\mathbb T ^d) \to \mathbb R$ is any measurable bounded function, then
\[
- \log \mathbb E [ e^{ - K (X)} ] = \min_{\bar X,V,\{\mathcal F_t\}_{t \geq 0}} \left (  \mathbb E \left [ \int_0^T \frac12 \left \vert  V_t \right \vert^2 d t  + K(\bar X)  \right ]\, : \eqref{eq:control_BM_SDE} \right) .
\]
%Moreover, the result still holds true as above when restricting the minimization to controls adapted to $(\bar X,W)$, and as an infimum, when restricting further to controls adapated  to the Brownian filtration.
\end{proposition}

 Before giving the proof, we first start with a standard lemma that allows, when a strong and unique non-controlled solution exists, to evaluate an associated It\^o map on a different stochastic input with dominated distribution. In the statement of the lemma, we add the unnecessary assumption (but sufficient for our needs) that the modified input distribution has finite relative entropy. This simplifies the exposition by resorting to the representation of Theorem~\ref{thm:repr_br} above to check that the modified input is a semi-martingale.

\begin{lemma}\label{lem:Ito_map} Let $X \in C([0,T]: \mathbb T^d)$ be a solution of the SDE~\eqref{eq:SDE_inproof} with bounded coefficients. We assume that pathwise uniqueness holds, and denote by $W \in C([0,T]: \mathbb R^p)$ the Brownian motion used as an input. Then there exists a Borel measurable map $$ \Phi: \mathbb T^d \times C([0,T]: \mathbb R^p) \to C([0,T]: \mathbb T^d),$$
such that $X = \Phi(X_0,W)$ almost surely, and $X$ is adapted to the natural filtration of $W$ initially augmented with $\sigma(X_0)$. Moreover, for any $ \bar W \in C([0,T]: \mathbb R^p)$ whose distribution has finite relative entropy with respect to Brownian motion, the following properties are conserved:
\begin{itemize}
\item $\bar X = \Phi(X_0,\bar W )$ is adapted to the filtration generated by $\bar W$, and initially augmented with $\sigma(X_0)$.
\item On the same filtered probability space as Brownian motion $W$, $\bar W$ can be constructed as a semi-martingale of the form
\[
\bar W_t = \int_0^t V_s ds + W_t, \quad t \geq 0,
\]
with progressively measurable integrable control $V$ and the process $\bar X$ is solution to the controlled SDE~\eqref{eq:control_BM_SDE} (the same SDE but with semi-martingale stochastic integrator $\bar W $ instead of $W$).
\end{itemize}
\end{lemma}
\begin{proof}[Sketch of proof] We have checked this classical result using the following references: i) the Yamada-Watanabe-Kurtz theory which ensures that pathwise uniqueness guarantees the existence of the Borel measurable map $\Phi$ (see \textit{e.g.} Theorem~$3.4$ of~\cite{Kurtz2007}) with the claimed properties, ii) the Girsanov-Meyer approach as exposed in Chapter~$3$ of \cite{protter2005stochastic} (see especially Section~$8$ and the Girsanov-Meyer Theorem) in order to check the conservation of adaptedness and stochastic integration for a different dominated input distribution. More precisely, an explicit careful route is the following : i) use the control representation of relative entropy for Brownian motion of Theorem~\ref{thm:repr_br} to construct $(X_0,W,\bar W)$ on the same filtered probability space, with $\bar W$ being explicitly a semi-martingale by the control equation; ii) adaptedness of $\bar X$ with respect to the natural filtration of $\bar W$ can then be checked, directly using countably many average conditions (\textit{e.g.} using rational times in the case of continuous paths); iii) use a standard localization argument to bound the time integral $\int_0^t |V_s|^2 d s$, defining as usual a diverging sequence of stopping times; iv) use the latter to define a true equivalent change of distribution between $W$ and $\bar W$ for each stopping time by Girsanov theorem with Novikov condition; v) use conservation of stochastic integration under equivalent measures (in our case, the fact that $\sigma$ is bounded simplifies the integrability discussion, see Chapter~$3$ of \cite{protter2005stochastic}; note that this can be done directly by discretization of stochastic integration), vi) take stopping times to infinity and use $\sigma$-additivity to conclude.
\end{proof}

We proceed with the proof of the representation theorems for SDEs.

\begin{proof}[Proof of Proposition~\ref{pro:repr_SDE}]
Let the distribution $\beta \in P(C([0,T]:\mathbb T ^d))$ of a random process $Y \in C([0,T]:\mathbb T ^d) $ be given. Let $X$ denote the (unique, strong) solution of the SDE, and recall that $\mathrm{law}(X_0)=\mathrm{law}(Y_0)$. %$X$ and $Y$ are defined on the same probability space but this is for notational convenience only, and is irrelevant in the proof. By chain rule, the relative entropy in the statement of  Proposition~\ref{pro:repr_SDE} can be rewritten:
% \begin{equation}\label{eq:ent_inproof}
% \mathcal R \left( \mathrm{law}(Y,B) \Vert \mathrm{law}(X^{(B)},B)\right).
% \end{equation}
% To conlude, we need to show that the relative entropy above is finite if and only if $(B,Y)$ are the two first components of a $\mathrm{rHCD}_{b,\sigma}$ system, and that, in such a case, it is equal to the (attained) minimal control cost of such systems.

\emph{Existence of an It\^o map.} Considering $(X_0,W)$ as input variables in the non-controlled SDE, with Brownian motion $W$ independent of $X_0$, the first part of Lemma~\ref{lem:Ito_map} (based on Yamada-Watanabe-Kurtz type results) ensures under pathwise uniqueness the existence of a Borel measurable It\^o map $\Phi$ such that, almost surely, $ \Phi(X_0,W) = X$ is the unique strong solution.

\emph{Entropy and push-forward.}
 We next use the following property for relative entropy: when the reference measure is a push-forward, it can be expressed as an minimum over compatible pull-backs. More precisely if $f$ is any measurable map between two standard Borel spaces, and $\sharp$ denotes push-forward of probability measures, we claim that for any probabilities $\pi, \mu$
\begin{equation}\label{eq:pull_back}
\mathcal R( \pi | f \sharp \mu ) = \min_{ \nu:  \pi = f \sharp \nu } \mathcal R ( \nu | \mu ) .
\end{equation}
Indeed denoting $X \sim \pi$ and $f(U) \sim f \sharp \mu$, we can consider the collection of all couplings $(X,G)$ and using the chain rule write
\[
\mathcal R( \mathrm{law}(X) | \mathrm{law}(f(U)) ) = \min_{\mathrm{law}(G,X)} 
\mathcal R( \mathrm{law}(X,G) | \mathrm{law}(f(U),U) ),
\]
in which in the above the minimum is attained by taking $\mathrm{law}(G \mid X=x) = \mathrm{law}(U \mid f(U) = x)$ for almost all $x$ under $\mathrm{law}(f(U))$. Then using the chain rule again
\[
\mathcal R( \mathrm{law}(X,G) | \mathrm{law}(f(U),U)) = \mathcal R( \mathrm{law}(G) | \mathrm{law}(U)) + \mathbb{E} \mathcal R( \mathrm{law}(X \mid G=U) | \mathrm{law}(f(U) \mid U) ) ,
\]
Since the reference measure in the second term of the right hand side is a Dirac distribution, the relative entropy becomes
\[
\mathcal R( \mathrm{law}(X \mid G=U) | \mathrm{law}(f(U) \mid U) ) = \begin{cases} 0, \quad  \mathrm{law}(X \mid G) = f(G) , \\
+ \infty, \quad \text{else},
    \end{cases}
\]
and we obtain the claim
\[
\mathcal R( \mathrm{law}(X) | \mathrm{law}(f(U)) ) = \min_{G: \mathrm{law}(f(G))=\mathrm{law}(X)}
\mathcal R( \mathrm{law}(G) | \mathrm{law}(U)).
\]

We next  apply this result to $ \pi \doteq \mathrm{law}(Y)$, $\mu \doteq  \mathrm{law}(X)$, and the Borel measurable It\^o map $\Phi$ that sends random inputs to the solution of the non-controlled SDE $f: \, (X_0,W) \mapsto \Phi(X_0,W)$. As consequence, the relative entropy is finite if and only if the distribution of $Y$ is obtained by a push-forward by $\Phi$, which is equivalent to saying that $ \mathrm{law}(Y) = \mathrm{law}(\Phi(X_0,G))$ for some random process $ G \in C([0,T]:\mathbb R ^p)$. Here $Y_0$ denotes the initial value of $Y$, so that $\mathrm{law}(Y_0)=\beta_0=\mathrm{law}(X_0)$; since only distributions matter, we may and do work on a probability space where $Y_0 = X_0$. As a consequence,
\begin{align*}
&\mathcal R \left ( \mathrm{law}(Y) \Vert \mathrm{law}(X) \right ) \\
& \qquad = \mathcal R \left ( \mathrm{law}(\Phi(X_0,G)) \Vert \mathrm{law}(\Phi(X_0,W)) \right )\\
& \qquad = \min_{\mathrm{law}(\Phi(Y_0,G)) = \mathrm{law}(Y)} \mathbb E \, \mathcal R \left ( \mathrm{law}(G \mid Y_0) \Vert \mathrm{law}(W) \right ),
\end{align*}
where in the last line we have used~\eqref{eq:pull_back} as well as chain rule. %and then the chain rule.

\emph{Control representation of entropy for Brownian motion.}
Next we plug the representation formula for Brownian motion in the right hand side of the above equality. The control representation of the average relative entropy above in the case of a Brownian motion reference is a variant of Theorem~\ref{thm:repr_br}, with the simple averaging-minimization exchange argument of Lemma~\ref{lem:exch} (this argument is simple but necessary in order to take the min outside of the expectation over the initial condition). Explicitly, on the same probability space on which $(X_0,W)$ is defined, consider the collection of controlled Brownian motions solution to the controlled SDE
\begin{equation}\label{eq:cont_BM}
d \bar W_t = V_t dt + d W_t
\end{equation}
in which $\bar W_0 = 0$ and $W$ is Brownian motion and $V \in \mathcal R^T_1$ is progressively measurable for some filtration. We can write:
\begin{align*}
    & \mathbb E \mathcal R \left ( \mathrm{law}(G \mid Y_0) \Vert \mathrm{law}(W) \right ) \\
    & \qquad = \min_{\bar W , V, \{\mathcal F _t\}_t } \left ( \mathbb E \left [ \int_0^T \frac12 \left \vert  V_t \right \vert^2 d t    \right ] \,: \, \, \eqref{eq:cont_BM}, \, \mathrm{law}(Y_0,\bar W) = \mathrm{law}(Y_0,G)   \right ). %\\
    %& \qquad = \min_{\bar W , V} \left ( \mathbb E \left [ \int_0^T \frac12 \left \vert  V_t \right \vert^2 d t    \right ] \,: \, \, \eqref{eq:cont_BM}, \, \mathrm{law}(B,\Phi(X_0,B,\bar W)) = \mathrm{law}(B, \Phi(X_0,B,G))   \right ).
\end{align*}
Combining the obtained formulas, we finally arrive at:
\begin{align*}
    & \mathcal R \left ( \mathrm{law}(Y) \Vert \mathrm{law}(X) \right ) \\
    %& \qquad = \min_{\bar W , V} \left ( \mathbb E \left [ \int_0^T \frac12 \left \vert  V_t \right \vert^2 d t    \right ] \,: \, \, \eqref{eq:cont_BM}, \, \mathrm{law}(X_0,B,\bar W) = \mathrm{law}(X_0,B,G)   \right ), \\
    & \qquad = \min_{\bar W , V, \{\mathcal F _t\}_t} \left ( \mathbb E \left [ \int_0^T \frac12 \left \vert  V_t \right \vert^2 d t    \right ] \,: \, \, \eqref{eq:cont_BM}, \, \mathrm{law}(\Phi(Y_0,\bar W)) = \mathrm{law}\Phi(Y_0,G))   \right )
\end{align*}
% in which the minimization occurs over filtered probability spaces with $(X_0,B)$ in the initial $\sigma$-field.

% and using the independence between $W$ and $(X_0,B)$, by the chain rule for reltaive entropy, it holds

% \[
% \mathcal R \left ( \mathrm{law}(\bar X,\tilde B) \Vert \mathrm{law}(X,B) \right ) = \min_{\substack{\tilde W  \in C([0,T]: \mathbb T^d): \, \\  \mathrm{law}( \Phi(X_0, \Theta) = \mathrm{law}(Y,\Theta) }} \mathcal R (\mathrm{law}(G) \Vert \mathrm{law}(W)   ) + \mathbb E \mathcal R (\mathrm{law}(\bar X_0, \tilde \Theta) \mid G) \Vert \mathrm{law}(\bar X_0, \tilde \Theta))  )
% \]
% \emph{Bou\'e-Dupuis representaion of entropy} We next use the Bou\'e-Dupuis representation formula on a possibly augmented  right-continuous filtered probability space to get:
% \[
% \mathcal R \left ( \mathrm{law}(Y,\Theta) \Vert \mathrm{law}(X,\Theta) \right ) = \inf_{V \in \mathcal A : \,   \Phi(X_0,\Theta, W + \int_0^{\cdot} V_s d s) =  Y \, \text{a.s.}  } \mathbb E \left [ \int_0^T \frac12 \left \vert  V_t \right \vert^2 d t    \right ]
% \]
% in which $\mathcal A$ is the set of all progressively measurable porcesses in $\mathbb R ^d$.

\emph{The image is the required controlled SDE.} It remains to check that unless both sides in the above identity are infinite, then $Y = \Phi(X_0,\bar W) $ is indeed solution of the controlled SDE~\eqref{eq:control_BM_SDE} (with distribution constraint $ \mathrm{law}(Y) = \beta $ by definition of $Y$). To do so, it suffices to check that the distribution of $\bar W$ has finite relative entropy with respect to the distribution of $W$ in above formula, and then apply Lemma~\ref{lem:Ito_map} to obtain the desired representation. To do so rigorously, we need to treat the case where one of the two sides is infinite. If the entropy (left hand side) is finite, this domination condition is a direct consequence of the push-forward analysis above. In the case where the control cost is finite (right hand side), this domination condition is a consequence of the representation formula for Brownian motion. So unless $+\infty=+\infty$ in the equality, which is trivially true, we obtain the desired representation formula. This completes the proof.

\emph{Laplace formulation.} The case of Laplace integrals follows directly by Donsker-Varadhan convex duality for relative entropy, that is, for any $K$ bounded and measurable on standard Borel $E$:
\[
- \log \mathbb E [ e ^{ - K(X) } ] = \min_{ \beta \in P(E) } \left ( \mathcal R( \beta \Vert \mathrm{law}(X)) + \int K d \beta   \right ).
\]%\begin{remark}\label{rem:var} The proof above applies to extensions of $\mathrm{HCD}$ systemssystems in which the coefficients of the SDE are allowed to fully dependent on the distribution variable $B$. In the latter case, the SDE defining the reference distribution is of the form:
% % \[
% % d X^{(\beta)}_t = b(t,\beta, \bar X_t ^{(\beta)}) \, d s + \sigma(t,\beta, \bar X_t^{(\beta)}) \, d W_t ,
% % \]
% % with initial condition $X^{(\beta)}_0 \sim \beta_0$.
% % \end{remark}

\end{proof}

\bibliographystyle{plain}
\bibliography{refs}

\end{document}